\documentclass[11pt,a4paper,twoside,reqno]{amsart}
\usepackage[left=27mm,right=27mm,top=26mm,bottom=26mm,
            headheight=15pt,headsep=8mm,footskip=12mm]{geometry}
\usepackage{mathtools,amssymb,needspace}
\usepackage{xcolor}
\definecolor{mailblue}{HTML}{1C3E59}

\newcommand{\mailcontact}[1]{\href{mailto:#1}{\textcolor{mailblue}{\bfseries #1}}}
\usepackage[unicode,bookmarksnumbered,bookmarksopen=true,hidelinks]{hyperref}
\hypersetup{
  pdftitle={Sharp thresholds and Liouville theorems for the fractional m-sub-Laplacian with product gradient terms on the Heisenberg group},
  pdfauthor={Shujun Shi and Shenghui Sun},
  pdfsubject={Nonlocal equations and viscosity solutions on the Heisenberg group},
  pdfkeywords={Heisenberg group, fractional m-sub-Laplacian, horizontal gradient, Liouville theorem, Harnack inequality}}

\AddToHook{env/thm/before}{\Needspace*{5\baselineskip}}
\AddToHook{env/cor/before}{\Needspace*{8\baselineskip}}
\AddToHook{env/lemma/before}{\Needspace*{4\baselineskip}}
\AddToHook{env/prop/before}{\Needspace*{4\baselineskip}}
\theoremstyle{plain}
\newtheorem{thm}{Theorem}[section]
\newtheorem{lemma}[thm]{Lemma}
\newtheorem{prop}[thm]{Proposition}
\newtheorem{cor}[thm]{Corollary}
\theoremstyle{definition}
\newtheorem{defn}[thm]{Definition}
\newenvironment{prf}[1][Proof]{\begin{proof}[#1]}{\end{proof}}
\newcommand{\HH}{\mathbb H^n}
\newcommand{\RR}{\mathbb R}
\newcommand{\CC}{\mathbb C}
\newcommand{\gh}{\nabla_{\!H}}
\newcommand{\av}[2]{\langle #1\rangle_{#2}}
\newcommand{\dd}{\,\mathrm d}
\newcommand{\pv}{\operatorname{P.V.}}
\newcommand{\op}{\mathcal I}
\newcommand{\tail}{L^{m-1}_{sm}(\HH)}
\newcommand{\kr}{\kappa}
\newcommand{\Lsm}{\mathcal L_{s,m}}
\newcommand{\jm}{J_m}
\newcommand{\CH}{C^1_{H,\mathrm{loc}}(\HH)}
\newcommand{\form}{\mathcal E}
\newcommand{\tailtwo}{L^1_{2s}(\HH)}
\newcommand{\kk}{\kappa_{n,s}}
\newcommand{\Tm}{\mathcal T_{s,m}}
\newcommand{\J}{\mathcal J}

\makeatletter
\renewcommand{\subsection}{\Needspace*{5\baselineskip}\@startsection{subsection}{2}%
  \z@{.75\linespacing\@plus.25\linespacing}{.35\linespacing}%
  {\normalfont\bfseries}}
\makeatother
\AtBeginDocument{%
 \setlength{\abovedisplayskip}{7pt plus 3pt minus 2pt}
 \setlength{\belowdisplayskip}{7pt plus 3pt minus 2pt}
 \setlength{\abovedisplayshortskip}{3pt plus 1pt}
 \setlength{\belowdisplayshortskip}{5pt plus 1pt}}
\numberwithin{equation}{section}
\newcommand{\ind}{\mathbf 1}
\newcommand{\cutop}{\mathcal L_{s,m}^{\varepsilon}}
\newcommand{\doilink}[2]{\href{https://doi.org/#1}{#2}}
\allowdisplaybreaks[1]

\title[Sharp thresholds and Liouville theorems]{%
  Sharp thresholds and Liouville theorems\\
  for the fractional $m$-sub-Laplacian\\
  with product gradient terms on the Heisenberg group}
\author{Shujun Shi}
\author{Shenghui Sun}
\address[Shujun Shi]{School of Mathematical Sciences,
  Harbin Normal University, Harbin 150025, Heilongjiang Province, China}
\email{\mailcontact{shjshi@hrbnu.edu.cn}}
\address[Shenghui Sun]{School of Mathematical Sciences, Harbin Normal University,
  Harbin 150025, Heilongjiang Province, China}
\email{\mailcontact{2025400051@stu.hrbnu.edu.cn}}

\begin{document}
\begin{abstract}
\hyphenpenalty=10000 \looseness=-1
We study the fractional \(m\)-sub-Laplacian equation
\(\Lsm u=Mu^p|\gh u|^q\) on the Heisenberg group~\(\HH\).
Using only noncharacteristic tests, we establish a local Harnack
inequality and deduce that every positive entire viscosity solution
is constant for all \(p\in\RR\) and \(q>0\). We also give sufficient
conditions for constancy when a positive continuous function \(f(u)\)
replaces \(u^p\). For the power equation, we determine exactly when
a nonconstant positive entire viscosity supersolution exists with a
prescribed infimum. For \(2n+2>sm\), \(q=sm\le m-1\) and \(p=m-1-sm\),
optimization over angular profiles yields sharp thresholds for \(M\)
strictly above the radial ones. At the threshold, a nonconstant positive
entire supersolution with infimum zero exists if \(sm<m-1\), while
every positive entire supersolution is constant if \(sm=m-1\). The classification
extends to continuous weak supersolutions for \(q\ge1\).
\end{abstract}
\maketitle

\section{Introduction}\label{sec:intro}
We study positive entire solutions and supersolutions of the equation
\begin{equation}\label{eq:main}
 \Lsm u=M u^p|\gh u|^q \quad\text{in }\HH.
\end{equation}
Here \(\HH=\CC^n\times\RR\) is the Heisenberg group, \(n\ge1\), and
\(\gh\) denotes the horizontal gradient. Throughout, we assume
\(1<m<\infty\), \(0<s<1\), \(M>0\), \(p\in\RR\) and \(q>0\).
We write \(Q=2n+2\), \(d_0=m-1\) and \(\sigma=sm\).
The fractional \(m\)-sub-Laplacian associated with the Kor\'anyi
distance \(d\) is given by
\begin{equation}\label{eq:operator}
 \Lsm u(x)=\kr\,\pv\int_{\HH}
 \frac{\jm(u(x)-u(y))}{d(x,y)^{Q+\sigma}}\dd y,
\end{equation}
where \(\kr>0\), \(\jm(t)=|t|^{m-2}t\) for \(t\ne0\), and \(\jm(0)=0\).
Here \(d(x,y)=\rho(x^{-1}y)\) with \(\rho(z,t)=(|z|^4+t^2)^{1/4}\).
For the corresponding definition on stratified Lie groups, see
Ghosh, Kumar and Ruzhansky~\cite[(2.13)]{GKR}.

For \(m=2\) and \(\kr=\kk\) as in Proposition~\ref{prop:kernel},
\(\mathcal L_{s,2}\) coincides with the conformal fractional
sub-Laplacian \(\mathcal P_s\).

Every positive constant solves~\eqref{eq:main}. We prove that these are
the only positive entire viscosity solutions, even when tests are
restricted to noncharacteristic contacts. For supersolutions, the
existence of a nonconstant example can depend on the prescribed
infimum \(a\). Indeed, if \(a=\inf_{\HH}u\) and \(v=u-a\), a test
\(\phi\) for \(v\) corresponds to the test \(\phi+a\) for \(u\).
The shift leaves the operator and the horizontal gradient unchanged,
but the source becomes \(M(a+v)^p|\gh v|^q\). When \(p<0\), the
factor \((a+v)^p\) is bounded above by \(a^p\) if \(a>0\) and
diverges as \(v\downarrow0\) if \(a=0\). For each \(a\ge0\) we
characterize the admissible parameters. In the two scale-invariant
regimes, allowing angular dependence strictly increases the sharp
coefficient.

\begingroup
\linespread{1.15}\selectfont
\subsection{Background}
\setlength{\abovedisplayskip}{5pt plus 2pt minus 2pt}
\setlength{\belowdisplayskip}{5pt plus 2pt minus 2pt}
\noindent\textit{Local equations and critical exponents.}
The local Euclidean model with unit coefficient is
\[
 -\operatorname{div}(|Du|^{m-2}Du)=u^p|Du|^q\quad\text{in }\RR^N,
\]
where \(D\) denotes the Euclidean gradient. For \(m=2\), Lions~\cite{Lions}
proved rigidity for \(p=0\) and \mbox{\(q>1\)}, and Filippucci, Pucci and
Souplet~\cite{FPS} proved constancy of bounded positive classical
solutions for \(p>0,\ q>2\). For \(1<m<N,\ p>0\) and \(q\ge m\),
Bidaut-V\'eron~\cite{BV} obtained the same conclusion for positive
\(C^1\) solutions without assuming boundedness.

For \(1<m<N\) and \(0<q<m-1\), the local Euclidean critical exponent is
\[
 p_{\rm loc}(q)=m-1-q+\frac{(m-1)(m-q)^2}{(N-m)(m-1-q)} .
\]
For \(m=2\) and \(N\ge3\), Bidaut-V\'eron, Garc\'ia-Huidobro and V\'eron~\cite{BGV}
developed direct and integral Bernstein estimates and identified this
exponent for radial solutions~\cite[Theorem~D]{BGV}. In this setting,
Ma and Wu~\cite{MW} proved rigidity below \(p_{\rm loc}(q)\)
for \(p\ge0,\ p+q>1\) and
\(0<q\le1/(N-1)\). For general \(m\), Wu, Yan and Zhu proved constancy
of positive \(C^1_{\rm loc}\) weak solutions below \(p_{\rm loc}(q)\)~\cite{WYZ1} and classified locally bounded positive weak
solutions at equality~\cite{WYZ2}.

Armstrong and Sirakov~\cite{AS} used comparison with fundamental
solutions to study supersolutions in unbounded Euclidean domains.
On \(\HH\), the fundamental solution of \(-\Delta_b\) is proportional
to \(\rho^{2-Q}\)~\cite{Foll}. For \(-\Delta_bu=u^p\), positive smooth
entire supersolutions are excluded for \(1<p\le Q/(Q-2)\)~\cite[Theorem~1.1]{BCC}
and positive smooth entire solutions for
\(1<p<(Q+2)/(Q-2)\)~\cite[Theorem~1.1]{MaOu}.
At \(p=(Q+2)/(Q-2)\), Jerison and Lee~\cite{JL} classified
positive solutions of finite energy. For results without the energy
assumption, see~\cite{CLMR} for \(n=1\) and~\cite{LiCR} for \(n\ge2\).
Liu and Zhang~\cite{LZ} studied supercritical solutions by bifurcation.

For the local \(m\)-sub-Laplacian on Carnot groups,
see~\cite[Corollary~1.5]{PhV} for nonexistence of supersolutions
and~\cite[Theorem~3.1]{Vas} for existence at the Sobolev critical
exponent. Liouville theorems involving horizontal derivatives
and inequalities with horizontal gradient terms on \(\HH\) are
treated in~\cite{BG}, \cite{BFP} and~\cite{MMMR}.

\smallskip
\noindent\textit{Fractional equations with gradient terms.}
For \((-\Delta)^s u=u^p|Du|^q\) in \(\RR^N\), Biswas, Quaas and
Topp~\cite[Theorem~1.4]{BQT} proved constancy of bounded positive
viscosity solutions for \(s>1/2,\ p>0,\ q>2s\).
Bhakta, Biswas and Sen~\cite[Theorem~1.1]{BBS} obtained a subcritical
Liouville theorem for nonnegative viscosity supersolutions of the
corresponding fractional \(m\)-Laplacian inequality.

For \(N\ge2\), Liu and Shi~\cite[Theorems~1.1, 1.3 and 1.5]{LS}
proved that every positive entire viscosity solution of the Euclidean
counterpart of~\eqref{eq:main} in the natural tail space is constant
for all \(p\in\RR\) and \(q>0\). When \(N>sm\), they also characterized
the existence of nonconstant positive supersolutions with a prescribed
infimum. The decay exponent \((N-sm)/(m-1)\) of the fundamental
solution~\cite{DQ} suggests replacing \(N\) by the homogeneous
dimension \(Q\) in the corresponding criteria on \(\HH\).

\smallskip
\noindent\textit{Fractional operators on \(\HH\).}
Following Caffarelli and Silvestre~\cite{CSext}, Frank, Gonz\'alez,
Monticelli and Tan~\cite{FGMT} studied the extension problem for
the conformal operator \(\mathcal P_s\). With the normalization of
Section~\ref{sec:group}, \(\mathcal P_s f\to-\Delta_b f\) in
\(L^2(\HH)\) as \(s\uparrow1\) for \(f\in C_c^\infty(\HH)\)
(Appendix~\ref{sec:operator}). The extension used by
Liu, Wang and Xiao~\cite[Theorem~1.1 and Definition~3.3]{LWX}
corresponds up to normalization to the spectral power \((-\Delta_b)^s\),
which generally differs from \(\mathcal P_s\).
In the unweighted case they obtained the threshold \(Q/(Q-2s)\)
for nonnegative supersolutions with source \(u^p\), \(p>1\).

Prajapat and Varghese~\cite{PrV} studied subcritical nonexistence
and critical classification for the integral equation with kernel
\(d(x,y)^{-(Q-2s)}\) and source \(u^p\). Cinti and Tan~\cite{CiT}
excluded bounded positive cylindrical \(C^2\) solutions of
\(\mathcal P_{1/2}u=u^p\) for \(0<p<(Q+1)/(Q-1)\).
For \(0<s<1\), set
\[
 p_s=\frac{Q+2s}{Q-2s},\qquad
 U_s(z,t)=\big((1+|z|^2)^2+t^2\big)^{-(Q-2s)/4}.
\]
Here \(p_s\) is the critical exponent for the conformal equation without
a gradient term. The equation \(\mathcal L_{s,2}u=u^{p_s}\) admits a
positive multiple of \(U_s\), the fractional analogue of the Jerison--Lee
profile~\cite{JL} (see Appendix~\ref{sec:operator}). The function \(U_s^{p_s}\)
is an extremizer for the sharp Hardy--Littlewood--Sobolev inequality
of Frank and Lieb~\cite{FL}.

\smallskip
\noindent\textit{Harnack inequalities and general nonlinearities.}
At a global maximum of a nonconstant smooth pointwise solution of~\eqref{eq:main},
the integral in~\eqref{eq:operator} would be positive while \(\gh u=0\).
The supremum, however, need not be attained. For Harnack inequalities
in the local subelliptic and Euclidean nonlocal settings,
see~\cite{CDG} and~\cite{DKP}, respectively. For nonlocal equations on
\(\HH\), see~\cite{MPPP} for local boundedness and H\"older estimates
and~\cite{HPP} for Harnack inequalities.

For a nonconstant positive entire viscosity solution of~\eqref{eq:main},
Lemma~\ref{lem:min} gives \(u-a>0\), where \(a=\inf_{\HH}u\).
We seek a Harnack inequality for \(u-a\) uniform in \(a\) and the
radius, without a priori control of \(\gh u\). For \(f(t)=t^p\),
\(f(t)/f(r)\le\max\{1,L^p\}\) whenever \(0<r\le t\le Lr\) and \(L>1\).
For a general positive continuous \(f\), this ratio may grow as
\(r\to\infty\).

\smallskip
\noindent\textit{Scaling and angular dependence.}
For \(A,r>0\), the transformation \(u(x)\mapsto Au(\delta_r x)\),
where \(\delta_r(z,t)=(rz,r^2t)\), induces the change
\[
 (a,M)\longmapsto \big(Aa,MA^{d_0-p-q}r^{\sigma-q}\big).
\]
When \(q=\sigma\), spatial dilations preserve \(M\). Fixing \(a>0\)
forces \(A=1\), whereas for \(a=0\) all scalings preserve \(M\)
if \(p=d_0-\sigma\). Even for \(u=U(\rho)\),
the factor \(|\gh\rho|=|z|/\rho\) in \(|\gh u|\) varies from zero
at the poles to one at the equator of \(\Sigma=\{\rho=1\}\).
This raises the question of whether radial supersolutions yield the
sharp coefficient for the full class.

\smallskip
\noindent\textit{Weak and viscosity supersolutions.}
For the local \(m\)-Laplace equation, Juutinen, Lindqvist and
Manfredi~\cite{JLM} in Euclidean space and Bieske~\cite{Bie} on
\(\HH\) proved the equivalence of weak and viscosity solutions.
Medina and Ochoa~\cite{MO} treated gradient-dependent lower order terms.
For Euclidean fractional equations, see~\cite{KKL} in the homogeneous
case and~\cite{BM} for nonlinearities depending on nonlocal increments.
Mukherjee and Tewary~\cite{MT} considered nonlocal equations of
\(m\)-Laplace type on \(\HH\) with a prescribed continuous source.

In~\eqref{eq:main}, the source \(Mu^p|\gh u|^q\) need only be locally
integrable. For \(q\ge1\), every positive continuous weak supersolution
satisfies the viscosity inequality at noncharacteristic lower contacts.
The smooth example after Lemma~\ref{lem:mean} shows that the converse
can fail locally.

\par\endgroup
\begingroup
\linespread{1.10}\selectfont
\subsection{Main results}\label{sec:classes}
Unless otherwise stated, we consider viscosity solutions and supersolutions
in the tail space
\[
 \tail=\left\{w\in L^{d_0}_{\rm loc}(\HH):
 \Tm(w):=\int_{\HH}\frac{|w(y)|^{d_0}}{1+\rho(y)^{Q+\sigma}}\dd y<\infty\right\}.
\]
For problems in a domain, exterior data need only be measurable,
nonnegative almost everywhere and of finite tail.

A supersolution \(u\) of~\eqref{eq:main} is finite and lower semicontinuous
in the domain. If \(\phi\) touches \(u\) from below at \(x\) in a ball
\(B_r(x)\) compactly contained in the domain, is \(C^2\) near
\(\overline{B_r(x)}\) and satisfies \(\gh\phi(x)\ne0\), we require
\[
 \op_r[\phi,u](x)\ge M u(x)^p|\gh\phi(x)|^q .
\]
Here \(\op_r\) uses \(\phi\) inside the ball and \(u\) outside
(Definition~\ref{def:visc}). A solution is continuous in the domain
and satisfies both the lower and upper test inequalities.

We impose no test at characteristic contacts. In~\cite[Section~2.1]{LS},
zero-gradient tests for \(2d_0\le\sigma\) require an isolated critical
point and flatness of order \(\eta>\sigma/d_0\). In this range even
\(\phi\in C_c^\infty(\HH)\) equal to \(|z|^2\) on \(B_1\) gives a
divergent principal value at \(0\). Indeed, for
\(E=\{1/2<\rho<1,\ |z|\ge\rho/2\}\), each \(\delta_{2^{-j}}E\),
\(j\ge0\), contributes \(c\,2^{-j(2d_0-\sigma)}\), \(c>0\), to
\(-\Lsm\phi(0)\). For \(Q>\sigma\) and \(q=\sigma\le d_0\),
Lemma~\ref{lem:stability}\textup{(1)} extends the inequality for positive
supersolutions on \(\HH\setminus\{0\}\) to characteristic lower tests
with \(D\phi\ne0\).

We call \(u=U(\rho)\) \emph{radial} and \(u=V(|z|,t)\)
\emph{cylindrically symmetric}. In the latter class, evenness in \(t\)
means \(u=W(|z|,|t|)\). Write \(p_+=\max\{p,0\}\). For \(Q>\sigma\), set
\[
 \gamma=\frac{Q-\sigma}{d_0},\qquad
 S_Q(p,q)=(Q-\sigma)p+(Q-\sigma+d_0)q.
\]
The scaling \(u(x)\mapsto R^\gamma u(\delta_R x)\) preserves \(M\)
if and only if
\begin{equation}\label{eq:balance}
 S_Q(p,q)-Qd_0=d_0\{\gamma(p+q-d_0)-(\sigma-q)\}=0 .
\end{equation}

\Needspace*{7\baselineskip}
\smallskip\noindent\textit{Harnack inequality and Liouville theorems.}
Subtracting \(\inf u\) introduces a shift in the power nonlinearity.
The estimate below is uniform in this shift.

\begin{thm}[Local Harnack inequality and Liouville theorem]\label{th:har}
Let \(\tau\ge0\), \(T>0\) and \(x_0\in\HH\). Suppose \(u\in\tail\) is
nonnegative almost everywhere on \(\HH\) and is a positive viscosity
solution of
\begin{equation}\label{eq:shifted}
 \Lsm u=M(\tau+u)^p|\gh u|^q\quad\text{in } B_{2T}(x_0).
\end{equation}
There exists \(C=C(n,m,s,p,q)\ge1\) such that
\begin{equation}\label{eq:harn}
 \sup_{B_T(x_0)}u\le C\av{u^{d_0}}{B_{3T/2}(x_0)}^{1/d_0}
                    \le C^2\inf_{B_T(x_0)}u ,
 \qquad \av{g}{B}=\frac1{|B|}\int_B g .
\end{equation}
The constant \(C\) is independent of \(M,\kr,\tau,x_0,T\) and the size
of the tail. More generally, suppose that the viscosity inequalities
hold with coefficient \(M_-\) at lower contacts and \(M_+\) at upper
contacts, where \(0<M_-\le M_+\). With
\(K=(M_+/M_-)^{Q/(qd_0)}\), we then have
\[
 \sup_{B_T(x_0)}u\le CK\av{u^{d_0}}{B_{3T/2}(x_0)}^{1/d_0}
                   \le C^2 K\inf_{B_T(x_0)}u .
\]
For all \(p\in\RR\) and \(q>0\), every positive entire viscosity
solution of~\eqref{eq:main} is constant.
\end{thm}

\begin{thm}[Liouville theorem for continuous sources]\label{th:source}
Let \(f:(0,\infty)\to(0,\infty)\) be continuous. Every bounded positive
entire viscosity solution of
\begin{equation}\label{eq:source}
 \Lsm u=M f(u)|\gh u|^q
\end{equation}
is constant. For positive entire viscosity solutions in \(\tail\),
the boundedness assumption can be omitted in either of the following cases.
\begin{enumerate}
\item[\textup{(i)}] \(Q\le\sigma\).
\item[\textup{(ii)}] \(Q>\sigma\) and there is an exponent
\(\theta\in[0,q/\gamma)\) such that for every \(L>1\) there is a
constant \(C_L<\infty\) satisfying
\begin{equation}\label{eq:growth}
 f(t)\le C_L r^\theta f(r)\qquad(1\le r\le t\le Lr).
\end{equation}
\end{enumerate}
\end{thm}
With \(Q\) in place of the Euclidean dimension, the bound
in~\cite[Theorem~1.2]{LS} becomes \(\theta<\min\{q,\sigma\}/\gamma\).
For \(q>\sigma\), Section~\ref{sec:general} gives a source satisfying
\eqref{eq:growth} beyond that range. We do not claim optimality of
\(q/\gamma\).

\setlength{\abovedisplayskip}{5pt plus 2pt minus 2pt}
\setlength{\belowdisplayskip}{5pt plus 2pt minus 2pt}
\Needspace*{7\baselineskip}
\smallskip\noindent\textit{Sharp thresholds for supersolutions.}
To define the sharp coefficients, assume \(Q>\sigma\) and
\(\sigma\le d_0\). For \(0<b<\gamma\), \(\xi\in\RR\) and
\(x=(z,t)\ne0\), set
\[
 \begin{aligned}
 T_b(\xi)&=\frac{1-e^{-b\xi}}b, & G_b(\xi)&=\jm(T_b(\xi)),\\
 P_0(x)&=-\log\rho(x), & W_\psi(x)&=P_0(x)+\psi(|z|/\rho(x)).
 \end{aligned}
\]
Set \(T_0(\xi)=\xi\) and \(G_0=\jm\). Denote by \(\op^b_r[\phi,W]\)
the operator in Definition~\ref{def:visc} with \(G_b\) in place of
\(\jm\). For \(0<b<\gamma\), define
\begin{equation}\label{eq:angularformula}
 \mathfrak c(b)=\sup_\psi\ \inf_{\omega,r,\phi}
 \frac{\op^b_r[\phi,W_\psi](\omega)}{|\gh\phi(\omega)|^\sigma}.
\end{equation}
Here \(\psi\) ranges over bounded lower semicontinuous functions on
\([0,1]\) with \(\min\psi=0\). The infimum runs over \(\omega\in\Sigma\),
\(0<r<1/2\) and noncharacteristic lower tests \(\phi\) for \(W_\psi\)
at \(\omega\) in \(B_r(\omega)\), of class \(C^2\) near
\(\overline{B_r(\omega)}\). Such triples exist for every admissible
\(\psi\), and the supremum in~\eqref{eq:angularformula} is attained.

For \(0\le b<\gamma\), let \(D_b(\omega)\) be the right-hand side
of~\eqref{eq:operator} at \(\omega\) for \(u=P_0\), with \(G_b\) in
place of \(\jm\). Since \(|\gh P_0(\omega)|=|z|\) on \(\Sigma\), set
\begin{equation}\label{eq:radquot}
 R_b=\inf_{\substack{\omega=(z,t)\in\Sigma\\|z|>0}}
           \frac{D_b(\omega)}{|z|^\sigma},\qquad 0\le b<\gamma .
\end{equation}
The sharp coefficients are
\begin{equation}\label{eq:threshold}
 \begin{array}{lll}
 M_H=\displaystyle\max_{0<b<\gamma} b^{d_0-\sigma}\mathfrak c(b),&
 M_{\rm rad}=\displaystyle\max_{0<b<\gamma} b^{d_0-\sigma}R_b
 &(\sigma<d_0),\\[5pt]
 \Lambda_H=\displaystyle\lim_{b\downarrow0}\mathfrak c(b),&
 \Lambda_{\rm rad}=R_0 &(\sigma=d_0).
 \end{array}
\end{equation}
All four depend linearly on \(\kr\). We make no uniqueness claim for
the optimizing profiles.

\begin{thm}[Supersolutions with a prescribed infimum]\label{th:infima}
If \(Q\le\sigma\), every nonnegative entire supersolution of
\(\Lsm u\ge0\) is constant. Suppose \(Q>\sigma\), let \(a\ge0\)
and set \(h_0=d_0-\sigma\). A nonconstant positive supersolution
of~\eqref{eq:main} with infimum \(a\) exists if and only if the
corresponding entry holds.
\[
\renewcommand{\arraystretch}{1.30}
\setlength{\arraycolsep}{4pt}
\begin{array}{c|c|c}
 & a=0 & a>0\\ \hline
 0<q<\sigma & S_Q(p,q)>Qd_0 & S_Q(0,q)>Qd_0\\
 q=\sigma<d_0 & p>h_0\ \text{or}\ (p=h_0,\ M\le M_H)&\text{never}\\
 q=\sigma=d_0 & p>0\ \text{or}\ (p=0,\ M<\Lambda_H) &
 \begin{cases} Ma^p\le\Lambda_H & p<0,\\ Ma^p<\Lambda_H & p\ge0 \end{cases}\\
 q=\sigma>d_0 &\text{always}&\text{always}\\
 q>\sigma &\text{always}&\text{always}
\end{array}
\]
In each admissible case one can choose a bounded, locally Lipschitz
supersolution \(u\) that is invariant under unitary rotations, even
in \(t\) and nonincreasing along each dilation ray, with
\(u(x)\to a\) as \(\rho(x)\to\infty\).
\end{thm}
\par\endgroup

\begingroup
\linespread{1.20}\selectfont
\setlength{\parskip}{1pt plus 1.6pt}
\setlength{\abovedisplayskip}{8pt plus 3.5pt minus 2pt}
\setlength{\belowdisplayskip}{8pt plus 3.5pt minus 2pt}
\begin{thm}[Radial thresholds and strict angular gain]\label{th:radial}
Let \(Q>\sigma\). For supersolutions of the form \(u(x)=U(\rho(x))\), the table in
Theorem~\ref{th:infima} holds with \(M_{\rm rad},\Lambda_{\rm rad}\)
in place of \(M_H,\Lambda_H\). The coefficients in~\eqref{eq:threshold}
are positive and finite in their respective ranges. The maxima defining
\(M_H\) and \(M_{\rm rad}\) are attained in \(0<b<\gamma\). For \(\sigma\le d_0\) one has
\(\mathfrak c(b)>R_b\) for every \(0<b<\gamma\), and
\[
 M_H>M_{\rm rad}\quad(\sigma<d_0),\qquad
 \Lambda_H>\Lambda_{\rm rad}\quad(\sigma=d_0).
\]
\end{thm}
The two strict inequalities give nonempty intervals of coefficients
\begin{equation}\label{eq:intervals}
 \begin{array}{ll}
 M_{\rm rad}<M\le M_H & (q=\sigma<d_0,\ p=d_0-\sigma),\\
 \Lambda_{\rm rad}\le M<\Lambda_H & (q=\sigma=d_0,\ p=0).
 \end{array}
\end{equation}
For each \(M\) in~\eqref{eq:intervals}, a bounded nonconstant positive
supersolution with infimum zero exists, while every positive radial
supersolution is constant.

\Needspace*{7\baselineskip}
\smallskip\noindent\textit{Weak supersolutions and further consequences.}
We use the pairing
\[
 \form(u,\xi)=\frac{\kr}{2}\iint_{\HH\times\HH}
           \frac{\jm(u(x)-u(y))(\xi(x)-\xi(y))}{d(x,y)^{Q+\sigma}}\dd x\dd y .
\]
A positive continuous \(u\in\tail\cap W^{s,m}_{\rm loc}(\HH)
\cap W^{1,1}_{H,\rm loc}(\HH)\) is a weak supersolution of~\eqref{eq:main}
if \(u^p|\gh u|^q\in L^1_{\rm loc}\) and
\begin{equation}\label{eq:weak}
 \form(u,\xi)\ge M\int_{\HH}u^p|\gh u|^q\xi\dd x
 \qquad(0\le \xi\in C_c^\infty(\HH)).
\end{equation}
The horizontal derivatives are understood in the distributional
sense. A weak solution satisfies~\eqref{eq:weak} with equality for
every \(\xi\in C_c^\infty(\HH)\).

\begin{thm}[Continuous weak supersolutions]\label{th:weak}
\leavevmode
\begin{enumerate}
\item[\textup{(i)}] Let \(q\ge1\). Every positive continuous weak
supersolution satisfies all noncharacteristic lower tests. The
existence criteria in Theorems~\ref{th:infima} and~\ref{th:radial}
remain necessary and sufficient in this class, with the same sharp
coefficients and endpoint conditions.
\item[\textup{(ii)}] For every \(q>0\), the supersolutions in the
existence statements of Theorems~\ref{th:infima} and~\ref{th:radial}
can be chosen to satisfy the weak inequality~\eqref{eq:weak}.
\end{enumerate}
\end{thm}

For weak solutions, continuity of the horizontal derivatives yields
both viscosity inequalities for every \(q>0\).

\par\endgroup

\begingroup
\linespread{1.14}\selectfont
\begin{cor}[Pointwise, weak and nonnegative solutions]\label{cor:classical}
Let \(p\in\RR\) and \(q>0\). The Liouville conclusion of
Theorem~\ref{th:har} extends to positive entire pointwise solutions
of~\eqref{eq:main} in \(\CH\) with finite principal values and to
positive entire weak solutions in \(\CH\cap W^{s,m}_{\rm loc}(\HH)\cap\tail\).
If \(p\ge0\), the conclusion holds for nonnegative viscosity, pointwise
and weak solutions in the respective classes, with \(u^0=1\).
\end{cor}
Here \(\CH\) consists of continuous functions with continuous first
horizontal derivatives.

\begin{cor}[Unrestricted infima and a general coefficient]\label{cor:group}
Suppose \(Q>\sigma\).
\begin{enumerate}
\item If \(0<q<\sigma\), all positive viscosity supersolutions
of~\eqref{eq:main} are constant if and only if \(S_Q(p_+,q)\le Qd_0\).
For \(q\ge1\) the same assertion holds for continuous weak supersolutions.
\item If \(q=\sigma=d_0\) and \(f>0\) is continuous on \((0,\infty)\),
there exists a nonconstant positive viscosity supersolution of
\(\Lsm u\ge M f(u)|\gh u|^q\) if and only if \(M\inf_{t>0} f(t)<\Lambda_H\).
\end{enumerate}
\end{cor}

For viscosity supersolutions, Corollary~\ref{cor:group}\textup{(1)}
recovers the criterion of~\cite[Theorem~1.3]{LS} with the Euclidean
dimension replaced by \(Q\). For \(q=\sigma\), the intervals
in~\eqref{eq:intervals} show that the radial criterion alone does
not characterize existence on \(\HH\).

\subsection{Outline of the proofs}
Since \(\gh(\rho^\ell)\) vanishes on the central axis, we use the
lower envelope in~\eqref{eq:F}. Every active branch away from the
identity has horizontal slope at least \(\rho^{\ell-1}/2\). If the
solution is nonconstant in the smaller ball, moving the center yields
a noncharacteristic contact and a tail estimate (Section~\ref{sec:prelim}).

In Section~\ref{sec:contacts}, we compare the infimal convolution at
radii \(r\) and \(r/2\). The upper and lower contact inequalities
eliminate the common coefficient before summation over dyadic scales.
For powers this gives a ball of positivity of fixed relative radius.
For general \(f\), a barrier obtained by Kor\'anyi inversion controls
the distance to the next dyadic level. Under the summability condition
of Proposition~\ref{prop:series}, unboundedness would force all large
levels to occur in a compact ball.

In Section~\ref{sec:super}, lower relaxed limits yield the necessary
angular profiles. Lowering the logarithmic profile near the poles
increases the nonlocal term away from them and gives the strict
inequalities in Theorem~\ref{th:radial}. For \(q=\sigma<d_0\) and
\(p=d_0-\sigma\), an optimizing profile yields a nonconstant supersolution
at \(M=M_H\). For \(q=\sigma=d_0\) and \(p=0\), exterior comparison
rules out such supersolutions at \(M=\Lambda_H\).

Section~\ref{sec:weak} uses convexity of \(\zeta\mapsto|\zeta|^q\)
for \(q\ge1\) to pass from weak supersolutions to viscosity inequalities.
To construct weak supersolutions, we take minima over translations
and dilations. A fourth-power penalty in the translation variable gives
local semiconcavity and hence a lower bound for the symmetrized
truncated integrals. Appendix~\ref{sec:operator} identifies the
conformal normalization for \(m=2\).
\par\endgroup

\linespread{1.16}\selectfont
\section{Noncharacteristic contacts and local estimates}\label{sec:prelim}
\subsection{The Heisenberg group}\label{sec:group}
We follow Folland and Stein~\cite{FS} for the general terminology
of homogeneous groups and use the vector fields of~\cite{FGMT}.
For \(\xi=(z,t)\), \(\eta=(w,\tau)\in\CC^n\times\RR\), the product,
inverse and dilations are
\[
 \xi\eta=(z+w,t+\tau+2\operatorname{Im}(z\cdot\overline w)),\qquad
 \xi^{-1}=(-z,-t),\qquad \delta_r\xi=(rz,r^2t),\quad r>0 .
\]
Here \(z\cdot\overline w=\sum_{j=1}^nz_j\overline w_j\).
We identify \(\CC^n\) with \(\RR^{2n}\) and write
\(\langle z,w\rangle=\operatorname{Re}(z\cdot\overline w)\).
The identity is \(0=(0,0)\), the center is
\(\{(0,t):t\in\RR\}\), and left translation by \(\xi\) sends
\(h\) to \(\xi h\). We also use \(x,y\) for points of \(\HH\)
when coordinates are not displayed.

Each \(\delta_r\) is a group automorphism. Its Jacobian is
\(r^{2n}r^2=r^Q\), where \(Q=2n+2\). Recall that
\[
 \rho(z,t)=(|z|^4+t^2)^{1/4},\qquad
 \rho(\xi^{-1})=\rho(\xi),\qquad \rho(\delta_r\xi)=r\rho(\xi).
\]

\Needspace*{5\baselineskip}
The identity
\[
 |z+w|^2+i\big(t+\tau+2\operatorname{Im}(z\cdot\overline w)\big)
 =(|z|^2+it)+(|w|^2+i\tau)+2z\cdot\overline w
\]
gives \(\rho(\xi\eta)^2\le \rho(\xi)^2+\rho(\eta)^2+2|z||w|
\le(\rho(\xi)+\rho(\eta))^2\). Thus
\(d(\xi,\eta)=\rho(\xi^{-1}\eta)\) is a left-invariant distance, and
\[
 d(x\delta_r\xi,x\delta_r\eta)=r\,d(\xi,\eta),\qquad
 B_r(x)=\{\eta:d(x,\eta)<r\},\qquad B_r=B_r(0).
\]
Thus \(B_r(x)=x\delta_r B_1\), and closed balls are compact.
Lebesgue measure \(\mathrm d\xi\) is invariant under both left and
right translations, which have unit Jacobian, and under group inversion \(\xi\mapsto\xi^{-1}\).
Writing \(|E|\) for Haar measure and
\(\omega_Q=|B_1|\), we obtain
\[
 |B_r(x)|=\omega_Q r^Q,\qquad
 \av{w}{B}=\frac{1}{|B|}\int_B w(\eta)\dd\eta,\qquad
 \int_{\HH}g(\rho(h))\dd h=Q\omega_Q\int_0^\infty g(r)r^{Q-1}\dd r .
\]
The last identity follows by integrating against the distribution
function \(r\mapsto |B_r|\) and holds for every nonnegative measurable
\(g\). In particular, spheres have Haar measure zero.

Write \(z=x'+iy'\) with \(x',y'\in\RR^n\). The horizontal space at the
identity is \(\RR^{2n}\times\{0\}\). Its left translates are spanned by
the orthonormal frame
\[
 X_j=\partial_{x'_j}+2y'_j\partial_t,\qquad
 Y_j=\partial_{y'_j}-2x'_j\partial_t,\qquad 1\le j\le n .
\]
With \(\mathsf T=2\partial_t\), the commutation relations are
\[
 [X_j,Y_k]=-2\delta_{jk}\mathsf T,\qquad
 [X_j,X_k]=[Y_j,Y_k]=[X_j,\mathsf T]=[Y_j,\mathsf T]=0 .
\]
Thus the horizontal fields and their first brackets span the tangent
space. We take
\[
 Z_j=\tfrac12(X_j-iY_j),\qquad Z_{\bar j}=\overline{Z_j},\qquad
 [Z_j,Z_{\bar k}]=-i\delta_{jk}\mathsf T .
\]
In these conventions the sub-Laplacian is
\[
 \Delta_b=\tfrac12\sum_{j=1}^n(X_j^2+Y_j^2)
          =\sum_{j=1}^n(Z_j Z_{\bar j}+Z_{\bar j}Z_j).
\]
We write \(D,D^2\) for the ordinary gradient and Hessian in real
coordinates. An unadorned \(C^k\) refers to these coordinates. With
\(\J z=(y',-x')\) and \(\nabla_z\) the real gradient in \(\RR^{2n}\),
\[
 \gh f=(X_1 f,\ldots,X_n f,Y_1 f,\ldots,Y_n f)
       =\nabla_z f+2\J z\,\partial_t f .
\]
For real \(f\), \(|\gh f|^2=4\sum_j |Z_j f|^2\). For
\(e\in\RR^{2n}\) and \(\xi=(z,t)\ne0\),
\[
 \left.\frac{\mathrm d}{\mathrm d a}f\big(\xi(ae,0)\big)\right|_{a=0}
 =\langle\gh f(\xi),e\rangle,\qquad
 \gh\rho=\frac{|z|^2z+t\J z}{\rho^3},\qquad
 |\gh\rho|=\frac{|z|}{\rho}.
\]
The first identity also holds at the origin. It follows by
differentiating the central coordinate of \(\xi(ae,0)\), whose
derivative is \(2\langle\J z,e\rangle\). Moreover,
\[
 \begin{aligned}
 4\rho^3\gh\rho &=4|z|^2z+4t\J z,\\
 \rho^6|\gh\rho|^2&=|z|^6+2t|z|^2\langle z,\J z\rangle+t^2|z|^2
 =|z|^2\rho^4.
 \end{aligned}
\]

We write \(c,C\) for positive constants whose values may change from
line to line. In the local estimates of Sections~\ref{sec:prelim}
and~\ref{sec:contacts}, the structural parameters are \(n,m,s\) and,
for the power source, \(p,q\). We specify any further dependence where
it occurs. The Harnack constant in~\eqref{eq:harn} is independent of
\(M,\kr\) and \(\tau\). In estimates for a single supersolution we
retain its normalization and the ratio \(M/\kr\) whenever they enter
the bound.

\subsection{Tail integrals and principal value estimates}\label{sec:tail}
We define the principal value at \(h=0\) by deleting \(B_\varepsilon\)
and letting \(\varepsilon\downarrow0\). At \(\xi\) we delete
\(B_\varepsilon(\xi)\). We treat the tail and the
singularity separately.

\begin{lemma}\label{lem:tail}
Fix a compact set \(K\subset\HH\) and \(r>0\). For \(w\in\tail\),
\[
 \sup_{\xi\in K}\int_{\rho(h)\ge r}
 \frac{|w(\xi h)|^{m-1}}{\rho(h)^{Q+sm}}\dd h\le C_{K,r}\Tm(w).
\]
Constants belong to \(\tail\). If \(w\) is bounded on \(K\), the integral
over \(\rho(h)\ge r\) with numerator
\(|\jm(w(\xi)-w(\xi h))|\) is bounded uniformly for \(\xi\in K\).
\end{lemma}
\begin{prf}
For \(K\subset B_{R_K}\), \(R_K\ge1\), set \(\eta=\xi h\). Then
\[
 \begin{aligned}
 \rho(\eta)>2R_K &\ \Longrightarrow\
 d(\xi,\eta)\ge\rho(\eta)-\rho(\xi)\ge\tfrac12\rho(\eta),\\
 \rho(\eta)\le2R_K,\quad d(\xi,\eta)\ge r
 &\ \Longrightarrow\
 d(\xi,\eta)^{-Q-sm}\le r^{-Q-sm}.
 \end{aligned}
\]
In both cases, for \(\eta\ne\xi\),
\[
 \frac{\mathbf1_{\{d(\xi,\eta)\ge r\}}}{d(\xi,\eta)^{Q+sm}}
 \le \frac{\max\{2^{Q+sm+1},r^{-Q-sm}(1+(2R_K)^{Q+sm})\}}
 {1+\rho(\eta)^{Q+sm}} .
\]
Multiplication by \(|w(\eta)|^{m-1}\) and integration give the first
assertion. For the others, radial integration yields
\[
 \begin{aligned}
 \int_{\rho(h)\ge r}\rho(h)^{-Q-sm}\dd h
 &=Q\omega_Q\int_r^\infty t^{-1-sm}\dd t=\frac{Q\omega_Q}{sm}r^{-sm},\\
 \int_{\HH}\frac{\dd h}{1+\rho(h)^{Q+sm}}
 &\le\omega_Q+\frac{Q\omega_Q}{sm}.
 \end{aligned}
\]
For \(a,b\in\RR\), concavity of \(t^{m-1}\) on \([0,\infty)\) when
\(1<m\le2\), and convexity when \(m\ge2\), give
\[
 |\jm(a-b)|\le (|a|+|b|)^{m-1}
 \le 2^{\max\{m-2,0\}}(|a|^{m-1}+|b|^{m-1}).
\]
Apply this to \(a=w(\xi)\) and \(b=w(\xi h)\).
\end{prf}

When \(m=2\), pairing inverse increments gives the second difference
that will also appear in the extension formula in Appendix~\ref{sec:operator}.

\begin{lemma}\label{lem:linear}
Let \(K\subset\HH\) be compact, \(\zeta\in K\) and \(0<r\le1\). If \(\phi\) is of class \(C^2\) in a neighborhood of \(\overline{B_r(\zeta)}\), then
\[
 \left|\pv\!\int_{\rho(h)<r}
 \frac{\phi(\zeta)-\phi(\zeta h)}{\rho(h)^{Q+2s}}\dd h\right|
 \le C_K\|D^2\phi\|_{L^\infty(B_r(\zeta))}r^{2-2s}.
\]
The same bound holds for the integral over
\(\varepsilon<\rho(h)<r\), uniformly for \(0<\varepsilon<r\).
\end{lemma}
\begin{prf}
Write \(\zeta=(z,t)\) and \(h=(w,\tau)\). Setting \(M_\zeta h=(w,\tau+2\operatorname{Im}(z\cdot\overline w))\), we have in real coordinates
\[
 \zeta h=\zeta+M_\zeta h,\qquad \zeta h^{-1}=\zeta-M_\zeta h .
\]
For \(\rho(h)<r\le1\), the bounds \(|w|\le\rho(h)\) and \(|\tau|\le\rho(h)^2\) imply \(|M_\zeta h|\le C_K\rho(h)\). For \(|\theta|\le1\), we have
\[
 d(\zeta,\zeta+\theta M_\zeta h)^4=\theta^4|w|^4+\theta^2\tau^2\le\rho(h)^4<r^4 .
\]
On the annulus \(\varepsilon<\rho(h)<r\), we pair \(h\) with \(h^{-1}\). Set \(g_h(\theta)=\phi(\zeta+\theta M_\zeta h)\). Taylor's formula gives
\[
 \begin{aligned}
 2\phi(\zeta)-\phi(\zeta h)-\phi(\zeta h^{-1})
   &=-\int_{-1}^1(1-|\theta|)g_h''(\theta)\dd\theta,\\
 |g_h''(\theta)|&\le\|D^2\phi\|_{L^\infty(B_r(\zeta))}|M_\zeta h|^2.
 \end{aligned}
\]
The symmetrized integral is therefore absolutely convergent, and
\[
 \begin{aligned}
 \left|\pv\!\int_{\rho(h)<r}\frac{\phi(\zeta)-\phi(\zeta h)}{\rho(h)^{Q+2s}}\dd h\right|
 &\le \frac12\int_{\rho(h)<r}
 \frac{|2g_h(0)-g_h(1)-g_h(-1)|}{\rho(h)^{Q+2s}}\dd h\\
 &\le C_K\|D^2\phi\|_\infty Q\omega_Q\int_0^r t^{1-2s}\dd t
 \le C_K\|D^2\phi\|_\infty r^{2-2s}.
 \end{aligned}
\]
\end{prf}

When \(1<m<2\), the derivative of \(\jm\) is singular at zero. Even
for a nonzero horizontal gradient \(b\), its projection \(b\cdot w\)
vanishes on a hyperplane of horizontal increments \(w\).
The following estimate integrates the singular factor over each annulus
before summing in the radius. Its uniformity with respect to the inner
cutoff will be used in Section~\ref{sec:barrier}.

\begin{lemma}\label{lem:pv}
Let \(K\subset\HH\) be compact, \(\zeta\in K\) and \(0<r\le1\).
Suppose that \(\phi\) is of class \(C^2\) in a neighborhood of
\(\overline{B_r(\zeta)}\), with \(\|\phi\|_{C^2(\overline{B_r(\zeta)})}\le A_\phi\).
If \(1<m<2\), assume also that \(|\gh\phi(\zeta)|\ge a_0>0\).
Then for \(1/2\le\nu<1\) and \(0<r'\le r\),
\[
 \left|\int_{\nu r'<\rho(h)<r'}
 \frac{\jm(\phi(\zeta)-\phi(\zeta h))}{\rho(h)^{Q+sm}}\dd h\right|
 \le C (r')^{m-sm}.
\]
The integral over \(\varepsilon<\rho(h)<r\) has absolute value
at most \(Cr^{m-sm}\) for \(0<\varepsilon<r\), and the principal
value over \(\rho(h)<r\) exists. The constants depend only on
\(n,s,m,K,A_\phi\) and, for \(1<m<2\), on \(a_0\).
\end{lemma}
\begin{prf}
Let \(\zeta=(z,t_\zeta)\), \(k=(w,\tau)\), \(h=\delta_{r'} k\) and
\(\mathcal A_\nu=\{k:\nu<\rho(k)<1\}\). For \(k\in\mathcal A_\nu\),
\[
 \begin{aligned}
 \zeta\delta_{r'} k &=\zeta+v_{r'},\qquad
 v_{r'}=(r'w,2r'\operatorname{Im}(z\cdot\overline w)+(r')^2\tau),\\
 |v_{r'}|&\le C_K r',\qquad
 d(\zeta,\zeta+\theta v_{r'})^4
 =(r')^4(\theta^4|w|^4+\theta^2\tau^2)<(r')^4\quad(0\le\theta\le1).
 \end{aligned}
\]
Put \(b=\gh\phi(\zeta)\). Taylor's formula on this segment gives
\[
 \begin{aligned}
 \phi(\zeta)-\phi(\zeta\delta_{r'} k)&=X+E,\qquad X=-r'\,b\cdot w,\\
 E&=-(r')^2\tau\,\partial_t\phi(\zeta)
 -\int_0^1(1-\theta)D^2\phi(\zeta+\theta v_{r'})[v_{r'},v_{r'}]\dd\theta .
 \end{aligned}
\]
Here \(\partial_t\) differentiates the central coordinate. Thus
\(|X|\le C_{K,A_\phi}r'\), \(|E|\le C_{K,A_\phi}(r')^2\). Since \(\jm\) is odd,
group inversion of \(k\) yields
\[
 \int_{\mathcal A_\nu}\frac{\jm(X)}{\rho(k)^{Q+sm}}\dd k
 =-\int_{\mathcal A_\nu}\frac{\jm(X)}{\rho(k)^{Q+sm}}\dd k=0.
\]
The change of variables \(h=\delta_{r'} k\) now gives
\[
 \int_{\nu r'<\rho(h)<r'}
 \frac{\jm(\phi(\zeta)-\phi(\zeta h))}{\rho(h)^{Q+sm}}\dd h
 =(r')^{-sm}\int_{\mathcal A_\nu}
 \frac{\jm(X+E)-\jm(X)}{\rho(k)^{Q+sm}}\dd k .
\]

For \(|E|\le |X|/2\) and \(X\ne0\), the segment from \(X\) to \(X+E\)
stays at distance at least \(|X|/2\) from zero. Hence
\[
 |\jm(X+E)-\jm(X)|
 =(m-1)|E|\int_0^1|X+\theta E|^{m-2}\dd\theta
 \le C_m |E||X|^{m-2}.
\]
If \(|E|>|X|/2\), then \(|X|<2|E|\), \(|X+E|<3|E|\) and
\[
 |\jm(X+E)-\jm(X)|\le(3^{m-1}+2^{m-1})|E|^{m-1}.
\]
In the first case \(|X|+|E|\) is comparable to \(|X|\), and in
the second to \(|E|\). Combining the two bounds yields
\[
 |\jm(X+E)-\jm(X)|\le C_m|E|(|X|+|E|)^{m-2},
\]
where the right side is taken to be zero if \(X=E=0\).

For \(m\ge2\), this gives the bound \(C(r')^2(r'+(r')^2)^{m-2}\le C(r')^m\).
For \(1<m<2\) and \(b\cdot w\ne0\), the exponent \(m-2\) is negative,
so the estimate becomes
\[
 |\jm(X+E)-\jm(X)|
 \le C |E||X|^{m-2}
 \le C (r')^m|b\cdot w|^{m-2}.
\]
The excluded hyperplane is null since \(|b|\ge a_0\).
Rotate only the horizontal integration variable \(w\) so that
\(b\cdot w=|b|w_1\). The set \(\mathcal A_\nu\) is invariant under
this rotation. As \(\mathcal A_\nu\subset[-1,1]^{2n+1}\),
\[
 \begin{aligned}
 \int_{\mathcal A_\nu}|b\cdot w|^{m-2}\dd k
 &\le 2^{2n}|b|^{m-2}\int_{-1}^1|w_1|^{m-2}\dd w_1\\
 &=\frac{2^{2n+1}}{m-1}|b|^{m-2}
 \le\frac{2^{2n+1}}{m-1}a_0^{m-2}.
 \end{aligned}
\]
Since \(\rho(k)^{-Q-sm}\le2^{Q+sm}\) on the annulus, both cases
give the bound \(C(r')^{m-sm}\) for the absolute value of the integral.

Let \(r_j=2^{-j}r\) and choose \(N\ge0\) so that
\(r_{N+1}\le\varepsilon<r_N\). Sum over the annuli with outer
radii \(r_0,\ldots,r_{N-1}\) and the final annulus with outer
radius \(r_N\) and ratio \(\varepsilon/r_N\). The resulting bound is
\[
 C\sum_{j=0}^{N} r_j^{m-sm}
 \le \frac{Cr^{m-sm}}{1-2^{-(m-sm)}}.
\]
Applying the same estimate with \(r\) replaced by \(\varepsilon\)
bounds the difference between any two truncations at radii
\(0<\varepsilon'<\varepsilon\) by \(C\varepsilon^{m-sm}\).
Since \(m-sm=m(1-s)>0\), the Cauchy criterion proves the assertion.
\end{prf}

We next prove continuity assuming smoothness only near the points
of evaluation. Write
\[
 \mathcal L_{s,m}^{\varepsilon}w(\xi)=
 \kr\int_{d(\xi,\eta)>\varepsilon}
 \frac{\jm(w(\xi)-w(\eta))}{d(\xi,\eta)^{Q+sm}}\dd\eta .
\]

\begin{lemma}\label{lem:uniform}
Let \(w\in\tail\) be \(C^2\) on an open set \(\Omega\). For \(1<m<2\)
suppose that \(\gh w\ne0\) on \(\Omega\). Then
\(\mathcal L_{s,m}^{\varepsilon}w\) converges locally uniformly in
\(\Omega\) to a continuous function. For \(\chi\in C_c^\infty(\Omega)\)
and any compact \(K\subset\Omega\),
\[
 \lim_{\lambda\to0}\sup_{\xi\in K}
 |\Lsm(w+\lambda\chi)(\xi)-\Lsm w(\xi)|=0 .
\]
\end{lemma}
\begin{prf}
Choose \(0<r_0\le1\) such that the closed \(r_0\)-neighborhood of \(K\)
is compact in \(\Omega\), and set \(w_\lambda=w+\lambda\chi\).
For \(1<m<2\), let \(2a_0=\min_K|\gh w|\). For
\(|\lambda|\le\lambda_0\) with
\(\lambda_0(1+\|\gh\chi\|_\infty)\le a_0\),
\[
 |\gh w_\lambda|\ge 2a_0-|\lambda|\|\gh\chi\|_\infty\ge a_0
 \quad\text{on }K .
\]
For \(m\ge2\) take \(\lambda_0=1\). In either case the \(C^2\) bounds
on the closed neighborhood are uniform. Lemma~\ref{lem:pv} implies
\[
 \sup_{|\lambda|\le\lambda_0}\sup_{\xi\in K}
 |\mathcal L_{s,m}^{\varepsilon'}w_\lambda(\xi)
  -\mathcal L_{s,m}^{\varepsilon}w_\lambda(\xi)|
 \le C\varepsilon^{m-sm}
 \quad(0<\varepsilon'<\varepsilon\le r_0).
\]
For fixed \(\varepsilon>0\), Lemma~\ref{lem:tail} bounds the integrand
in absolute value, uniformly on \(K\times[-\lambda_0,\lambda_0]\), by
\[
 C_{K,\varepsilon}\frac{1+|w(\eta)|^{m-1}+|\chi(\eta)|^{m-1}}
                              {1+\rho(\eta)^{Q+sm}} .
\]
If \(\xi_j\to\xi\) and \(\lambda_j\to\lambda\), the integrands
converge for almost every \(\eta\), since
\(\partial B_\varepsilon(\xi)\) is null. Dominated convergence gives
joint continuity at a fixed cutoff. The uniform Cauchy estimate
passes continuity to the limit, and uniform continuity on the compact
parameter set gives the claim.
\end{prf}

At \(\gh\phi(\zeta)=0\), the same Taylor expansion yields
\(|\phi(\zeta)-\phi(\zeta h)|\le C\rho(h)^2\) locally. In particular, if
\(2(m-1)>sm\), then for small \(r\)
\[
 \int_{\rho(h)<r}\frac{|\jm(\phi(\zeta)-\phi(\zeta h))|}{\rho(h)^{Q+sm}}\dd h
 \le C Q\omega_Q\int_0^r \tau^{2(m-1)-sm-1}\dd\tau
 =\frac{CQ\omega_Q r^{2(m-1)-sm}}{2(m-1)-sm}.
\]
For \(2(m-1)\le sm\), the principal value may diverge at a
characteristic point even for \(\phi\in C_c^\infty(\HH)\), as in
Section~\ref{sec:classes}. Definition~\ref{def:visc} requires only
noncharacteristic tests. Sections~\ref{sec:radial} and~\ref{sec:angular}
extend the test inequalities under additional hypotheses.

\subsection{Viscosity solutions and their basic properties}\label{sec:visc}
For the local viscosity framework see Crandall, Ishii and Lions~\cite{CIL}.
Following the nonlocal formulation of Barles and Imbert~\cite{BI}
and Caffarelli and Silvestre~\cite{CSvisc}, we use the test function
inside the contact ball and the values of the solution outside it.
Let \(w\in\tail\) be finite, \(\xi\in\HH\) and \(r>0\).
Suppose that \(\phi\) is \(C^2\) in a neighborhood of
\(\overline{B_r(\xi)}\), \(\phi(\xi)=w(\xi)\) and \(\gh\phi(\xi)\ne0\). Set
\[
\begin{aligned}
 \op_r[\phi,w](\xi)
 &=\kr\,\pv\!\int_{\rho(h)<r}
   \frac{\jm(\phi(\xi)-\phi(\xi h))}{\rho(h)^{Q+sm}}\dd h\\
 &\quad+\kr\int_{\rho(h)\ge r}
   \frac{\jm(w(\xi)-w(\xi h))}{\rho(h)^{Q+sm}}\dd h .
\end{aligned}
\]
Both terms are finite by Lemmas~\ref{lem:tail} and~\ref{lem:pv}.
If \(r>1\), one applies Lemma~\ref{lem:pv} in \(B_1(\xi)\) and integrates
the remaining bounded difference on the annulus.

\begin{defn}\label{def:visc}
Let \(I\subset\RR\) be an interval, let \(G\in C(I\times\RR^{2n})\),
and let \(O\subseteq\HH\) be open. Consider finite measurable \(w\in\tail\)
taking values in \(I\) on \(O\). Only balls compactly contained in \(O\)
are used. We call \(w\), lower semicontinuous on \(O\),
a \emph{viscosity supersolution} of \(\Lsm w=G(w,\gh w)\) if, for every
\(\xi,r,\phi\) as above,
\[
 \phi\le w\ \text{in }B_r(\xi)\quad\Longrightarrow\quad
 \op_r[\phi,w](\xi)\ge G(w(\xi),\gh\phi(\xi)).
\]
A function \(w\) upper semicontinuous on \(O\) is a \emph{viscosity subsolution} if
\[
 \phi\ge w\ \text{in }B_r(\xi)\quad\Longrightarrow\quad
 \op_r[\phi,w](\xi)\le G(w(\xi),\gh\phi(\xi)).
\]
A \emph{viscosity solution} satisfies both conditions.
\end{defn}

For~\eqref{eq:main}, \(G(a,\zeta)=Ma^p|\zeta|^q\). We take
\(I=(0,\infty)\) for \(p<0\) and \(I=[0,\infty)\) for \(p\ge0\),
with \(0^0=1\) in the factor \(a^0\). We write \(\Lsm w\ge0\) for
the supersolution condition with \(G=0\). A contact with
\(\gh\phi(\xi)\ne0\) is called noncharacteristic. We require only
these contacts. The Liouville conclusions of Theorem~\ref{th:har}
and Corollary~\ref{cor:classical} also hold for viscosity solutions
subject to additional tests at characteristic points. For instance,
Lemma~\ref{lem:linear} permits all \(C^2\) tests when \(m=2\).

\begin{lemma}\label{lem:test}
It suffices to impose the two inequalities in Definition~\ref{def:visc}
for all sufficiently small test radii at each contact.
\end{lemma}
\begin{prf}
Suppose \(\phi\) touches \(w\) from below in \(B_R(\xi)\).
Subtracting the two truncated expressions for \(0<r<R\) gives
\[
 \begin{aligned}
 &\op_R[\phi,w](\xi)-\op_r[\phi,w](\xi)\\
 &\quad=\kr\int_{r\le\rho(h)<R}
 \frac{\jm(w(\xi)-\phi(\xi h))-\jm(w(\xi)-w(\xi h))}
 {\rho(h)^{Q+sm}}\dd h\ge0,
 \end{aligned}
\]
because \(w(\xi)-\phi(\xi h)\ge w(\xi)-w(\xi h)\) and \(\jm\) is
increasing. In particular, if the inequality at radius \(r\) holds,
\[
 \op_R[\phi,w](\xi)\ge\op_r[\phi,w](\xi)
       \ge G(w(\xi),\gh\phi(\xi)).
\]
For upper contacts both comparisons are reversed.
\end{prf}

\begin{lemma}\label{lem:scale}
Let \(w\in C(O)\cap\tail\), \(x\in\HH\), \(a\in\RR\) and \(r,A>0\), and set
\[
 W(\eta)=\frac{w(x\delta_r\eta)-a}{A}.
\]
If \(\Lsm w=G(w,\gh w)\) in \(O\) in the viscosity sense, then
\(W\in\tail\) and \(W\) is continuous in \(\delta_{1/r}(x^{-1}O)\).
There it satisfies
\[
 \Lsm W=\frac{r^{sm}}{A^{m-1}}\,G\left(a+AW,\frac{A}{r}\gh W\right).
\]
The same transformation preserves the corresponding one-sided
inequalities and semicontinuity for supersolutions and subsolutions.
\end{lemma}
\begin{prf}
Put \(S(\eta)=x\delta_r\eta\). Then
\(S^{-1}(y)=\delta_{1/r}(x^{-1}y)\), \(\dd y=r^Q\dd\eta\), and
\[
 1+\rho(y)^{Q+sm}
 \le 1+\big(\rho(x)+d(x,y)\big)^{Q+sm}
 \le C_{x,r}\big(1+r^{-Q-sm}d(x,y)^{Q+sm}\big).
\]
Consequently,
\[
 \begin{aligned}
 \Tm(W)&=A^{1-m}r^{-Q}
 \int_{\HH}\frac{|w(y)-a|^{m-1}}{1+r^{-Q-sm}d(x,y)^{Q+sm}}\dd y\\
 &\le C_{x,r,A}\int_{\HH}
       \frac{|w(y)|^{m-1}+|a|^{m-1}}{1+\rho(y)^{Q+sm}}\dd y<\infty
 \end{aligned}
\]
by Lemma~\ref{lem:tail}. Suppose that \(\phi\) touches \(W\) from
below at \(\zeta\) in \(B_\varrho(\zeta)\). Set
\[
 y_0=S(\zeta),\qquad \psi(y)=a+A\phi(S^{-1}y).
\]
Since \(S(B_\varrho(\zeta))=B_{r\varrho}(y_0)\), one has
\[
 w(y)-\psi(y)=A(W-\phi)(S^{-1}y)\ge0
 \quad(y\in B_{r\varrho}(y_0)),\qquad w(y_0)=\psi(y_0).
\]
For \(e\in\RR^{2n}\), \(S^{-1}(y_0(\tau e,0))=\zeta(\tau e/r,0)\).
Differentiation at \(\tau=0\) gives
\[
 \langle\gh\psi(y_0),e\rangle
 =\left.A\frac{\mathrm d}{\mathrm d\tau}
  \phi(\zeta(\tau e/r,0))\right|_{\tau=0}
 =\frac Ar\langle\gh\phi(\zeta),e\rangle .
\]
In particular \(\gh\psi(y_0)\ne0\). Under the substitution \(k=\delta_r h\),
\[
 \begin{gathered}
 y_0k=S(\zeta h),\qquad
 \frac{\dd k}{\rho(k)^{Q+sm}}=r^{-sm}\frac{\dd h}{\rho(h)^{Q+sm}},\\
 \psi(y_0)-\psi(y_0k)=A(\phi(\zeta)-\phi(\zeta h)),\qquad
 w(y_0)-w(y_0k)=A(W(\zeta)-W(\zeta h)).
 \end{gathered}
\]
For \(0<\varepsilon<\varrho\), the two integrals therefore satisfy
\[
 \begin{aligned}
 \int_{r\varepsilon<\rho(k)<r\varrho}
 \frac{\jm(\psi(y_0)-\psi(y_0k))}{\rho(k)^{Q+sm}}\dd k
 &=\frac{A^{m-1}}{r^{sm}}\int_{\varepsilon<\rho(h)<\varrho}
 \frac{\jm(\phi(\zeta)-\phi(\zeta h))}{\rho(h)^{Q+sm}}\dd h,\\
 \int_{\rho(k)\ge r\varrho}
 \frac{\jm(w(y_0)-w(y_0k))}{\rho(k)^{Q+sm}}\dd k
 &=\frac{A^{m-1}}{r^{sm}}\int_{\rho(h)\ge\varrho}
 \frac{\jm(W(\zeta)-W(\zeta h))}{\rho(h)^{Q+sm}}\dd h.
 \end{aligned}
\]
Letting \(\varepsilon\downarrow0\), we obtain
\[
 \begin{aligned}
 \op_\varrho[\phi,W](\zeta)
 &=\frac{r^{sm}}{A^{m-1}}\op_{r\varrho}[\psi,w](y_0)\\
 &\ge\frac{r^{sm}}{A^{m-1}}
 G\!\left(a+AW(\zeta),\frac Ar\gh\phi(\zeta)\right).
 \end{aligned}
\]
The identity is unchanged for upper contacts, and the inequality
is reversed.
\end{prf}

\begin{lemma}\label{lem:classical}
Suppose that \(u\in\CH\) is nonnegative. If the principal value
of \(\Lsm u\) is finite at one point, then \(u\in\tail\).
If the equation holds pointwise everywhere under the sign assumptions
of Corollary~\ref{cor:classical}, then \(u\) satisfies
Definition~\ref{def:visc}.
\end{lemma}
\begin{prf}
Let \(x\) be a point with finite principal value and put \(a=u(x)\).
For \(\rho(h)\ge1\) the positive part of \(\jm(a-u(xh))\) is bounded
by \(a^{m-1}\). The negative part must also have finite integral
against \(\rho(h)^{-Q-sm}\dd h\) there, since every annulus with
positive inner and finite outer radius has a finite integral.
For \(b\ge0\),
\[
 b\le 2a\ \Longrightarrow\ b^{m-1}\le(2a)^{m-1},\qquad
 b>2a\ \Longrightarrow\ b^{m-1}\le 2^{m-1}(\jm(a-b))_- ,
\]
where \(t_-=\max\{-t,0\}\). Hence
\[
 \begin{aligned}
 \int_{\rho(h)\ge1}\frac{u(xh)^{m-1}}{\rho(h)^{Q+sm}}\dd h
 &\le (2a)^{m-1}\frac{Q\omega_Q}{sm}\\
 &\quad+2^{m-1}\int_{\rho(h)\ge1}
        \frac{(\jm(a-u(xh)))_-}{\rho(h)^{Q+sm}}\dd h<\infty .
 \end{aligned}
\]
For \(\rho(\eta)>2(1+\rho(x))\) one has
\(1<d(x,\eta)\le 3\rho(\eta)/2\). Putting \(\eta=xh\) gives the tail
bound outside this ball. On its closure \(u\) is bounded by continuity.

Let \(\phi\) touch \(u\) from below at \(\xi\). Along each coordinate
horizontal line the difference \(u-\phi\) has a minimum. Thus
\[
 X_j u(\xi)=X_j\phi(\xi),\qquad Y_j u(\xi)=Y_j\phi(\xi)
 \quad(1\le j\le n).
\]
For a noncharacteristic test, the difference of the two limits exists,
and monotonicity gives
\[
 \begin{aligned}
 \op_r[\phi,u](\xi)-\Lsm u(\xi)
 &=\kr\lim_{\varepsilon\downarrow0}\int_{\varepsilon<\rho(h)<r}
 \frac{\jm(u(\xi)-\phi(\xi h))-\jm(u(\xi)-u(\xi h))}
      {\rho(h)^{Q+sm}}\dd h\\
 &\ge0 .
 \end{aligned}
\]
Substitute \(\Lsm u(\xi)=M u(\xi)^p|\gh\phi(\xi)|^q\). For a test from
above the integrand in the difference is nonpositive, which proves
the subsolution inequality.
\end{prf}

\subsection{Construction of noncharacteristic contacts}\label{sec:barrier}
Fix \(\ell=\max\{8,\lceil m/(m-1)\rceil\}\).
The inequality \(\ell(m-1)\ge m\) controls rescaling near the center,
while \(\ell/2>2\) ensures \(C^2\) regularity in ordinary coordinates.
For \(e\in S^{2n-1}\subset\RR^{2n}\), set
\begin{equation}\label{eq:F}
 F_e(z,t)=\rho^\ell-\tfrac12\langle e,z\rangle\rho^{\ell-1},\qquad
 F(z,t)=\rho^\ell-\tfrac12|z|\rho^{\ell-1} .
\end{equation}
For \(z\ne0\), the maximum of \(\langle e,z\rangle\) over the unit
sphere is \(|z|\), attained at \(e=z/|z|\). At \(z=0\) every unit
vector is a maximizer. Since \(|z|\le\rho\), this gives
\begin{equation}\label{eq:Fhom}
 F=\min_{|e|=1}F_e,\qquad
 \tfrac12\rho^\ell \le F\le\rho^\ell,\qquad F(\delta_r\xi)=r^\ell F(\xi).
\end{equation}
The individual functions satisfy
\(\rho^\ell/2\le F_e\le3\rho^\ell/2\). The envelope is invariant under
group inversion, \(F(\xi^{-1})=F(\xi)\).
If \(t\ne0\) and \(|e|=1\), then
\[
 \lim_{\tau\to0^\pm}\frac{F(\tau e,t)-F(0,t)}{\tau}
 =\mp\tfrac12|t|^{(\ell-1)/2}.
\]
Thus \(F\) is not differentiable on the central axis away from the
origin. We call \(e\) \emph{active} at \(\xi\) if \(F_e(\xi)=F(\xi)\)
and use the \(C^2\) function \(F_e\) at such a contact.

\begin{lemma}\label{lem:gradient}
Each \(F_e\) belongs to \(C^2(\HH)\), with \(C^2\) norms bounded
uniformly in \(e\) on compact sets. If \(e\) is active at \(\xi\), then
\begin{equation}\label{eq:grad}
 |\gh F_e(\xi)|\ge\tfrac12\rho(\xi)^{\ell-1} .
\end{equation}
Equality holds on the central axis. Moreover, if \(0<\rho(\xi)\le2\)
and \(F_e(\xi)=F(\xi)\), then for every \(0<r\le1\),
\[
 \left|\pv\!\int_{\rho(h)<r}
 \frac{\jm(F_e(\xi h)-F_e(\xi))}{\rho(h)^{Q+sm}}\dd h\right|
 \le C r^{m-sm},
\]
with \(C\) independent of \(e,\xi,r\).
\end{lemma}
\begin{prf}
Fix \(e\) and consider \(F_e(\delta_r\xi)=r^\ell F_e(\xi)\) for
\(\xi\ne0\). For a real horizontal coordinate derivative the chain
rule on the left contributes a factor \(r\), and for a derivative in
\(t\) it contributes \(r^2\). Thus
\[
 r^{|\alpha|+2k}(\partial_z^\alpha\partial_t^kF_e)(\delta_r\xi)
 =r^\ell(\partial_z^\alpha\partial_t^k F_e)(\xi).
\]
On \(\{\rho=1\}\times S^{2n-1}\) all derivatives appearing here are
bounded for \(|\alpha|+k\le2\). Setting \(r=\rho(\xi)\) and applying
the identity at \(\delta_{1/r}\xi\), we obtain
\[
 |\partial_z^\alpha\partial_t^k F_e(\xi)|
 \le C\rho(\xi)^{\ell-|\alpha|-2k}.
\]
For \(0<|\xi|_{\rm Euc}\le1\), we have
\(\rho(\xi)^4=|z|^4+t^2\le |z|^2+t^2=|\xi|_{\rm Euc}^2\). Consequently,
\[
 \begin{aligned}
 \frac{|F_e(\xi)-F_e(0)|}{|\xi|_{\rm Euc}}
 &\le C|\xi|_{\rm Euc}^{\ell/2-1}\longrightarrow0,\\
 \frac{\|DF_e(\xi)\|}{|\xi|_{\rm Euc}}
 &\le C|\xi|_{\rm Euc}^{\ell/2-2}\longrightarrow0,\qquad
 \|D^2F_e(\xi)\|\le C|\xi|_{\rm Euc}^{\ell/2-2}\longrightarrow0.
 \end{aligned}
\]
The first limit gives \(DF_e(0)=0\), the second gives \(D^2F_e(0)=0\)
and the last gives continuity of \(D^2F_e\) at zero. The bounds are
independent of \(e\).

Suppose \(F_e(\xi)=F(\xi)\) with \(\rho>0\). Since \(e=z/|z|\)
if \(z\ne0\), and \(\J z=0\) if \(z=0\), one has
\[
 \langle e,z\rangle=|z|,\qquad \langle e,\J z\rangle=0,\qquad
 \langle e,\gh\rho\rangle
 =\frac{|z|^2\langle e,z\rangle+t\langle e,\J z\rangle}{\rho^3}
 =\left(\frac{|z|}{\rho}\right)^3.
\]
Set \(\Theta=|z|/\rho\) and \(B=\ell-(\ell-1)\Theta/2\).
First differentiating with \(e\) fixed and then using the contact
identity gives
\[
 \gh F_e=\left(\ell\rho^{\ell-1}-\tfrac{\ell-1}2\langle e,z\rangle\rho^{\ell-2}\right)\gh\rho-\tfrac12\rho^{\ell-1}e
 =\rho^{\ell-1}(B\gh\rho-e/2).
\]
Since \(|\gh\rho|=\Theta\), it follows that
\[
 \rho^{2-2\ell}|\gh F_e|^2
 =\tfrac14+B^2\Theta^2-B\Theta^3
 =\tfrac14+B\Theta^2(B-\Theta).
\]
Indeed
\(B\ge(\ell+1)/2\ge9/2\) and \(B-\Theta\ge(\ell-1)/2\ge7/2\).
This proves~\eqref{eq:grad}, with equality for \(\rho>0\) exactly
when \(z=0\). At the origin the two sides vanish.

To prove the uniform estimate, let \(a=\rho(\xi)\in(0,2]\).
Consider an annulus \(\nu t<\rho(h)<t\) with \(1/2\le\nu<1\)
and \(0<t\le1\). If \(t\ge a\), then \(\rho(\xi h)\le2t\), so
\[
 \begin{aligned}
 |F_e(\xi h)-F_e(\xi)|&\le\tfrac32((2t)^\ell+t^\ell),\\
 \int_{\nu t<\rho(h)<t}
 \frac{|\jm(F_e(\xi h)-F_e(\xi))|}{\rho(h)^{Q+sm}}\dd h
 &\le C t^{\ell(m-1)}
         Q\omega_Q\int_{t/2}^t r^{-1-sm}\dd r\\
 &\le C t^{\ell(m-1)-sm}\le C t^{m-sm}.
 \end{aligned}
\]
The last inequality uses \(t\le1\) and \(\ell(m-1)\ge m\).
If \(t<a\), put \(\xi_0=\delta_{1/a}\xi\) and \(h=\delta_a k\).
By homogeneity \(F_e(\xi_0)=F(\xi_0)\), so
\(|\gh F_e(\xi_0)|\ge1/2\). The \(C^2\) bounds on \(\overline{B_2}\)
are uniform in \(e\). The group automorphism property gives
\[
 \begin{aligned}
 \xi h&=\delta_a(\xi_0 k),\\
 \jm(F_e(\xi h)-F_e(\xi))
 &=a^{\ell(m-1)}\jm(F_e(\xi_0 k)-F_e(\xi_0)),\\
 \rho(h)^{-Q-sm}\dd h&=a^{-sm}\rho(k)^{-Q-sm}\dd k .
 \end{aligned}
\]
Since \(t/a<1\), \(B_{t/a}(\xi_0)\subset B_2\). Lemma~\ref{lem:pv}
with \(a_0=1/2\) and oddness of \(\jm\) yield
\[
 \begin{aligned}
 &\left|\int_{\nu t<\rho(h)<t}
 \frac{\jm(F_e(\xi h)-F_e(\xi))}{\rho(h)^{Q+sm}}\dd h\right|\\
 &\quad=a^{\ell(m-1)-sm}
 \left|\int_{\nu t/a<\rho(k)<t/a}
 \frac{\jm(F_e(\xi_0 k)-F_e(\xi_0))}{\rho(k)^{Q+sm}}\dd k\right|\\
 &\quad\le C a^{\ell(m-1)-sm}(t/a)^{m-sm}
 =C a^{\ell(m-1)-m}t^{m-sm}\le C t^{m-sm}.
 \end{aligned}
\]
The remaining factor \(a^{\ell(m-1)-m}\) is bounded by
\(2^{\ell(m-1)-m}\). Since the gradient bound is imposed at
\(\xi_0\) on the unit sphere, the estimate stays uniform as
\(a\downarrow0\). Summing over the annuli, including the last
partial annulus, gives
\[
 \left|\int_{\varepsilon<\rho(h)<r}
 \frac{\jm(F_e(\xi h)-F_e(\xi))}{\rho(h)^{Q+sm}}\dd h\right|
 \le C\sum_{j\ge0}(2^{-j}r)^{m-sm}
 =\frac{C r^{m-sm}}{1-2^{-(m-sm)}}.
\]
The same bound for differences of truncations proves convergence.
\end{prf}

In particular, if \(\rho(\xi)\le2\) and \(F_e(\xi)=F(\xi)\), then
\begin{equation}\label{eq:Fbound}
 F(\xi)\le 2\rho(\xi)|\gh F_e(\xi)|\le4|\gh F_e(\xi)|.
\end{equation}

We use the next lemma to move the center of the penalty when
constructing a lower contact in the proof of Lemma~\ref{lem:mean}
and an upper contact in the proof of Proposition~\ref{prop:upper}.

\begin{lemma}\label{lem:move}
Let \(\xi(t)=(tz,t\tau)\), \(0\le t\le1\), and let \(W\) be
finite on the segment with \(W(\xi(1))\ne W(0)\). For every
\(\lambda>0\) there are distinct points \(c_0,\eta\) of this segment with
\[
 W(\eta)+\lambda F(c_0^{-1}\eta)<W(c_0).
\]
There are also distinct points \(c_0,\eta\) on it satisfying
\(W(\eta)-\lambda F(c_0^{-1}\eta)>W(c_0)\).
\end{lemma}
\begin{prf}
Write \(\xi_j=\xi(j/N)\), \(0\le j\le N\). The central cross term in
\(\xi_{j-1}^{-1}\xi_j\) vanishes because
\(\operatorname{Im}(z\cdot\overline z)=0\). Hence
\[
 \xi_{j-1}^{-1}\xi_j=(z/N,\tau/N),\qquad
 d(\xi_{j-1},\xi_j)^4=N^{-4}|z|^4+N^{-2}\tau^2
 \le N^{-2}\rho(z,\tau)^4.
\]
Choose \(N\) so large that
\[
 \lambda\rho(z,\tau)^\ell N^{1-\ell/2}
       < |W(\xi(1))-W(0)| .
\]
This is possible since \(\ell>2\). If every adjacent pair satisfied
\(|W(\xi_j)-W(\xi_{j-1})|\le \lambda d(\xi_{j-1},\xi_j)^\ell\), then
\[
 \begin{aligned}
 |W(\xi(1))-W(0)|
 &\le\sum_{j=1}^N|W(\xi_j)-W(\xi_{j-1})|\\
 &\le \lambda\sum_{j=1}^N d(\xi_{j-1},\xi_j)^\ell
 \le \lambda\rho(z,\tau)^\ell N^{1-\ell/2},
 \end{aligned}
\]
a contradiction. For a pair where the inequality fails, take \(c_0\)
to be the endpoint with larger value. Then
\(W(c_0)-W(\eta)>\lambda d(c_0,\eta)^\ell\ge \lambda F(c_0^{-1}\eta)\).
Interchanging the endpoints gives the second assertion since
\(F(h^{-1})=F(h)\).
\end{prf}

\subsection{Mean value inequality and strong minimum principle}\label{sec:mean}
\begin{lemma}\label{lem:mean}
Let \(w\in\tail\) be nonnegative and suppose \(w\) is a finite lower
semicontinuous viscosity supersolution of \(\Lsm w\ge0\) in \(B_{4R}(x)\).
Then
\begin{equation}\label{eq:mean}
 \av{w^{d_0}}{B_R(x)}\le C w(x)^{d_0}.
\end{equation}
If \(w\) is nonconstant in \(B_R(x)\), then also
\begin{equation}\label{eq:localtail}
 R^\sigma\int_{\HH}\frac{w(y)^{d_0}}{\max\{R,d(x,y)\}^{Q+\sigma}}\dd y
 \le C w(x)^{d_0}.
\end{equation}
The constants depend only on \(n,s,m\).
\end{lemma}
\begin{prf}
Fix a nonnegative representative on the exterior. The constant case of
\eqref{eq:mean} is immediate. Otherwise it suffices to prove~\eqref{eq:localtail}.
For \(\varepsilon>0\) set
\[
 W(\eta)=\frac{w(x\delta_R\eta)+\varepsilon}{w(x)+\varepsilon}.
\]
By Lemma~\ref{lem:scale}, \(\Lsm W\ge0\text{ in }B_4\), \(W>0\) and \(W(0)=1\).
Choose \(y=(z,\tau)\in B_1\) with \(W(y)\ne1\) and put
\(\widetilde W=\min\{W,2\}\). The segment \(\xi(t)=(tz,t\tau)\),
\(0\le t\le1\), lies in \(B_1\) since
\(\rho(\xi(t))^4=t^4|z|^4+t^2\tau^2\le\rho(y)^4\).
As \(\widetilde W(y)\ne\widetilde W(0)=1\), Lemma~\ref{lem:move}
with \(\lambda=1\) gives \(c_0,\eta\) on this segment such that
\[
 \widetilde W(\eta)+F(c_0^{-1}\eta)
 <\widetilde W(c_0)=\min\{W(c_0),2\}.
\]
Since \(F\ge0\), we have \(\widetilde W(\eta)=W(\eta)<2\).
Minimize \(W+F(c_0^{-1}\cdot)\) on \(\overline B_3\).
The minimum is global, since outside this ball the penalty alone
is at least \(2^{\ell-1}\). At a minimizer \(\zeta\) we have
\[
 \begin{aligned}
 W(\zeta)+F(c_0^{-1}\zeta)
 &\le W(\eta)+F(c_0^{-1}\eta)<\min\{W(c_0),2\},\\
 \zeta&\ne c_0,\qquad
 \tfrac12d(c_0,\zeta)^\ell\le F(c_0^{-1}\zeta)<2.
 \end{aligned}
\]
In particular \(d(c_0,\zeta)<4^{1/\ell}<2\) and \(\rho(\zeta)<3\).
Choose \(e\) with \(F_e(c_0^{-1}\zeta)=F(c_0^{-1}\zeta)\). For all \(y\),
\[
 \begin{aligned}
 W(y)&\ge W(\zeta)+F(c_0^{-1}\zeta)-F(c_0^{-1}y)\\
     &\ge W(\zeta)+F_e(c_0^{-1}\zeta)-F_e(c_0^{-1}y)=:\phi(y).
 \end{aligned}
\]
At \(y=\zeta\) both inequalities are equalities. Left invariance and
\eqref{eq:grad} give
\[
 |\gh\phi(\zeta)|=|\gh F_e(c_0^{-1}\zeta)|
 \ge\tfrac12d(c_0,\zeta)^{\ell-1}>0 .
\]
The difference in the local integral equals
\(\phi(\zeta)-\phi(\zeta h)=F_e((c_0^{-1}\zeta)h)-F_e(c_0^{-1}\zeta)\).
For \(0<r\le1\) we have \(B_r(\zeta)\Subset B_4\).
The supersolution inequality and Lemma~\ref{lem:gradient} therefore give
\[
 0\le\frac{\op_r[\phi,W](\zeta)}{\kr}
 \le C r^{m-sm}+
 \int_{\rho(h)\ge r}\frac{\jm(W(\zeta)-W(\zeta h))}{\rho(h)^{Q+sm}}\dd h .
\]
For \(a,b\ge0\), the scalar estimate needed here is
\[
 \jm(a-b)+2^{1-m}b^{m-1}\le 2a^{m-1}.
\]
If \(b\le2a\), the first term is at most \(a^{m-1}\) and the second
is at most \(a^{m-1}\). If \(b>2a\), the first term is
\(-(b-a)^{m-1}\le-2^{1-m}b^{m-1}\).
Taking \(a=W(\zeta)\), \(b=W(\zeta h)\) and integrating yields
\[
 \begin{aligned}
 2^{1-m}\int_{\rho(h)\ge r}
 \frac{W(\zeta h)^{m-1}}{\rho(h)^{Q+sm}}\dd h
 &\le Cr^{m-sm}+2W(\zeta)^{m-1}\frac{Q\omega_Q}{sm}r^{-sm}\\
 &\le C r^{-sm}.
 \end{aligned}
\]
Integrate against \((Q+\sigma)r^{Q+\sigma-1}\dd r\) on \((0,1)\).
The right side is bounded by \(C\int_0^1 r^{Q-1}\dd r\).
On the left, Tonelli's theorem applies and, for \(h\ne0\),
\[
 (Q+\sigma)\int_0^1
 \frac{r^{Q+\sigma-1}\ind_{\{r\le\rho(h)\}}}{\rho(h)^{Q+\sigma}}\dd r
 =\frac{\min\{1,\rho(h)\}^{Q+\sigma}}{\rho(h)^{Q+\sigma}}
 =\frac{1}{\max\{1,\rho(h)\}^{Q+\sigma}} .
\]
Setting \(y=\zeta h\) and using
\(\max(1,d(\zeta,y))\le4\max(1,\rho(y))\), we obtain
\[
 \int_{\HH}\frac{W(y)^{d_0}}{\max(1,\rho(y))^{Q+\sigma}}\dd y\le C .
\]
Undo the change of variables \(y\mapsto x\delta_R y\), multiply
by \((w(x)+\varepsilon)^{d_0}\) and apply Fatou's lemma as
\(\varepsilon\downarrow0\). This proves~\eqref{eq:localtail}
even when \(w(x)=0\).
\end{prf}

\medskip\noindent\textit{Remark (Local plateaus and weak supersolutions).}
Let \(0\le\psi\in C_c^\infty(\HH\setminus\overline B_2)\) be nonzero
and set \(u_A=1+A\psi\), \(A>0\). Since \(u_A=1\) in \(B_1\), every
\(C^2\) upper or lower test there has zero horizontal gradient at contact.
By Definition~\ref{def:visc}, \(u_A\) is therefore a viscosity solution
of~\eqref{eq:main} in \(B_1\). Yet for every nonzero
\(0\le\xi\in C_c^\infty(B_1)\), symmetry and separation of the supports give
\[
 \form(u_A,\xi)
 =-\kr A^{d_0}\int_{B_1}\xi(x)
   \int_{\HH\setminus B_2}\frac{\psi(y)^{d_0}}{d(x,y)^{Q+\sigma}}
   \dd y\dd x<0 .
\]
The source vanishes in \(B_1\), so~\eqref{eq:weak} fails.
For \(x\in B_1\), integration over \(\HH\setminus B_2\) gives
\(\Lsm u_A(x)<0\). Definition~\ref{def:visc} excludes the constant
lower test \(\phi\equiv1\) since \(\gh\phi(x)=0\).
For \(q\ge1\), the proof of Theorem~\ref{th:weak} shows locally that
every positive continuous weak supersolution satisfies the
noncharacteristic lower tests. The reverse implication fails locally
for every \(q>0\), even for smooth functions.
The nonconstancy hypothesis in~\eqref{eq:localtail} is also essential.
With \(x=0\) and \(R=1/4\), the tail grows without bound as
\(A\to\infty\), while \(u_A(0)=1\).

For an entire nonnegative supersolution the tail estimate follows
without a nonconstancy assumption. Apply~\eqref{eq:mean} to
\(B_{2^{j+1}R}(x)\) and sum the bounds \(C2^{-j\sigma}R^{-\sigma}w(x)^{d_0}\)
over the annuli of inner radii \(2^jR\), \(j\ge0\).

\begin{lemma}\label{lem:min}
Let \(v\in\tail\) be a finite nonnegative lower semicontinuous
viscosity supersolution of \(\Lsm v\ge0\) on \(\HH\).
If \(v\) vanishes at one point, then \(v\equiv0\).
\end{lemma}
\begin{prf}
If \(v(x)=0\), then for every \(R>0\), Lemma~\ref{lem:mean} gives
\[
 0\le\int_{B_R(x)}v^{m-1}\dd y\le C|B_R(x)|v(x)^{m-1}=0 .
\]
Hence \(v=0\) a.e. on every such ball and everywhere by lower semicontinuity.
\end{prf}

\section{Harnack inequality and Liouville theorems}\label{sec:contacts}

We prove the contact estimates for a positive continuous source \(f\).
They apply both to the power nonlinearity in Theorem~\ref{th:har}
and to the general equation in Section~\ref{sec:general}.
By comparing consecutive radii directly, we avoid differentiating
the minimum with respect to the radius. The resulting ball of positivity
in Lemma~\ref{lem:propagate} has radius \(ch/D\), where \(h\) is the
available distance and \(D\) compares the source on two ranges of
values as in~\eqref{eq:ratio}. For a power source, \(D\) can be chosen
independently of the height of the solution. For general \(f\), its
dependence on the height leads to the dyadic criterion in
Proposition~\ref{prop:series}.

\subsection{Two contact estimates}\label{sec:two-contacts}
Suppose \(v\in\tail\) is nonnegative on \(\HH\) and is a positive
continuous function in an open set \(O\) satisfying
\[
 M_- f(\tau+v)|\gh v|^q\le\Lsm v\le M_+ f(\tau+v)|\gh v|^q,\qquad \tau\ge0,
\]
where \(0<M_-\le M_+\). We test the left inequality from below and
the right inequality from above as in Definition~\ref{def:visc}.
We fix a nonnegative exterior representative.
For \(x\in O,\ A=v(x)\) and \(B_{2r}(x)\subset O\), put
\begin{equation}\label{eq:envelope}
 \begin{aligned}
 W_r(g)&=v(x\delta_r g)/A,\\
 \mu(r)&=\min_g\{W_r(g)+F(g)\}
       =\min_y\{v(y)/A+r^{-\ell}F(x^{-1}y)\}.
 \end{aligned}
\end{equation}
At \(g=0\) the competitor has value one. By~\eqref{eq:Fhom},
a competitor with value at most one must lie in
\(\overline B_{2^{1/\ell}}\subset B_2\). The minimum is therefore
attained, positive and independent of the exterior representative.
Define
\[
 k(A,r)=\kr^{-1}A^{q-d_0}r^{\sigma-q},\qquad
 B(A,r)=M_+ k(A,r)\max_{A\le t\le2A}f(\tau+t).
\]
By Lemma~\ref{lem:scale} the rescaled tests have the form
\begin{equation}\label{eq:rescale}
 M_- k(A,r) f(\tau+AW_r)|\gh W_r|^q
 \le\kr^{-1}\Lsm W_r
 \le M_+ k(A,r) f(\tau+AW_r)|\gh W_r|^q .
\end{equation}
Here the middle operator has kernel coefficient one.

\begin{lemma}\label{lem:deriv}
The function \(\mu\) is nonincreasing, locally Lipschitz in the interior
of the admissible range of radii and tends to one as \(r\downarrow0\).
For every admissible \(r\) and every minimizer \(\zeta\) at that radius,
\begin{equation}\label{eq:dyadic}
 0\le\mu(r/2)-\mu(r)\le (2^\ell-1)F(\zeta).
\end{equation}
At each differentiability point,
\(-r\mu'(r)=\ell F(\zeta)\) for every such minimizer.
\end{lemma}
\begin{prf}
For admissible \(0<r<R\), let \(\zeta_R\) minimize \(W_R+F\).
Using \(y=x\delta_R\zeta_R\) in~\eqref{eq:envelope} at radius \(r\) gives
\[
 0\le\mu(r)-\mu(R)
 \le\big((R/r)^\ell-1\big)F(\zeta_R)
 \le (R/r)^\ell-1 ,
\]
since \(F(\zeta_R)\le\mu(R)\le1\). This proves monotonicity and
local Lipschitz continuity. Taking the radii \(r/2,r\) gives~\eqref{eq:dyadic}.
At a differentiability point each active competitor has the same
derivative as \(\mu\), since its graph touches that of \(\mu\) from
above. Finally \(W_r\to1\) uniformly on \(\overline B_2\).
\end{prf}

The next estimates are uniform in \(f,\tau,\kr,M_\pm\) and the solution.
Only values at or above \(\tau+A\) enter the maximum in \(B(A,r)\).

\begin{prop}\label{prop:upper}
There exist \(L>2,\ \delta_*\in(0,1/4],\ \varepsilon_*>0,\ b_*\in(0,1/16]\)
and \(0<c_{b_*}<b_*\), depending only on \(n,m,s,q\), with the following
properties at every radius \(r\) for which
\(B_{\max\{4L,14\}r}(x)\subset O\).
\begin{enumerate}
\item If for some \(0<\delta\le\delta_*\)
\[
 \sup_{B_L}W_r\le1+\delta,\qquad B(A,r)\delta^q\le\varepsilon_* ,
\]
then \(\av{W_r^{d_0}}{B_1}\ge c>0\) and \(\mu(r)\ge b_*\).
\item If \(\mu(r)\ge b_*/2\), then each minimizer \(\zeta\) satisfies
\(c_{b_*}\le W_r(\zeta)\le1\) and
\begin{equation}\label{eq:lowerfixed}
 F(\zeta)\le C_{b_*}
 \left[M_- k(A,r) f(\tau+AW_r(\zeta))\right]^{-1/q}.
\end{equation}
\end{enumerate}
\end{prop}
\begin{prf}
Write \(W=W_r\). If \(W\ge1/2\) on \(B_{1/4}\), its \(d_0\)-power
has average at least \(2^{-d_0}4^{-Q}\) on \(B_1\). Otherwise take
\(y_0\in B_{1/4}\) with \(W(y_0)<1/2\).
By continuity of \(f\) at \(\tau+A\), choose \(0<\eta_0\le\delta\)
so that
\[
 \max_{(1-\eta_0)A\le t\le2A} f(\tau+t)
 \le 2\max_{A\le t\le2A} f(\tau+t).
\]
Set \(\widetilde W=\max\{W,1-\eta_0\}\) and \(K_\ell=8\cdot4^\ell\).
Since \(\widetilde W(0)=1>\widetilde W(y_0)=1-\eta_0\),
Lemma~\ref{lem:move} with \(\lambda=K_\ell\delta\) gives \(c_0,y\) on the
coordinate segment from \(0\) to \(y_0\) such that
\[
 \widetilde W(y)-K_\ell\delta F(c_0^{-1}y)>
 \widetilde W(c_0)=\max\{W(c_0),1-\eta_0\}.
\]
In particular \(\widetilde W(y)=W(y)>1-\eta_0\).
As in the proof of Lemma~\ref{lem:mean}, we use the truncation only to
select the two points. We now return to the original function \(W\).
Let \(g\) maximize \(W-K_\ell\delta F(c_0^{-1}\cdot)\) on \(\overline B_1\).
Then \(g\ne c_0\) and
\[
 \tfrac12K_\ell\delta\,d(c_0,g)^\ell<\delta+\eta_0\le2\delta .
\]
Thus \(d(c_0,g)<1/4\) and \(\rho(g)<1/2\). For
\(h_g=c_0^{-1}g\) choose \(e\) with \(F_e(h_g)=F(h_g)\).
The function
\[
 \phi(y)=W(g)+K_\ell\delta\big(F_e(c_0^{-1}y)-F_e(h_g)\big)
\]
touches \(W\) from above in \(B_{1/4}(g)\). By Lemma~\ref{lem:gradient},
\(0<|\gh\phi(g)|\le C\delta\). Since \(1-\eta_0<W(g)\le1+\delta\),
the upper inequality in~\eqref{eq:rescale} and the choice of \(\eta_0\)
yield the following estimate.
\begin{equation}\label{eq:uppercontact}
 \kr^{-1}\op_{1/4}[\phi,W](g)\le C B(A,r)\delta^q .
\end{equation}
The bounds below are uniform in \(\eta_0\). Write
\[
 \kr^{-1}\op_{1/4}[\phi,W](g)=I_1+I_2+I_3,
\]
where the domains of integration are \(B_{1/4}(g)\),
\(B_L\setminus B_{1/4}(g)\) and \(B_L^c\), respectively.
By left invariance and Lemma~\ref{lem:gradient},
\(|I_1|\le C\delta^{d_0}\) uniformly as \(g\to c_0\).
On \(E=\{y\in B_1\setminus B_{1/4}(g):W(y)\le1/2\}\) we have
\(W(g)-W(y)\ge1/4\) and \(d(g,y)\le3/2\).
Since \(W(g)-W(y)\ge-2\delta\) throughout \(B_L\),
\[
 I_2\ge c|E|-(2\delta)^{d_0}\int_{\rho(h)\ge1/4}
 \frac{\dd h}{\rho(h)^{Q+\sigma}}
 \ge c|E|-C\delta^{d_0}.
\]
As \(W(0)=1>W(y_0)\) and \(\Lsm W\ge0\) in \(B_{4L}\),
we may apply~\eqref{eq:localtail} at \(0\). Using
\(d(g,y)\ge\rho(y)/2\) for \(y\notin B_L\), we obtain
\[
 I_3\ge-2^{Q+\sigma}\int_{B_L^c}
 \frac{W(y)^{d_0}}{\rho(y)^{Q+\sigma}}\dd y
 \ge-CL^{-\sigma}.
\]
Combining these estimates with~\eqref{eq:uppercontact} gives
\[
 |E|\le C_1\big(\delta^{d_0}+L^{-\sigma}+B(A,r)\delta^q\big).
\]
Choose \(L\) first so that \(C_1L^{-\sigma}\) is at most
\((|B_1|-|B_{1/4}|)/4\). Next choose \(\delta_*,\varepsilon_*\)
so that \(C_1(\delta_*^{d_0}+\varepsilon_*)\) is at most the same
quantity. Then \(B_1\setminus(B_{1/4}(g)\cup E)\) has measure at
least \((|B_1|-|B_{1/4}|)/2\), and \(W>1/2\) there.

For every minimizer \(\zeta\), \(B_1\subset B_3(\zeta)\) and
\(B_{12}(\zeta)\subset B_{14}\). Consequently~\eqref{eq:mean} gives
\[
 \mu(r)^{d_0}\ge W(\zeta)^{d_0}
 \ge C^{-1}\av{W^{d_0}}{B_3(\zeta)}
 \ge C^{-1}3^{-Q}\av{W^{d_0}}{B_1}.
\]
Choose \(b_*\) no larger than this lower bound for \(\mu(r)\) and
no larger than \(1/16\).

Now assume only \(\mu(r)\ge b_*/2\). Since \(F\le\rho^\ell\),
\(W\ge b_*/4\) in \(B_{(b_*/4)^{1/\ell}}\). The same average comparison
gives \(W(\zeta)\ge c_{b_*}\) for some \(0<c_{b_*}<b_*\), and \(W(\zeta)\le1\) by minimality.
If \(\zeta=0\), \eqref{eq:lowerfixed} is immediate. Otherwise
\(\psi=\mu(r)-F_e\), with \(F_e(\zeta)=F(\zeta)\), is a
noncharacteristic lower test. Its normalized local integral over
\(B_1(\zeta)\) is bounded by Lemma~\ref{lem:gradient}. The remaining
integrand has numerator at most \(W(\zeta)^{d_0}\le1\). Thus
\[
 M_- k(A,r) f(\tau+AW(\zeta))
 |\gh F_e(\zeta)|^q
 \le\kr^{-1}\op_1[\psi,W](\zeta)\le C .
\]
Use~\eqref{eq:Fbound} to obtain~\eqref{eq:lowerfixed}.
\end{prf}

\subsection{The Harnack inequality}\label{sec:harnack}
Choose \(H>0,\ x_0\in\HH\) with \(\overline B_H(x_0)\subset O\).
For \(\beta>0\) let \(x\) maximize \(v(y)(H-d(x_0,y))^\beta\)
on this closed ball, and set \(A=v(x),\ h=H-d(x_0,x)>0\).
We keep \(x\) fixed through all the following changes of scale.
\begin{lemma}\label{lem:propagate}
Suppose that for some \(D\ge1\)
\begin{equation}\label{eq:ratio}
 M_+\max_{A\le t\le2A} f(\tau+t)
 \le D^q M_- \min_{c_{b_*} A\le w\le b_*A} f(\tau+w).
\end{equation}
There is \(c>0\) depending only on \(n,m,s,q,\beta\) such that
\[
 v\ge b_*A/4\qquad\text{in }B_{ch/D}(x).
\]
\end{lemma}
\begin{prf}
Let \(C_0=\beta 2^{\beta+1}L\). Fix \(t_0>0\) such that
\(C_0t_0\le\delta_*\) and \(t_0\max\{4L,14\}<1/2\). For \(0<r\le t_0h\)
the ball required in Proposition~\ref{prop:upper} is inside
\(B_{h/2}(x)\subset B_H(x_0)\). By maximality,
\[
 \sup_{B_L}W_r\le(1-Lr/h)^{-\beta}\le1+C_0 r/h .
\]
Take \(\delta=C_0r/h\). If \(b_*/2\le\mu(r)<b_*\), the contrapositive
of the first part of Proposition~\ref{prop:upper} gives
\(B(A,r)\delta^q>\varepsilon_*\). At any minimizer we now have
\(c_{b_*}\le W_r(\zeta)\le\mu(r)<b_*\). Hence only the lower interval in
\eqref{eq:ratio} is needed. The second part and~\eqref{eq:ratio} yield
\[
 F(\zeta)\le C D B(A,r)^{-1/q}\le C' D r/h.
\]
Thus, at every radius with \(b_*/2\le\mu(r)<b_*\),
\eqref{eq:dyadic} gives
\(0\le\mu(r/2)-\mu(r)\le C_2 D r/h\).
The same \(B(A,r)\) occurs in both bounds, so no comparison of \(f\)
at different scales is required.

Choose \(c_0\le t_0\) with \(2C_2c_0<b_*/2\). If
\(\mu(c_0h/D)\le b_*/2\), continuity and \(\mu(0+)=1\) give
\(r_*\le c_0h/D\) with \(\mu(r_*)=b_*/2\). Let \(J\) be the first
positive integer for which \(\mu(2^{-J}r_*)\ge b_*\).
Such a \(J\) exists, and monotonicity places
\(\mu(2^{-j}r_*)\) in \([b_*/2,b_*)\) for \(0\le j<J\).
Summing the successive differences gives
\[
 b_*/2\le C_2 D(r_*/h)\sum_{j\ge0}2^{-j}\le2C_2 c_0,
\]
a contradiction. Hence \(\mu(c_0h/D)>b_*/2\). Use \(F\le\rho^\ell\)
once more, with \(c=c_0(b_*/4)^{1/\ell}\).
\end{prf}

\begin{prf}[Proof of the Harnack inequality in Theorem~\ref{th:har}]
Take \(v=u,\ f(t)=t^p,\ H=\lambda T\) with \(1<\lambda<2\)
and \(\beta=Q/d_0\). For \(c_{b_*} A\le w\le A,\ A\le t\le2A\),
\[
 c_{b_*}/2\le\frac{\tau+w}{\tau+t}\le1.
\]
Thus~\eqref{eq:ratio} holds with
\(D=(M_+/M_-)^{1/q}(2/c_{b_*})^{p_+/q}\).
We obtain \(u\ge b_*A/4\) on \(B_{ch/D}(x)\subset B_H(x_0)\). Maximality gives
\(Ah^\beta\ge(H-T)^\beta\sup_{B_T(x_0)}u\), and consequently
\[
 \av{u^{d_0}}{B_H(x_0)}^{1/d_0}
 \ge \frac{b_*}4 A\left(\frac{ch}{DH}\right)^{Q/d_0}
 \ge \frac{b_*}4 (c/D)^{Q/d_0}
       \left(\frac{\lambda-1}{\lambda}\right)^{Q/d_0}\sup_{B_T(x_0)}u .
\]

For the reverse inequality let \(i=\inf_{B_T(x_0)}u\).
Continuity gives \(x_*\in\overline B_T(x_0)\) with \(u(x_*)=i>0\).
If \(u\equiv i\) on \(B_H(x_0)\), the estimate is immediate.
Otherwise \(E=\{x\in B_H(x_0):u(x)=i\}\) is a nonempty, relatively
closed proper subset of the connected ball \(B_H(x_0)\). Choose
\(y\in\partial_{B_H(x_0)}E\). Then
\[
 u(y)=i,\qquad \operatorname{osc}_{B_r(y)}u>0
 \quad\text{for all sufficiently small }r>0 .
\]
For \(r_0=(2-\lambda)T/5\), we have \(H+4r_0<2T\), so
\(B_{4r_0}(y)\subset B_{2T}(x_0)\). We may now apply~\eqref{eq:localtail}
at \(y\) with radius \(r_0\). Restricting the integral to \(B_H(x_0)\)
and using \(d(y,\cdot)\le 2H\) there gives
\[
 \av{u^{d_0}}{B_H(x_0)}\le
 \frac{C(2H)^{Q+\sigma}}{|B_H|r_0^\sigma}\,i^{d_0}.
\]
Taking \(\lambda=3/2\) proves the assertion for \(M_-,M_+\) and
gives~\eqref{eq:harn} when \(M_-=M_+=M\). For each \(1<\lambda<2\),
the estimates hold with \(B_{\lambda T}(x_0)\) in place of
\(B_{3T/2}(x_0)\) and a constant depending also on \(\lambda\).
\end{prf}

\subsection{Liouville theorem for power nonlinearities}\label{sec:power}
\begin{prf}[Completion of the proof of Theorem~\ref{th:har}]
Let \(u\) be a positive entire viscosity solution of~\eqref{eq:main}
and set \(a=\inf u\). The difference \(v=u-a\) is a nonnegative
supersolution of \(\Lsm v\ge0\). Unless it vanishes identically,
Lemma~\ref{lem:min} gives \(v>0\). Adding \(a\) to a test shows that
\(v\) solves~\eqref{eq:shifted} with \(\tau=a\) on every ball.
For every \(x\in B_T\), estimate~\eqref{eq:harn} gives
\(v(x)\le C^2\inf_{B_T}v\). Since \(\inf_{\HH}v=0\), letting
\(T\to\infty\) contradicts positivity. Thus \(u\equiv a\).
\end{prf}

\begin{prf}[Proof of Corollary~\ref{cor:classical} for viscosity and pointwise solutions]
The preceding argument also applies to nonnegative viscosity solutions
when \(p\ge0\). Lemma~\ref{lem:classical} gives the pointwise assertion.
The weak assertion is proved in Section~\ref{sec:remaining}.
\end{prf}

\subsection{Kor\'anyi inversion and the fundamental decay estimate}\label{sec:radial}
For a general continuous source, the radius of the positivity ball in
Lemma~\ref{lem:propagate} can depend on the height of the solution.
The decay estimate in Proposition~\ref{prop:decay} will control the
distance between successive dyadic levels. We shall also use it to
classify supersolutions in Section~\ref{sec:super}.

Write \(\zeta(x)=|z|^2-it\) for \(x=(z,t)\). The group law gives
\[
 d(x,y)^2=|\zeta(x)+\overline{\zeta(y)}-2z\cdot\overline w|,\qquad y=(w,\tau).
\]
We use the Kor\'anyi inversion
\[
 I(z,t)=\left(\frac{z}{\zeta(x)},-\frac{t}{|\zeta(x)|^2}\right),\qquad x\ne0 .
\]
We have \(\zeta(Ix)=1/\zeta(x)\). Substitution gives
\[
 I^2x=x,\quad \rho(Ix)=1/\rho(x),\quad
 d(Ix,Iy)=\frac{d(x,y)}{\rho(x)\rho(y)} .
\]
To compute the Jacobian, write \(z=\sqrt v\,\vartheta\) with
\(\vartheta\in S^{2n-1}\). Up to a constant the measure is
\(v^{n-1}\dd v\dd t\dd\vartheta\). The map on \(v-it\) is reciprocal,
with real Jacobian \(|\zeta(x)|^{-4}\) in absolute value. The new \(v\) is
\(v/|\zeta(x)|^2\) and the angular map is a rotation for each \((v,t)\).
Thus \(|\det DI(x)|=|\zeta(x)|^{-2n-2}=\rho(x)^{-2Q}\).

For \(\omega\in\Sigma\), \(I\omega\) and \(\omega\) have horizontal
components of equal length and opposite central coordinates. Thus there
is a measure-preserving isometry \(A_\omega\), given by conjugation
\((z,t)\mapsto(\bar z,-t)\) followed by a unitary rotation, such that
\(A_\omega(I\omega)=\omega\). For \(I_\omega=A_\omega\circ I\) we obtain
\[
 d(\omega,I_\omega y)=\frac{d(\omega,y)}{\rho(y)},\qquad
 |\det DI_\omega(y)|=\rho(y)^{-2Q}.
\]

\begin{lemma}\label{lem:polar}
For \(0<b<Q/d_0\), the power \(P_b(x)=\rho(x)^{-b}\) satisfies
\begin{equation}\label{eq:powerkernel}
 \begin{aligned}
 \Lsm P_b(\delta_R\omega)&=R^{-bd_0-\sigma} C_b(\omega),\\
 C_b(\omega)&=\kr\int_{\rho(y)>1}
 \frac{(1-\rho(y)^{-b})^{d_0}
        (1-\rho(y)^{bd_0+\sigma-Q})}
      {d(\omega,y)^{Q+\sigma}}\dd y .
 \end{aligned}
\end{equation}
For \(P_0(x)=-\log\rho(x)\), the same formula holds with prefactor
\(R^{-\sigma}\) and
\begin{equation}\label{eq:logkernel}
 C_0(\omega)=\kr\int_{\rho(y)>1}
 \frac{(\log\rho(y))^{d_0}(1-\rho(y)^{\sigma-Q})}
 {d(\omega,y)^{Q+\sigma}}\dd y .
\end{equation}
The coefficients are continuous on \(\Sigma\) and
\(b^{-d_0}C_b\to C_0\) uniformly as \(b\downarrow0\).
For \(Q>\sigma\), \(C_b\) has the sign of \(\gamma-b\) at every
point. In particular \(P_\gamma\) is harmonic off the identity for
\(\Lsm\).
Moreover, for \(Q>\sigma,\ 0<b\le\gamma\) we have
\begin{equation}\label{eq:cutnonneg}
 \cutop P_b(x)\ge0\qquad(x\ne0,\ \varepsilon>0).
\end{equation}
\end{lemma}

\begin{prf}
Dilation reduces the calculation to \(R=1\). In the part \(\rho(y)<1\)
of the integral truncated at \(d(\omega,y)>\varepsilon\), put
\(y=I_\omega v\) and write \(r=\rho(v)>1\). The kernel and volume
element acquire the factor \(r^{\sigma-Q}\), and
\[
 \jm(1-r^b)=-r^{bd_0}(1-r^{-b})^{d_0}.
\]
Set \(D=d(\omega,v)\), \(r=\rho(v)\). The condition in the transformed
integral is \(D>\varepsilon r\). Since \(bd_0<Q\), the singularity
of \(P_b^{d_0}\) at the origin is integrable. Combining the two
integrals at the same positive cutoff gives the identity
\begin{equation}\label{eq:pairedcut}
 \frac{\cutop P_b(\omega)}{\kr}
 =\int_{r>1}\frac{(1-r^{-b})^{d_0}}{D^{Q+\sigma}}
 \left[(1-r^{bd_0+\sigma-Q})\ind_{\{D>\varepsilon r\}}
       +\ind_{\{\varepsilon<D\le\varepsilon r\}}\right]\dd v .
\end{equation}
For \(Q>\sigma\) and \(b\le\gamma\) both terms are nonnegative. The scaling factor is
\(R^{-bd_0-\sigma}\) and the new cutoff is \(\varepsilon/R\),
which proves~\eqref{eq:cutnonneg}. For \(0<\varepsilon<1/2\),
\(r\le1+D\) gives
\(\{\varepsilon<D\le\varepsilon r\}\subset
 B_{\varepsilon/(1-\varepsilon)}(\omega)\setminus B_\varepsilon(\omega)\)
up to null sets. The volume of this shell is
\[
 \omega_Q\varepsilon^Q\big[(1-\varepsilon)^{-Q}-1\big]
 \le C\varepsilon^{Q+1}.
\]
Since \(0\le1-r^{-b}\le b(r-1)\le bD\) for \(r>1\), the unpaired
term in~\eqref{eq:pairedcut} is bounded by
\[
 C\varepsilon^{d_0}\varepsilon^{-Q-\sigma}\varepsilon^{Q+1}
 =C\varepsilon^{m-\sigma}\longrightarrow0 .
\]
The paired part gives~\eqref{eq:powerkernel}.
For the logarithm, Kor\'anyi inversion reverses the sign of the increment,
giving~\eqref{eq:logkernel} with the same cutoff error.
Near \(\omega\) the paired numerator is bounded by \(Cd(\omega,y)^m\).
Indeed \(0\le\rho(y)-1\le d(\omega,y)\) there, and the two
factors vanish to orders \(d_0\) and one. The omitted part of the
paired integral where \(D\le\varepsilon r\) is likewise
\(O(\varepsilon^{m-\sigma})\), uniformly in \(\omega\).
For the power kernel at infinity it suffices to integrate
\((1+r^{bd_0+\sigma-Q})r^{-1-\sigma}\) over \(r>2\).
To pass to the limit after division by \(b^{d_0}\), use
\((1-r^{-b})/b\le\log r\). For \(0<b\le b_1<Q/d_0\) a common
integrable majorant for the radial tail, including the logarithmic
case, is
\[
 C(1+\log r)^{d_0}(r^{-1-\sigma}+r^{-1-Q+b_1d_0}).
\]
Removing a small ball about the singularity and a large exterior
region leaves a continuous integrand on a compact set away from the
diagonal. The uniform estimates on the two omitted regions give
continuity and uniform convergence. The sign follows directly
from the second factor in~\eqref{eq:powerkernel}.
\end{prf}

We need a local version that remains uniform even at characteristic
points when \(2d_0\le\sigma\).
\begin{lemma}\label{lem:radialpv}
Let \(x\) range over a closed annulus away from zero. Suppose \(g\) has
a bounded \(C^2\) norm on a slightly larger radial interval and
\(|g'|\ge c>0\) there. For \(B(x)=g(\rho(x))\), the absolute value of
the principal value over \(d(x,y)<r\) is at most \(Cr^{m-\sigma}\)
for all sufficiently small \(r\). The constants are uniform with the
indicated bounds, also after left translation of the center.
\end{lemma}
\begin{prf}
Scale \(x\) to \(\omega\in\Sigma\), replacing \(g(t)\) by \(g(\rho(x)t)\).
For \(t=\rho(y)>1\) close to 1 and \(a=\log t\), Taylor's formula gives
\[
 g(1)-g(e^{\pm a})=\mp g'(1)a+O(a^2).
\]
Since \(|g'|\) is bounded below, each segment joining a leading term
to its actual increment stays at distance at least \(ca\) from zero
and within distance \(Ca\) of zero. Thus \(|\jm'|\le Ca^{d_0-1}\)
along either segment, also for \(d_0<1\). Oddness cancels the leading
terms and \(t^{\sigma-Q}=1+O(a)\), giving
\[
 \left|\jm(g(1)-g(t))+t^{\sigma-Q}\jm(g(1)-g(1/t))\right|
 \le C a^{d_0+1}.
\]
Write \(D=d(\omega,y)\) and pair as in Lemma~\ref{lem:polar} on \(\varepsilon<d(\omega,y)<r\).
At the inner cutoff the unpaired region lies in
\(\varepsilon<D\le\varepsilon/(1-\varepsilon)\), and at the outer
cutoff it lies in \(r\le D<r/(1-r)\), up to null boundaries.
On either region each unpaired increment is \(O(D)\).
The two cutoff errors are bounded by \(C(\varepsilon^{m-\sigma}
+r^{m-\sigma})\), and the paired integral by
\(C\int_0^{2r} t^{m-\sigma-1}\dd t\). The same estimate on
differences of small truncations gives convergence.
\end{prf}

In the following approximation of strict contacts, right translations
act on the lower test \(\phi\) with \(v\) fixed. Here \(D\phi\) denotes
the full coordinate differential.
\begin{lemma}\label{lem:right}
Let \(v\) be lower semicontinuous, possibly extended valued, finite
at a point \(x\) of strict local lower contact with \(\phi\in C^2\).
If \(D\phi(x)\ne0\), there exist \(c_j\to0,\ x_j\to x\) such that
\(\phi(\,\cdot\,c_j^{-1})+a_j\) touches \(v\) from below at \(x_j\),
\(\gh[\phi(\,\cdot\,c_j^{-1})](x_j)\ne0\), \(a_j\to0\) and
\(v(x_j)\to v(x)\). The contacts may be taken on a fixed small
neighborhood of \(x\).
\end{lemma}
\begin{prf}
Normalize \(\phi(x)=v(x)\). On a small compact neighborhood \(K\)
minimize
\[
 H(c)=\min_{y\in K}\{v(y)-\phi(yc^{-1})\}.
\]
This is locally Lipschitz in the coordinates of \(c\), by the uniform
derivative bound for the smooth terms. All minimizers tend to \(x\)
as \(c\to0\), by strictness and lower semicontinuity. Suppose that all
minimizers are characteristic for all \(c\) close to 0. Along a horizontal
line \(c_\tau=c(\tau e,0)\) the derivative of \(H\), wherever it exists,
equals the derivative obtained by freezing any minimizer. Indeed the
difference from the frozen competitor has a local maximum zero.
Since \(y c_\tau^{-1}=y(-\tau e,0)c^{-1}\), this derivative vanishes
by the characteristic condition. The restriction of \(H\) to each
such line is absolutely continuous, hence constant. For the first
coordinate vector \(e_1\in\CC^n\) and \(a,b\in\RR\), the group law gives
\[
 (ae_1,0)(ibe_1,0)(-ae_1,0)(-ibe_1,0)=(0,-4ab).
\]
With \(a=\sqrt{|t|}/2\) and \(b=-\operatorname{sgn}(t)a\), these four
horizontal segments starting at \((z,0)\) end at \((z,t)\).
Together with the segment from \(0\) to \((z,0)\), they lie in the
given neighborhood for all sufficiently small \((z,t)\).
Thus \(H(c)=H(0)\) near zero.
Using \(y=x\) as a competitor gives
\(\phi(xc^{-1})\le\phi(x)\) there, contrary to \(D\phi(x)\ne0\).
Taking noncharacteristic minimizers and \(a_j=H(c_j)\) proves the claim.
\end{prf}

Left translations move the center of a radial barrier and commute with
\(\Lsm\). The estimate in Lemma~\ref{lem:radialpv} is uniform in the
center for every \(m>1\).
\begin{lemma}\label{lem:radmove}
Let \(K\) be compact and let
\(H(c)=\min_{y\in K}\{v(y)-g(\rho(c^{-1}y))\}\) for \(c\) near \(0\).
Assume the minimizers are interior, their distances from \(c\) lie
in a fixed compact subinterval of \((0,\infty)\) on which \(g\) is
smooth with nonzero derivative, and \(H\) is finite. Assume \(v\) is
lower semicontinuous and the barrier continuous on the distances used.
Arbitrarily close to \(0\) there are centers with a noncharacteristic
minimizer.
\end{lemma}
\begin{prf}
The function \(H\) is locally Lipschitz by freezing minimizers, since
only the indicated smooth part is used for nearby centers. At a
characteristic minimizer \(c^{-1}y=(0,t)\), \(t\ne0\). For
\(c_\tau=c(\tau e,0)\) the fourth power of the frozen distance is
\(\tau^4|e|^4+t^2\). Its derivative at zero vanishes. If every
minimizer were characteristic, the horizontal segment argument in
Lemma~\ref{lem:right} would make \(H\) locally constant. Varying \(c\)
in the central direction with a minimizer frozen changes the distance
to \(|t-\tau|^{1/2}\), with nonzero derivative. This is incompatible
with a constant minimum.
\end{prf}

\begin{prop}\label{prop:decay}
For a finite nonnegative lower semicontinuous supersolution \(v\in\tail\)
of \(\Lsm v\ge0\), the following assertions hold. If \(Q\le\sigma\),
then \(v\) is constant. If \(Q>\sigma\), then
\begin{equation}\label{eq:sharpdecay}
 v(y)\ge c\left(\frac R{R+d(x,y)}\right)^\gamma
 \av{v^{d_0}}{B_R(x)}^{1/d_0}\qquad(x,y\in\HH,\ R>0).
\end{equation}
\end{prop}
\begin{prf}
Let \(P=P_\gamma\) for \(Q>\sigma\) and \(P=P_0\) for \(Q\le\sigma\).
In either case \(\Lsm P\le0\) off zero. We construct a continuous
radial function \(B\), bounded above, that agrees with \(P\) on
\(\rho\ge1\) and satisfies \(\Lsm B<0\) on \(\rho\ge2\).
Set \(B=K\) on \(B_{1/2}\), interpolate
linearly in the radius up to \(P(1)\), and choose \(K\) large.
To see the sign, take \(r=\rho(x)\ge2\) and \(l=P(x)\).
For \(y\in B_1\), \(r/2\le d(x,y)\le3r/2\), \(P(y)\ge0\),
and \(l\le1\). On \(B_{1/2}\) the change in the numerator is
\[
 \jm(l-K)-\jm(l-P(y)).
\]
For \(P=P_\gamma\), its upper bound is
\(-(K-1)^{d_0}+C(1+P(y)^{d_0})\), and on the remaining region
the positive part is bounded by \(C(1+P(y)^{d_0})\).
This gives strict negativity by integrability.
For \(P=P_0\), write \(L=-l=\log r\). The change equals
\((L+P(y))^{d_0}-(L+B(y))^{d_0}\).
Here \(\sigma\ge Q\ge4\) implies \(d_0>1\). For \(A\ge0\),
\[
 (L+A)^{d_0}-L^{d_0}
 \le C_{d_0}(L^{d_0-1}A+A^{d_0}),\qquad
 (L+K)^{d_0}-L^{d_0}\ge c_{d_0}(L^{d_0-1}K+K^{d_0}).
\]
Since \(P,P^{d_0}\in L^1(B_1)\) and \(d(x,y)\) is comparable to \(r\)
on \(B_1\), the change in the integral, divided by \(\kr r^{-Q-\sigma}\),
is bounded above by
\[
 C(L^{d_0-1}+1)-c(L^{d_0-1}K+K^{d_0}).
\]
One sufficiently large \(K\) makes this negative for all \(r\ge2\).

Suppose \(Q>\sigma\) and first take \(x=0,\ R=1\). Set
\(A=\av{v^{d_0}}{B_1}^{1/d_0}\), assumed positive. For \(y\in B_4\),
Lemma~\ref{lem:mean} and \(B_1\subset B_5(y)\) give
\(v(y)\ge c_1 A\). Choose \(k>0\) with \(k\sup B<c_1/2\).
If \(v-kAB\) is negative somewhere, the same holds with a uniform
negative gap for \(B(c^{-1}\cdot)\) for all sufficiently small \(c\).
Since \(B(c^{-1}y)\to0\) uniformly for small \(c\) as \(\rho(y)\to\infty\),
all negative minima lie in the interior of a common compact annulus
outside \(\overline B_4\). Distances from \(c\) on this annulus are
bounded above and bounded away from \(2\). By Lemma~\ref{lem:radmove}
some nearby center gives a noncharacteristic minimum. The barrier plus the
minimum is a global lower test there. Replacing the exterior values
of \(v\) by this smaller function increases the operator. Thus
\(0\le(kA)^{d_0}\Lsm B(c^{-1}y)<0\), a contradiction. This proves
the bound for \(\rho(y)\ge4\), and the bound inside was already obtained.
Translation and dilation give~\eqref{eq:sharpdecay}.

For \(Q\le\sigma\), subtract \(\inf v\). If the resulting function is
nonconstant, it is strictly positive by Lemma~\ref{lem:min}. Denote
it again by \(v\). Choose \(0<c_1<\tfrac12\min_{\overline B_4}v\).
For all sufficiently large \(T\), \(c_1(1+B/T)<v\) on \(\overline B_4\)
and the same strict bound holds for nearby centers. This barrier tends
to \(-\infty\) at infinity. The preceding minimum argument applies,
giving \(v\ge c_1(1+B/T)\) everywhere. Sending \(T\to\infty\)
contradicts \(\inf v=0\).
\end{prf}

\subsection{Liouville theorem for continuous nonlinearities}\label{sec:general}
\begin{prop}[A dyadic summability criterion]\label{prop:series}
Let \(f:(0,\infty)\to(0,\infty)\) be continuous and let \(u\in\tail\)
be a positive entire viscosity solution of~\eqref{eq:source}.
If \(u\) is bounded or \(Q\le\sigma\), then \(u\) is constant.
For \(Q>\sigma\) there exists \(c_*\in(0,1/16)\), depending only on
\(n,m,s,q\), such that constancy also follows if, for some integer \(j_0\),
\begin{equation}\label{eq:series}
 \sum_{j\ge j_0}2^{-j/\gamma}
 \left(\frac{\max_{[2^j,\,2^{j+2}]} f}
            {\min_{[c_*2^j,\,2^{j-3}]} f}\right)^{1/q}<\infty .
\end{equation}
\end{prop}
\begin{prf}
Since \(\Lsm u\ge0\), Proposition~\ref{prop:decay} settles \(Q\le\sigma\).
Suppose \(Q>\sigma\) and take \(c_*=c_{b_*}\) from Proposition~\ref{prop:upper}.
We use Lemma~\ref{lem:propagate} with \(M_-=M_+=M\). The common factor \(M\) cancels in~\eqref{eq:ratio}.
If \(u\) is bounded and nonconstant, set
\(\tau=\inf u\) and \(v=u-\tau\). Lemma~\ref{lem:min} gives \(v>0\),
and translating the tests replaces \(Mf(u)\) by \(Mf(\tau+v)\).
Maximize \(v(x)(H-d(0,x))^{Q/d_0}\) in \(\overline B_H\) with \(H=3T/2\).
The selected height \(A\) lies in \([v(0),\sup v]\). Both intervals
for the arguments of \(f\) in~\eqref{eq:ratio} therefore lie in the fixed
compact interval \([\tau+c_*v(0),\tau+2\sup v]\subset(0,\infty)\).
We can use a single \(D\) for all \(T\). Lemma~\ref{lem:propagate}
and the two average estimates in the proof of Theorem~\ref{th:har}
give \(v(0)\le C D^{Q/d_0}\inf_{B_T}v\). Sending \(T\) to infinity is
a contradiction.

Suppose now that \(u\) is unbounded and~\eqref{eq:series} holds. Set
\[
 D_j=\max\left\{1,\frac{\max_{[2^j,\,2^{j+2}]} f}
                             {\min_{[c_*2^j,\,2^{j-3}]} f}\right\}^{1/q}.
\]
Then \(\sum_{j\ge j_0}2^{-j/\gamma}D_j<\infty\), since \(\gamma>0\).
Fix \(y\in\HH\). For large \(j\) the level \(a_j=2^j\) is attained
by continuity and connectedness.
For any \(x_j\) at this level put
\[
 H_j=1+d(x_j,y),\qquad
 r_j=\min\{H_j,\operatorname{dist}(x_j,\{u\ge2a_j\})\}.
\]
Then \(r_j>0\) and \(u\le2a_j\) on \(\overline B_{r_j}(x_j)\), by
continuity along dilation rays from \(x_j\). Maximize
\(u(g)(r_j-d(x_j,g))\) on this ball, with maximizing point \(x\),
height \(A=u(x)\) and \(h=r_j-d(x_j,x)\). Since \(Ah\ge a_jr_j\),
we have \(a_j\le A\le2a_j\) and \(h\ge r_j/2\). The intervals
\([A,2A]\) and \([c_*A,b_*A]\) are contained respectively in
\([2^j,2^{j+2}]\) and \([c_*2^j,2^{j-3}]\), since \(b_*\le1/16\).
Lemma~\ref{lem:propagate} with \(\tau=0,\ \beta=1,\ D=D_j\) gives
\(u\ge b_* a_j/4\) in \(B_{l_j}(x)\), \(l_j=c r_j/D_j\le H_j\).
As \(d(x,y)\le2H_j\), estimate~\eqref{eq:sharpdecay} yields
\[
 u(y)\ge c_1a_j\left(\frac{l_j}{l_j+d(x,y)}\right)^\gamma,\qquad
 \frac{r_j}{H_j}\le C u(y)^{1/\gamma}2^{-j/\gamma}D_j=:\epsilon_j .
\]
The bound is uniform over all choices of \(x_j\).
By~\eqref{eq:series}, \(\sum_j\epsilon_j<\infty\).
Choose \(J\) so large that \(\epsilon_j<1\) for \(j\ge J\).
Then \(r_j<H_j\). Choose \(x_{j+1}\) to be a nearest point of
\(\{u\ge2a_j\}\). Properness gives attainment, and continuity along
a dilation ray gives \(u(x_{j+1})=2a_j\).
Since \(H_{j+1}\le H_j+r_j\le(1+\epsilon_j)H_j\),
\[
 H_j\le H_J\prod_{k=J}^{j-1}(1+\epsilon_k)
 \le H_J\exp\left(\sum_{k=J}^\infty\epsilon_k\right)=:R<\infty .
\]
Thus \(2^j=u(x_j)\le\max_{\overline B_R(y)}u\) for every \(j\ge J\),
a contradiction.
\end{prf}

\begin{prf}[Proof of Theorem~\ref{th:source}]
By Proposition~\ref{prop:series} it remains to verify~\eqref{eq:series}
under~\eqref{eq:growth} when \(Q>\sigma\). For all large \(j\), if
\(c_*2^j\le r\le2^{j-3}\) and \(2^j\le t\le2^{j+2}\), then
\(1\le r\le t\le(4/c_*)r\). Thus \(f(t)\le C_{4/c_*}2^{j\theta}f(r)\).
The series is bounded by a constant times
\(\sum_{j\ge j_0}2^{-j(1/\gamma-\theta/q)}\), which converges.
\end{prf}

\medskip\noindent\textit{Remark (Different coefficients in the contact inequalities).}
Theorem~\ref{th:source} and Proposition~\ref{prop:series} remain valid if
\eqref{eq:source} is replaced by
\[
 M_- f(u)|\gh u|^q\le \Lsm u\le M_+ f(u)|\gh u|^q,\qquad 0<M_-\le M_+ .
\]
The left inequality is tested from below and the right one from above
as in Definition~\ref{def:visc}. In~\eqref{eq:ratio} it suffices to
multiply \(D\) in the bounded case and each \(D_j\) in the unbounded
case by \((M_+/M_-)^{1/q}\). This leaves the summability condition unchanged.

\Needspace*{5\baselineskip}
\medskip\noindent\textit{An oscillating coefficient.}
For \(Q>\sigma\) and \(0<\theta<q/\gamma\), take
\(f(t)=1+t^\theta(1+\cos(\log t))\).
For \(1\le r\le t\le Lr\), we have \(f(t)\le(1+2L^\theta)r^\theta f(r)\).
With \(r_j=e^{(2j+1)\pi}\) and \(t_j=e^\pi r_j\), the ratio
\(f(t_j)/f(r_j)=1+2e^{\pi\theta}r_j^\theta\) excludes every smaller
exponent in~\eqref{eq:growth}. Theorem~\ref{th:source} still gives constancy.
In particular, if \(q>\sigma\), we may choose
\(\sigma/\gamma<\theta<q/\gamma\). No exponent below
\(\sigma/\gamma\) then satisfies the growth bound.

\medskip\noindent\textit{The summability condition.}
We use \(D_j\) from the proof of Proposition~\ref{prop:series}.
At the limiting exponent, for \(\nu>q\) the function
\[
 f(t)=1+\frac{t^{q/\gamma}\sin^2 t}{\log^\nu(e+t)}
\]
satisfies \(2^{-j/\gamma}D_j\le C(2^{-j/\gamma}+j^{-\nu/q})\)
for large \(j\), since \(f\ge1\). Taking \(r=k\pi\) and \(t=r+\pi/2\)
with \(L=2\) and letting \(k\to\infty\) shows that~\eqref{eq:growth}
fails for every \(\theta<q/\gamma\), even when \(\nu>q\).
The function \(f(t)=\exp[-t(2+\sin t)]\) also
satisfies~\eqref{eq:series}. The ratio of the maximum to the minimum there
is at most \(\exp(-2^j+3\cdot2^{j-3})\), so \(D_j=1\) eventually.
Yet \(f(r+\pi)/f(r)=e^{2r-\pi}\) at \(r=2k\pi+\pi/2\).
Thus~\eqref{eq:growth} fails for every finite \(\theta\).

\section{Sharp thresholds for viscosity supersolutions}\label{sec:super}
Proposition~\ref{prop:decay} settles the case \(Q\le\sigma\).
For \(Q>\sigma\) we first treat \(0<q<\sigma\), then determine the
sharp coefficients for \(q=\sigma\). We complete the proofs of
Theorems~\ref{th:infima} and~\ref{th:radial} in
Sections~\ref{sec:classify} and~\ref{sec:radclass}, respectively.

\subsection{Truncation and radial constructions}\label{sec:below}
We assume \(Q>\sigma\) and begin with two facts valid for every \(q>0\).
\begin{lemma}\label{lem:truncpower}
Let \(0<b<\gamma\), \(A,R>0\), and set
\[
 V(x)=A\max\{1,\rho(x)/R\}^{-b},\qquad
 C_{\min}(b)=\min_{\omega\in\Sigma}C_b(\omega)>0.
\]
Then \(V\) is a supersolution of~\eqref{eq:main} provided
\begin{equation}\label{eq:trunccondition}
 b(p+q-d_0)+q-\sigma\ge0,\qquad
 M\le C_{\min}(b)b^{-q}A^{d_0-p-q}R^{q-\sigma}.
\end{equation}
Moreover \(C_{\min}(b)/b^{d_0}\to\min_\Sigma C_0>0\) as \(b\downarrow0\).
\end{lemma}
\begin{prf}
On \(\rho\le R\) every lower test has zero gradient. Outside this ball
\(V\) agrees with \(AR^b P_b\), and its values on the ball are smaller.
By monotonicity of \(\jm\) and Lemma~\ref{lem:polar}, at \(r=\rho(x)>R\),
\[
 \Lsm V(x)\ge C_{\min}(b)V(x)^{d_0}r^{-\sigma},\qquad
 |\gh V(x)|=b V(x)r^{-1}|\gh\rho(x)|\le b V(x)r^{-1}.
\]
At a noncharacteristic point the quotient
\(\Lsm V/(V^p|\gh V|^q)\) is therefore bounded below by
\[
 C_{\min}(b)b^{-q}A^{d_0-p-q}R^{q-\sigma}
      (r/R)^{b(p+q-d_0)+q-\sigma}.
\]
At a lower contact the test gradient is the actual gradient and using
the test in the ball only increases the integral. This proves the
claim. The limit follows from the uniform convergence in
Lemma~\ref{lem:polar}.
\end{prf}

\begin{lemma}\label{lem:cut}
Suppose \(u\) is a nonconstant positive supersolution of
\(\Lsm u\ge M f(u)|\gh u|^q\), where \(f>0\) is continuous.
Let \(a=\inf u\). For every \(L>0\),
\[
 w_L=\min\{u-a,L\}>0,\qquad \inf w_L=0,\qquad
 \Lsm w_L\ge M\left(\inf_{0<t\le L} f(a+t)\right)|\gh w_L|^q .
\]
\end{lemma}
\begin{prf}
Apply Lemma~\ref{lem:min} to \(u-a\). At a point with \(w_L<L\),
a lower test for \(w_L\) plus \(a\) is a lower test for \(u\).
The exterior values after truncation can only increase the operator
at contact. At \(w_L=L\) a lower test has a local maximum, and its
horizontal gradient vanishes.
\end{prf}

\subsection{The case \texorpdfstring{\(0<q<sm\)}{0 < q < sm}}\label{sec:lowerlimit}
\begin{lemma}\label{lem:rates}
Let \(0<q<\sigma\). If \(v>0\) is an entire supersolution
of~\eqref{eq:main} with \(\inf v=0\), then \(\delta=p+q-d_0>0\).
With \(\alpha=(\sigma-q)/\delta\), we have
\begin{equation}\label{eq:rates}
 c\,\av{v^{d_0}}{B_1}^{1/d_0}(1+R)^{-\gamma}
 \le \min_{\overline B_R}v
 \le C\left(\frac{\kr}{M}\right)^{1/\delta}R^{-\alpha}
 \qquad(R\ge R_*).
\end{equation}
Here \(c=c(n,m,s)\) and \(C=C(n,m,s,p,q)\). The starting radius
\(R_*\) may also depend on \(v(0)\) and \(M/\kr\).
\end{lemma}
\begin{prf}
Apply~\eqref{eq:sharpdecay} with center \(0\) and radius \(1\)
to obtain the lower bound for every \(R>0\). For the upper bound define
\[
 V(t)=\min_y\{v(y)+t^{-\ell}F(y)\}.
\]
The minimum exists by coercivity and lower semicontinuity.
The bound \(F(y)\le t^\ell v(0)\) forces all minimizers to tend to
the origin as \(t\downarrow0\). Thus \(V(0+)=v(0)\).
The function \(V\) is nonincreasing, and comparison with each fixed
competitor gives \(V(\infty)=\inf v=0\). As in Lemma~\ref{lem:deriv},
\(V\) is locally Lipschitz on \((0,\infty)\).

For \(0<A<v(0)/2\) choose \(t_1<t_2\) with \(V(t_1)=2A,\ V(t_2)=A\).
For \(r=t A^{1/\ell}\) put \(W(\eta)=v(\delta_r\eta)/A\),
\(\mu(r)=V(t)/A\), and \(r_i=t_iA^{1/\ell}\). Then
\[
 \mu(r)=\min(W+F),\quad 1\le\mu(r)\le2,\qquad
 \Lsm W\ge M A^\delta r^{\sigma-q}W^p|\gh W|^q .
\]
For every \(r\in[r_1,r_2]\), each minimizer \(\zeta\) satisfies
\(\rho(\zeta)\le4^{1/\ell}<2\). Since \(W\ge1/2\) on
\(B_{2^{-1/\ell}}\subset B_3(\zeta)\),~\eqref{eq:mean} gives
\(c\le W(\zeta)\le2\), uniformly in \(A,t\). In particular,
\(W(\zeta)^p\ge\min\{c^p,2^p\}>0\), including when \(p<0\).

If \(\zeta\ne0\), choose \(e\) active at \(\zeta\) and test from
below with \(\mu(r)-F_e\) on \(B_1(\zeta)\).
The local term is at most \(C\kr\) by Lemma~\ref{lem:gradient}.
The exterior term is bounded above by
\(2^{d_0}\kr Q\omega_Q/\sigma\). Thus
\[
 M A^\delta r^{\sigma-q}|\gh F_e(\zeta)|^q\le C\kr .
\]
At every point of differentiability of \(\mu\), comparison with a
fixed minimizing point in the original variables and
\(F(\zeta)\le4|\gh F_e(\zeta)|\) give
\[
 -r\mu'(r)=\ell F(\zeta)
 \le C(\kr/M)^{1/q} A^{-\delta/q} r^{-(\sigma-q)/q}.
\]
For \(\zeta=0\) the derivative vanishes by the same comparison.
Integrating against \(\dd r/r\) on \([r_1,r_2]\) and extending the
upper limit on the right to infinity, we obtain
\[
 1=\mu(r_1)-\mu(r_2)
 \le\frac{Cq}{\sigma-q}(\kr/M)^{1/q}
     A^{-\delta/q}r_1^{-(\sigma-q)/q}.
\]
Thus a minimizer \(y\) for \(V(t_1)\) satisfies
\[
 v(y)\le2A,\qquad \rho(y)\le4^{1/\ell}r_1
 \le C_1(\kr/M)^{1/(\sigma-q)}A^{-\delta/(\sigma-q)} .
\]
If \(\delta\le0\), these points remain in a fixed compact set as
\(A\downarrow0\), contradicting the positive minimum of \(v\) there.
Hence \(\delta>0\). Take
\(A=(2C_1/R)^\alpha(\kr/M)^{1/\delta}\).
For all \(R\) large enough that \(2A<v(0)\), the preceding bound gives
\(\rho(y)\le R/2\), which proves~\eqref{eq:rates}.
\end{prf}

The dependence on \(M\) is necessary even if \(R_*\) is allowed to
vary. When \(S_Q(p,q)>Qd_0\), we have \(0<\alpha<\gamma\).
Lemma~\ref{lem:truncpower} gives
\(V_L=\max\{1,\rho/L\}^{-\alpha}\) with coefficient
\(M_L=C_{\min}(\alpha)\alpha^{-q}L^{q-\sigma}\). For every \(R\ge L\),
\(R^\alpha\min_{\overline B_R}V_L=L^\alpha\), which is unbounded
as \(L\to\infty\).

To treat the critical line \(S_Q(p,q)=Qd_0\), we use a lower
relaxed limit. For functions \(v_j\) on
\(\Omega=\HH\setminus\{0\}\) write
\[
 \underline v(x)=\lim_{\delta\downarrow0}
     \inf\{v_j(y):j\ge1/\delta,\ d(x,y)<\delta\}.
\]
This lower relaxed limit is lower semicontinuous, and it can equal
\(+\infty\). We test it only at finite points. Suppose the \(v_j\)
are nonnegative supersolutions of~\eqref{eq:main} on \(\Omega\).
At a finite positive contact with a noncharacteristic lower test,
\(\underline v\) satisfies the same inequality. Indeed make the contact
strict by subtracting a small multiple of the fourth power of the
coordinate distance to the contact point. Take a sequence realizing
the lower limit and minimize \(v_j-\phi\) in a fixed compact test
neighborhood along this sequence. The minimizing points \(x_j\)
converge to the strict contact \(x\), and \(v_j(x_j)\to\underline v(x)\).
Use \(\phi+v_j(x_j)-\phi(x_j)\) on \(B_r(x_j)\) for fixed small \(r>0\).
Lemma~\ref{lem:pv} gives uniform small-radius control and convergence
of the local integrals. On \(\rho(h)\ge r\), the positive parts of the
integrands below are bounded by \(C\rho(h)^{-Q-\sigma}\).
Since \(\liminf_j v_j(x_jh)\ge\underline v(xh)\) for \(xh\ne0\),
Fatou's lemma applied to the difference between this majorant and
the integrand gives
\[
 \begin{aligned}
 &\limsup_{j\to\infty}\int_{\rho(h)\ge r}
 \frac{\jm(v_j(x_j)-v_j(x_jh))}{\rho(h)^{Q+\sigma}}\dd h\\
 &\qquad\le\int_{\rho(h)\ge r}
 \frac{\jm(\underline v(x)-\underline v(xh))}{\rho(h)^{Q+\sigma}}\dd h .
 \end{aligned}
\]
The supersolution inequality rules out a value of \(-\infty\) on
the right. Remove the strict perturbation and apply Lemma~\ref{lem:test}.

\begin{lemma}\label{lem:touchfund}
Suppose \(w\ge kP_\gamma\) on \(\Omega\), \(k>0\), is lower
semicontinuous, has equality at some \(e\in\Sigma\), and satisfies
\(\Lsm w\ge0\) at all finite noncharacteristic lower contacts on
\(\Omega\) in the preceding sense. Then \(w=kP_\gamma\) everywhere.
\end{lemma}
\begin{prf}
Write \(P=kP_\gamma\). Choose a smooth nonnegative \(\chi\) supported
in \((3/4,5/4)\), with maximum one attained at radius 1.
For \(\delta>0\) small put \(g_\delta(r)=kr^{-\gamma}+\delta\chi(r)\).
On \([1/3,3]\) its derivative is negative and bounded away from zero
uniformly. Minimize \(w(y)-g_\delta(\rho(c^{-1}y))\) on
\(1/2\le\rho(y)\le2\). For \(c=0\) the minimum is \(-\delta\).
For \(\rho(c)\) sufficiently small, the translated radii lie in
\([1/3,3]\) and the change of the barrier on the annulus is less
than \(\delta/4\). The minimum is at most \(-3\delta/4\), while
outside \(3/4<\rho<5/4\) the difference is at least \(-\delta/4\).
Hence the minimizers stay in a common interior annulus.
By Lemma~\ref{lem:radmove} choose such a \(c_\delta\) with
\(\rho(c_\delta)<\delta\) and a noncharacteristic minimizing point
\(x_\delta\). Along a subsequence as \(\delta\downarrow0\),
\(x_\delta\to x_*\), \(w(x_\delta)\to P(x_*)\), and
\(w(x_*)=P(x_*)\). The last equality uses lower semicontinuity.

Add the minimum to the shifted barrier. For all small fixed \(r>0\)
this is a lower test on \(B_r(x_\delta)\). Lemma~\ref{lem:radialpv}
bounds the local integral by \(Cr^{m-\sigma}\), uniformly even if
\(x_*\) is on the central axis. First let \(\delta\downarrow0\)
at fixed \(r\). The exterior upper limit argument above gives
\[
 0\le Cr^{m-\sigma}+\kr\int_{\rho(h)\ge r}
 \frac{\jm(P(x_*)-w(x_*h))}{\rho(h)^{Q+\sigma}}\dd h .
\]
If \(w>P\) somewhere, lower semicontinuity gives a closed ball
\(E\Subset\Omega\setminus\{x_*\}\) of positive measure on which
\(w\ge P+\epsilon\) for some \(\epsilon>0\). Write
\(A(y)=P(x_*)-P(y)\). Strict monotonicity of \(\jm\) gives
\[
 c_\epsilon:=\kr\int_E
 \frac{\jm(A(y))-\jm(A(y)-\epsilon)}{d(x_*,y)^{Q+\sigma}}\dd y>0 .
\]
Since \(w\ge P\) throughout \(\Omega\), for \(0<r<\operatorname{dist}(x_*,E)\) sufficiently small,
\[
 0\le Cr^{m-\sigma}+\mathcal L_{s,m}^{r}P(x_*)-c_\epsilon
 \xrightarrow{r\downarrow0}\Lsm P(x_*)-c_\epsilon=-c_\epsilon<0 ,
\]
a contradiction. Hence \(w=P\).
\end{prf}

\begin{prop}\label{prop:below}
For \(0<q<\sigma\) the first row of the table in
Theorem~\ref{th:infima} holds.
\end{prop}
\begin{prf}
First let \(v\) be a nonconstant positive supersolution with \(\inf v=0\).
Lemma~\ref{lem:rates} implies \(\alpha\le\gamma\), which by
\eqref{eq:balance} means \(S_Q(p,q)\ge Qd_0\).
Suppose equality holds, so that \(\alpha=\gamma\). We now fix
\(v,M,\kr\). The mean in~\eqref{eq:rates} is strictly positive, and
\[
 0<k=\liminf_{\rho(x)\to\infty}\rho(x)^\gamma v(x)<\infty .
\]
Indeed, the lower estimate applies at \(R=\rho(x)\). For the upper
estimate take minimizers \(x_R\) on \(\overline B_R\). Since
\(v(x_R)\to0\), they leave every compact set, and
\(\rho(x_R)^\gamma v(x_R)\le R^\gamma v(x_R)\le C(\kr/M)^{1/\delta}\).
Choose \(R_j\to\infty,\ e_j\in\Sigma\), with \(e_j\to e\) and
\(R_j^\gamma v(\delta_{R_j}e_j)\to k\). By~\eqref{eq:balance}, the rescaled functions
\(v_j(x)=R_j^\gamma v(\delta_{R_j}x)\) are supersolutions
of~\eqref{eq:main} with the same \(M\). For \(y_j\to y\ne0\),
\[
 \liminf_j v_j(y_j)
 =\rho(y)^{-\gamma}\liminf_j
 \big[(R_j\rho(y_j))^\gamma v(\delta_{R_j}y_j)\big]
 \ge kP_\gamma(y).
\]
The lower relaxed limit satisfies \(\underline v\ge kP_\gamma\) on
\(\Omega\) and \(\underline v(e)=kP_\gamma(e)\).
Lemma~\ref{lem:touchfund} yields \(\underline v\equiv kP_\gamma\) on
\(\Omega\). At \((z,0)\) with \(|z|=1\), \(kP_\gamma\) is a
noncharacteristic lower test. The limiting inequality gives
\(0\ge M k^p(k\gamma)^q>0\), a contradiction.

Conversely, \(S_Q(p,q)>Qd_0\) implies \(p+q>d_0\) and
\(0<\alpha<\gamma\). Take \(b=\alpha,\ A=1\) in
Lemma~\ref{lem:truncpower} and choose \(R\) small, since \(q-\sigma<0\).
This realizes infimum zero. If \(a=\inf u>0\) is prescribed,
Lemma~\ref{lem:cut} gives the necessary condition \(S_Q(0,q)>Qd_0\)
by taking \(L=1\). Conversely, if \(S_Q(0,q)>Qd_0\), Lemma~\ref{lem:truncpower}
with \(A=1\) gives \(0<V\le1\) with \(\inf V=0\) satisfying
\[
 \Lsm V\ge\mu|\gh V|^q,\qquad \mu=M\max_{a\le t\le a+1}t^p .
\]
Since \(\mu\ge M(a+V)^p\), \(u=a+V\) is a supersolution
of~\eqref{eq:main} with infimum \(a\).
This proves both entries for \(q<\sigma\) in Theorem~\ref{th:infima}.
The larger of \(S_Q(p,q)\) and \(S_Q(0,q)\) is \(S_Q(p_+,q)\).
\end{prf}

\subsection{Angular profiles and sharp coefficients}\label{sec:angular}
In this subsection and in Section~\ref{sec:gain} we assume
\(Q>\sigma\) and \(q=\sigma\le d_0\).
The coefficient in~\eqref{eq:powerkernel} is a function of the direction.
Moreover the horizontal gradient of the gauge vanishes at the poles.
The following reduction retains both angular effects.

\Needspace*{5\baselineskip}
\medskip\noindent\textit{Logarithmic variables and stability.}
Write \(\Omega=\HH\setminus\{0\}\), \(P_0=-\log\rho\).
Extend the formulas for \(T_b,G_b\) from the introduction to \(0<b<Q/d_0\)
and put \(T_0(t)=t,\ G_0(t)=\jm(t)\). For \(0\le b<Q/d_0\) set
\[
 \mathcal A_b W(x)=\kr\,\pv\!\int_{\HH}
 \frac{G_b(W(x)-W(xh))}{\rho(h)^{Q+\sigma}}\dd h .
\]
The viscosity interpretation uses \(\op_r^b\) on balls compactly
contained in \(\Omega\). For \(b>0,\ u=A e^{bW}\), the identity
\[
 u(x)-u(y)=b u(x) T_b(W(x)-W(y)),\qquad
 \gh u=b u\gh W
\]
holds with a smooth test at contact in the gradient formula. For \(q=\sigma\), the
supersolution inequality for~\eqref{eq:main} thus becomes
\begin{equation}\label{eq:logchange}
 \mathcal A_b W\ge
 M b^{\sigma-d_0} u^{p+\sigma-d_0}|\gh W|^\sigma .
\end{equation}
The test functions correspond by exponentiation and, on a sufficiently
small ball about a positive contact, by taking logarithms. Exterior
values are transformed by the same difference identity. The
full-space integral at a patched test makes sense because
\(e^{bd_0 W}=A^{-d_0}u^{d_0}\) has finite weighted integral.
We reserve \(P_0\) for the logarithm and write \(P_b=\rho^{-b}\)
only for \(b>0\).

For the limiting arguments and the construction of envelopes, consider
\begin{equation}\label{eq:aux}
 \mathcal A_b W+\varepsilon\rho^{-\sigma}(W-P_0)
                 \ge \lambda|\gh W|^\sigma,\qquad \varepsilon\ge0 .
\end{equation}
At a finite contact with an extended real-valued function we set
\(G_b(-\infty)=-\infty\) and interpret the exterior integral from
above when the positive part is integrable. For any \(0\le b\le B\)
and bounded \(t\), the identity
\(T_b(t)=t\int_0^1e^{-btu}\dd u\) gives
\[
 |G_b(t)-\jm(t)|\le C_B |t|^{d_0+1}
 \quad (|t|\le1),\qquad (G_b(t))_+\le(t_+)^{d_0}.
\]
If \(\phi\) is bounded in \(C^2\) on a compact test neighborhood,
use \(X,E\) as in Lemma~\ref{lem:pv} at scale \(r\).
For \(d_0\ge1\) the mean value bound is
\(C(|X|+|E|)^{d_0-1}|E|\le Cr^{d_0+1}\).
For \(0<d_0<1\) it is \(C|E|^{d_0}\le Cr^{2d_0}\).
Cancelling \(\jm(X)\) gives, without any lower bound on the gradient,
\begin{equation}\label{eq:alljets}
 \left|\kr\,\pv\!\int_{\rho(h)<r}
 \frac{G_b(\phi(x)-\phi(xh))}{\rho(h)^{Q+\sigma}}\dd h\right|
 \le C r^{\min\{d_0+1,2d_0\}-\sigma}.
\end{equation}
The exponent is positive because \(\sigma\le d_0\).
The estimate is uniform for \(0\le b\le B\) on bounded sets in \(C^2\).
After removing a small ball, continuity follows by ordinary dominated
convergence. Thus the local integrals converge when the tests converge
in \(C^2\), the contact points converge and \(b_j\to b\).

\begin{lemma}\label{lem:stability}
The following statements hold on \(\Omega\).
\begin{enumerate}
\item At lower contacts where \(D\phi\ne0\), the inequality for
noncharacteristic tests implies the full inequality, including
\(\gh\phi=0\). This holds for~\eqref{eq:aux} when
\(W\ge-C(1+\log^+\rho)\), and for nonnegative supersolutions
of~\eqref{eq:main} at positive values.
\item Suppose that \(b_j\to b\in[0,Q/d_0)\),
\(\varepsilon_j\to\varepsilon\ge0\) and \(\lambda_j\to\lambda\)
are finite limits, with \(0\le b_j\le B<Q/d_0\).
Let \(W_j\) be lower semicontinuous supersolutions of~\eqref{eq:aux}
with these parameters and with a common bound
\(W_j\ge-C(1+\log^+\rho)\). Their lower relaxed limit satisfies
the limiting inequality at every finite noncharacteristic contact.
If each \(W_j\) admits all lower tests, so does the limit.
For upper semicontinuous subsolutions the corresponding upper
stability statement holds under the common bound \(|W_j-P_0|\le C\).
\item The lower semicontinuous regularization of an infimum of
supersolutions of~\eqref{eq:aux} with the same \(b,\varepsilon,\lambda\)
and a common lower bound as in part 2 is again a supersolution at
its finite contacts. If the family admits all lower tests, so does
this regularized infimum.
\end{enumerate}
\end{lemma}
\begin{prf}
For part 1 first make the contact strict, keeping its differential,
then use Lemma~\ref{lem:right}. The translated tests converge in
\(C^2\) on a smaller neighborhood. Estimate~\eqref{eq:alljets}
applies, also with \(b=0\) for the original operator. Outside a fixed
ball the positive part of the integrand has, for \(x\) in a compact
set and the contact values bounded, the integrable majorant
\[
 C(1+\log^{d_0}(2+\rho(h)))\,\rho(h)^{-Q-\sigma}.
\]
For nonnegative functions in the original variables one can omit the
logarithm. Lower semicontinuity at \(xh\) and Fatou's lemma with
this majorant give the exterior upper limit. Remove the strict
perturbation and enlarge the test ball using monotonicity.

For part 2, at a strict lower contact choose a sequence realizing
the relaxed value and take nearby minima as in
Section~\ref{sec:lowerlimit}. On a fixed test ball use~\eqref{eq:alljets}.
Outside it the preceding majorant is independent of \(j\).
Even if an exterior value tends to \(+\infty\), the upper limit
inequality follows from \(G_{b_j}(-t)\le-t^{d_0}\) for \(t\ge0\).
For subsolutions we take maxima and need a lower bound on the
exterior integrands.
On writing \(y=xh\), the negative part on the exterior is controlled
near \(y=0\) by
\[
 C(1+|\log\rho(y)|^{d_0})\rho(y)^{-Bd_0},
\]
which is locally integrable since \(Bd_0<Q\). Here we used
\(|T_{b_j}(-t)|\le t e^{Bt}\) for \(t\ge0\).
Away from this neighborhood the negative part has a common integrable
majorant after removal of the test ball. We may
integrate in \(y\) throughout, since the moving test spheres have
measure zero and the kernels converge off them. This proves the
subsolution assertion. For part 3 choose family members \(W_j\) and
points realizing the regularized infimum at the given contact. Their
lower relaxed limit lies above the regularized infimum everywhere and
agrees at that point. Decreasing the exterior values preserves the
lower inequality. This proves part 3.
\end{prf}

A function will be called logarithmically homogeneous if
\begin{equation}\label{eq:loghom}
 W(\delta_R x)=W(x)-\log R,\qquad x\in\Omega,\ R>0 .
\end{equation}
At any finite contact of a function satisfying~\eqref{eq:loghom}, the
derivative of a smooth test on the curve \(\delta_{e^t}x\) at \(t=0\)
equals \(-1\). Its full differential is nonzero. Thus in the angular
problem Lemma~\ref{lem:stability} permits all smooth tests.
Dilation shows that tests on \(\Sigma\) suffice, since
\[
 W_R(x)=W(\delta_R x)+\log R,\qquad
 \mathcal A_b W_R(x)=R^\sigma(\mathcal A_b W)(\delta_R x)
\]
and the gradient term and the term with \(\varepsilon\) scale by the
same factor. The formulas follow by changing variables in both
integrals of a test. For small tests the radius scales by \(R^{-1}\).
In particular a bounded angular profile whose inner infimum
in~\eqref{eq:angularformula} is at least \(\lambda\) gives a
supersolution of~\eqref{eq:aux} with \(\varepsilon=0\) throughout
\(\Omega\). First use dilation at noncharacteristic contacts and
then part 1 of Lemma~\ref{lem:stability} at the remaining contacts.

\begin{lemma}\label{lem:notest}
Let \(W\) be lower semicontinuous, possibly \(+\infty\), on \(\Omega\),
with \(W\ge P_0\) and \(W(e)=0\) at some \(e\in\Sigma\). It has a
finite noncharacteristic lower contact in \(\Omega\).
\end{lemma}
\begin{prf}
Fix \(K=\overline B_R(e)\Subset\Omega\). For \(c\in B_{R/4}(e)\),
minimize \(W(y)+NF(c^{-1}y)\) on \(K\). By~\eqref{eq:Fhom}, for
all sufficiently large \(N\) and every \(y\in\partial K\),
\[
 W(y)+NF(c^{-1}y)
 \ge \min_K P_0+\tfrac N2(3R/4)^\ell
 > N(R/4)^\ell\ge W(e)+NF(c^{-1}e).
\]
Thus all minimizers are interior. If a minimizer differs from \(c\),
Lemma~\ref{lem:gradient} gives the required contact. Otherwise \(W\) is
finite on \(B_{R/4}(e)\) and comparison at \(c,c'\) in this ball gives
\[
 |W(c)-W(c')|\le N d(c,c')^\ell
 \le C_K N |c-c'|_{\rm Euc}^{\ell/2}.
\]
Since \(\ell/2>1\), subdivision of coordinate segments as in
Lemma~\ref{lem:move} gives \(W\equiv0\) near \(e\), contrary to
\(W(\delta_r e)\ge-\log r>0\) for \(r<1\) close to \(1\).
\end{prf}

\Needspace*{5\baselineskip}
\medskip\noindent\textit{Angular bounds and attainment.}
Use the polar measure \(\dd\omega\) on \(\Sigma\) defined by
\(\dd y=r^{Q-1}\dd r\dd\omega\) for \(y=\delta_r\omega\).
It can equivalently be obtained by projecting \(Q\,\mathbf 1_{B_1}\dd y\)
onto \(\Sigma\) along dilations. The formula follows first on sectors
of annuli by volume scaling, then for nonnegative measurable functions.

For \(0\le b<Q/d_0\) write \(D_b(e)=\mathcal A_b P_0(e)\) on \(\Sigma\).
By Lemma~\ref{lem:polar} and the exponential change of variables,
\[
 D_b(e)=b^{-d_0} C_b(e)\quad(b>0),\qquad D_0(e)=C_0(e).
\]
In particular \(D_b\) is uniformly bounded for \(0\le b\le\gamma\).

\begin{lemma}\label{lem:cap}
Suppose \(0\le b\le\gamma\), \(0\le\lambda\le L\) and \(W\)
is a logarithmically homogeneous lower semicontinuous supersolution
of~\eqref{eq:aux} with \(\varepsilon=0\), possibly extended valued.
If \(\min_\Sigma W=0\), then \(W_K=\min\{W,P_0+K\}\) is a supersolution
for the same \(b,\lambda\) with bounded angular part and
\(\min_\Sigma W_K=0\) for all sufficiently large \(K\) depending
only on \(L\) and the fixed parameters.
\end{lemma}
\begin{prf}
Write \(W=P_0+\Psi\), where \(\Psi\) is constant along dilations
but need not be invariant under horizontal rotations.
At a minimum \(e\in\Sigma\), \(P_0\) touches from below and the
test is permitted even at a pole. Its full value is \(D_b(e)\).
Replacing its exterior values by \(W\) can only
decrease the integral, which must stay nonnegative. In particular
\[
 \kr\int_{2<\rho(y)<3}
 \frac{G_b(\log\rho(y))-G_b(\log\rho(y)-\Psi(y))}
 {d(e,y)^{Q+\sigma}}\dd y\le D_b(e).
\]
For \(\Psi(y)\ge2\log 3\), the difference is at least
\((\Psi(y)/2)^{d_0}\). Hence
\begin{equation}\label{eq:moment}
 \int_\Sigma \Psi(\omega)^{d_0}\dd\omega\le C .
\end{equation}

Let \(W_K=\min\{W,P_0+K\}\). At points of equality with \(W\)
the supersolution inequality follows by decreasing exterior values.
At a point \(x\in\Sigma\) with \(W_K(x)=K\), every lower test is
also below \(P_0+K\) with equality at \(x\). Its gradient has norm
at most one. For \(0<\delta<1/8\), let
\(A_\delta(x)=\{y:\delta<d(x,y)<2\delta\}\). Then
\(|A_\delta(x)|=c_Q\delta^Q\) and \(|P_0|<1\) on \(A_\delta(x)\).
By Chebyshev's inequality, polar integration and~\eqref{eq:moment},
\[
 \big|A_\delta(x)\cap\{\Psi>K-2\}\big|
 \le\frac{\displaystyle\int_{1/2<\rho(y)<2}\Psi(y)^{d_0}\dd y}
          {(K-2)^{d_0}}
 \le\frac{C}{(K-2)^{d_0}}
 \qquad(K>2).
\]
For fixed \(\delta\), take \(K\) large enough that this is at most
\(c_Q\delta^Q/2\). On the remaining set of measure at least
\(c_Q\delta^Q/2\) we have \(\Psi\le K-2\) and
\[
 G_b(K-W_K(y))-G_b(-P_0(y))
 \ge G_b(1)-G_b(\log(1+2\delta))\ge c>0
\]
for all sufficiently small \(\delta\), uniformly in \(b\).
For a test of radius less than \(\delta\), comparison with \(P_0+K\)
in the local integral and on the exterior therefore gives the
lower bound \(D_b(x)+c'\delta^{-\sigma}\). Choose \(\delta\)
first to make this at least \(L\), then choose \(K\). Scaling and
Lemma~\ref{lem:test} prove the assertion.
\end{prf}

Restricting the profiles in~\eqref{eq:angularformula} to functions
of \(|z|/\rho\) preserves all admissible coefficients.
Let \(G\) be the compact group generated by unitary rotations and
\((z,t)\mapsto(\bar z,-t)\). For a logarithmically homogeneous
supersolution \(W\) with bounded angular part and \(\min_\Sigma W=0\), put
\[
 \widetilde W(x)=\min_{g\in G} W(gx).
\]
Compactness gives attainment and lower semicontinuity. Each \(g\) is
an isometric automorphism acting orthogonally on horizontal vectors.
A lower test for \(\widetilde W\) touches a minimizing \(W\circ g\),
and \(\widetilde W\le W\circ g\) on the exterior preserves the inequality.
For \(\omega=(z,t)\in\Sigma\),
\[
 G\omega=\{(w,\tau)\in\Sigma:|w|=|z|\},\qquad t^2=1-|z|^4 .
\]
Thus, with \(e_1\) the first coordinate vector in \(\CC^n\),
\[
 \psi(r)=\widetilde W\big(re_1,\sqrt{1-r^4}\big)
 \quad(0\le r\le1),\qquad
 \widetilde W(x)=P_0(x)+\psi(|z|/\rho(x)).
\]
The parametrization is continuous, so \(\psi\) is lower semicontinuous,
and \(\min_{[0,1]}\psi=\min_\Sigma W=0\).

\begin{prop}\label{prop:angular}
For \(0<b<\gamma\) one has
\[
 0<\frac{C_{\min}(b)}{b^{d_0}}\le\mathfrak c(b)\le C .
\]
The function \(\mathfrak c\) is nonincreasing and upper semicontinuous
on \((0,\gamma)\). The supremum in
\eqref{eq:angularformula} is attained for every such \(b\), and
\(\mathfrak c(b)\to0\) as \(b\uparrow\gamma\).
For \(\sigma<d_0\) the maximum in~\eqref{eq:threshold} is attained
at an interior \(b\) and a bounded angular profile.
\end{prop}
\begin{prf}
Take \(\psi=0\) for the lower bound, using \(|\gh P_0|\le1\) on
\(\Sigma\). Lemma~\ref{lem:notest} and dilation show that the
infima in~\eqref{eq:angularformula} run over nonempty sets.
Since \(T_b(t)=\int_0^t e^{-bu}\dd u\) decreases with \(b\)
for both signs of \(t\), so does each tested operator. Indeed the
comparison holds at each positive truncation and persists in the
principal value limit. This gives
monotonicity of the supremum. In particular its right limit at zero
exists in \((0,\infty]\). We next rule out an infinite limit.

If the coefficients were unbounded, take normalized logarithmically
homogeneous supersolutions \(W_j\) with coefficients \(\lambda_j\to\infty\)
and \(b_j\to b\in[0,\gamma]\) along a subsequence.
Their lower relaxed limit \(W\) satisfies \(W\ge P_0\) and \(W(e)=0\)
for a limit \(e\) of minimum points. By Lemma~\ref{lem:notest} there is
a finite noncharacteristic test. Make it strict and take approximating
minima. On a fixed small ball the tested integrals are bounded above by
\eqref{eq:alljets} and the exterior majorant in
Lemma~\ref{lem:stability}. But
\(\lambda_j|\gh\phi(x_j)|^\sigma\to\infty\), a contradiction.

Now consider normalized supersolutions with
\(\lambda_j\to\lambda>0\) and \(b_j\to b\in[0,\gamma]\).
Their lower relaxed limit \(W\) is logarithmically homogeneous, as
one sees by applying each fixed dilation and its inverse to sequences
realizing the limit. Since \(W_j\ge P_0\), compactness of the angular
minimum points gives \(\min_\Sigma W=0\).
Lemma~\ref{lem:stability} gives the limiting inequality even though
the limit may be infinite in some directions. Lemma~\ref{lem:cap}
then gives a bounded angular part without changing \(\lambda\).
Taking the minimum over the compact symmetry group, we obtain for
\(0<b<\gamma\) the bound
\(\lambda\le\mathfrak c(b)\). In fact, if \(b_j\to b\) in this interval,
pass to a subsequence realizing \(\limsup_j\mathfrak c(b_j)\) and
choose admissible coefficients \(\lambda_j\) within \(1/j\) of
\(\mathfrak c(b_j)\). The lower bound keeps their limit positive,
so the preceding argument proves upper semicontinuity. Taking \(b_j=b\)
also gives an attaining angular profile.
If instead the limiting index is \(b=\gamma\), the minimum test \(P_0\) has \(D_\gamma(e)=0\).
Any positive gap of \(W-P_0\) on an open set would strictly lower
the exterior integral for a sufficiently small test ball, which
contradicts nonnegativity. Thus \(W=P_0\). The test at the equator
gives \(0\ge\lambda\), impossible. This proves the limit at \(\gamma\).
For \(\sigma<d_0\), \(b^{d_0-\sigma}\mathfrak c(b)\) tends to zero
also at zero. A maximizing sequence stays away from both endpoints.
The compactness argument just given yields its maximum and a profile.
\end{prf}

\Needspace*{5\baselineskip}
\medskip\noindent\textit{Extraction of a homogeneous profile.}
To select a scale, we replace the Euclidean norm in the radial profiles
of~\cite[Lemma~5.2]{LS} by the Kor\'anyi gauge. The profiles are smooth
away from the identity. Their logarithmic tangents give lower bounds
even as the selected direction approaches the central axis.

\begin{prop}\label{prop:extract}
Suppose \(q=\sigma<d_0\), \(p\le d_0-\sigma\), and a positive
supersolution of~\eqref{eq:main} has infimum zero. Then
\(p=d_0-\sigma\) and \(M\le M_H\).
\end{prop}
\begin{prf}
Write \(v\) for the supersolution. Choose
\(\gamma<\nu<Q/d_0\) and define
\[
 P_{\epsilon,R}(x)=\big(1+(\rho(x)/R)^\epsilon\big)^{-\nu/\epsilon}.
\]
For fixed \(\epsilon,R>0\),~\eqref{eq:sharpdecay} implies
\(v/P_{\epsilon,R}\to\infty\) at infinity. The quotient has a
positive minimum. For each fixed \(\epsilon\), its minimum tends
to zero as \(R\to\infty\), by comparison at each fixed \(x\)
and \(\inf v=0\). Take \(\epsilon_j\downarrow0\) and \(R_j\)
so large that this minimum is at most \(1/j\). At a minimizing
\(x_j=\delta_{r_j} e_j\) we have \(a_j=v(x_j)\le1/j\), since
\(P_{\epsilon_j,R_j}\le1\). Thus \(r_j\to\infty\), by strict positivity
on compact sets. Passing to a subsequence we may assume
\[
 e_j\to e\in\Sigma,\qquad
 b_j=\frac{\nu(r_j/R_j)^{\epsilon_j}}{1+(r_j/R_j)^{\epsilon_j}}
       \longrightarrow b\in[0,\nu].
\]
The quantity \(b_j\) is the negative logarithmic derivative at \(r_j\).
Define
\[
 W_j(x)=\frac1{b_j}\log\frac{v(\delta_{r_j}x)}{a_j}.
\]
Then \(W_j(e_j)=0\). With \(t=\log\rho(x)\), the minimizing property
gives the following lower bound, uniform even when \(b_j\to0\).
\begin{align}
 W_j(x)&\ge -\frac{\nu}{b_j\epsilon_j}
 \log\left(1+\frac{b_j}{\nu}(e^{\epsilon_j t}-1)\right)\notag\\
 &=-\int_0^t\frac{e^{\epsilon_j u}}
            {1+(b_j/\nu)(e^{\epsilon_j u}-1)}\dd u
 =:g_j(t).\label{eq:tangent}
\end{align}
On compact intervals \(g_j(t)\to-t\) uniformly. For \(t<0\)
we have \(g_j(t)\ge0\), and for \(t\ge0\),
\(g_j(t)\ge-t e^{\epsilon_j t}\). In particular for all large \(j\)
\[
 W_j(x)\ge-(\log^+\rho(x))\,\max\{1,\rho(x)^{\epsilon_0}\},
 \qquad 0<\epsilon_0d_0<\sigma .
\]
This bound still gives an integrable positive exterior majorant
in Lemma~\ref{lem:stability}. In fact the resulting radial tail is
bounded by a constant times
\[
 \int_2^\infty (1+\log r)^{d_0}r^{-1-\sigma+\epsilon_0d_0}\dd r<\infty .
\]
Thus the lower stability argument applies with this weaker lower
bound as well.

Let \(W\) be the lower relaxed limit. It satisfies \(W\ge P_0\),
\(W(e)=0\). Since \(q=\sigma\), spatial dilation contributes no
coefficient in~\eqref{eq:logchange}, and
\begin{equation}\label{eq:extracted}
 \mathcal A_{b_j}W_j\ge
 M b_j^{\sigma-d_0}(a_j e^{b_j W_j})^{p+\sigma-d_0}
 |\gh W_j|^\sigma .
\end{equation}
By Lemma~\ref{lem:notest}, \(W\) admits a finite noncharacteristic
lower contact. Make the test \(\phi\) strict and take nearby minima
\(y_j\) of \(W_j-\phi\) along a realizing subsequence.
Then \(W_j(y_j)\) stays bounded and \(|\gh\phi(y_j)|\ge c>0\).
By~\eqref{eq:alljets} and the preceding tail estimate, the tested
left side of~\eqref{eq:extracted} is bounded above uniformly in \(j\).
Since \(0<b_j\le\nu\),
\[
 \begin{aligned}
 C&\ge M b_j^{\sigma-d_0}
       (a_j e^{b_j W_j(y_j)})^{p+\sigma-d_0}|\gh\phi(y_j)|^\sigma\\
  &\ge c\,b_j^{\sigma-d_0} a_j^{p+\sigma-d_0}.
 \end{aligned}
\]
Consequently
\[
 b_j^{d_0-\sigma}a_j^{d_0-\sigma-p}\ge c'>0 .
\]
As \(a_j\to0\), \(b_j\to b\) and \(d_0-\sigma-p\ge0\) with
\(d_0-\sigma>0\), this forces \(p=d_0-\sigma\) and \(b>0\).

The stability proof with the majorant from~\eqref{eq:tangent} yields
\[
 \mathcal A_b W\ge \lambda|\gh W|^\sigma,\qquad
 \lambda=M b^{\sigma-d_0}>0 .
\]
The lower test \(P_0\) at \(e\) is allowed by
Lemma~\ref{lem:stability}, since the limiting \(W\ge P_0\).
It implies \(D_b(e)\ge0\), so \(b\le\gamma\).
If \(b=\gamma\), then \(D_\gamma(e)=0\). Any strict inequality
\(W>P_0\) on an open set would strictly decrease the exterior integral
at \(e\) for small test radii. Hence \(W=P_0\). Testing at
\(\omega=(z,0)\), \(|z|=1\), gives
\(0=D_\gamma(\omega)\ge\lambda|\gh P_0(\omega)|^\sigma=\lambda>0\),
a contradiction. Thus \(0<b<\gamma\).

Finally set
\[
 \widehat W(x)=\liminf_{y\to x}\inf_{R>0}
                   \{W(\delta_R y)+\log R\}.
\]
All members have the common lower bound \(P_0\) and satisfy the same
inequality. Lemma~\ref{lem:stability} gives a supersolution, still
equal to zero at \(e\), since the choice \(R=1\) gives the upper
bound zero there and the common lower bound is \(P_0(e)=0\). Replacing \(R\) by \(R T\) proves
\(\widehat W(\delta_T x)=\widehat W(x)-\log T\), also after lower
regularization. Apply Lemma~\ref{lem:cap} and minimize over the compact
rotation group. It follows that
\(\lambda\le\mathfrak c(b)\), that is,
\(M\le b^{d_0-\sigma}\mathfrak c(b)\le M_H\).
\end{prf}

\Needspace*{5\baselineskip}
\medskip\noindent\textit{Construction from an optimal profile.}
We next use an optimizing angular profile to construct a locally
semiconcave supersolution without changing the coefficient \(M\).
\begin{lemma}\label{lem:fromprofile}
Let \(0<b<\gamma,\ q=\sigma\le d_0\), \(p=d_0-\sigma\), and
\(0<M\le b^{d_0-\sigma}\mathfrak c(b)\). There is a locally semiconcave
positive supersolution of~\eqref{eq:main} bounded by one, equal to one
on a neighborhood of zero and tending uniformly to zero at infinity.
It can be chosen invariant under unitary rotations and \(t\mapsto-t\),
and nonincreasing along every dilation ray.
\end{lemma}
\begin{prf}
Take an attaining angular profile from Proposition~\ref{prop:angular}.
By~\eqref{eq:logchange}, \(e^{bW_\psi}\) satisfies the desired
inequality on \(\Omega\), because \(M b^{\sigma-d_0}\le\mathfrak c(b)\). Its \(d_0\)-th power is locally integrable
even at zero because \(bd_0<Q\). Define
\(U=\min\{1,e^{bW_\psi}\}\) with \(U(0)=1\). The truncation argument
of Lemma~\ref{lem:cut} proves the inequality everywhere. Moreover
\[
 \max\{1,\rho(x)\}^{-b}\le U(x)\le
 \min\{1,e^{b\sup\psi}\rho(x)^{-b}\}\qquad(x\ne0).
\]
We now regularize without altering \(M\). Fix
\(K_0\ge b\sup_{t\ge1/2}t^{-4}\log(1+t)\), put \(\delta_0x=0\), and let
\begin{equation}\label{eq:regularize}
 \begin{aligned}
 V_*(x)&=\min_{0\le r\le1,\ c\in\HH}
            e^{K_0\rho(c)^4}U(c^{-1}\delta_r x)\\
       &=\min_{0\le r\le1,\ y\in\HH}
            e^{K_0\rho((\delta_r x)y^{-1})^4}U(y).
 \end{aligned}
\end{equation}
The first expression is bounded below, for each \(r,c\), by
\(e^{K_0\rho(c)^4}(1+\rho(c)+\rho(x))^{-b}\). The choice \(c=0,\ r=1\)
gives a value at most one. Thus on each compact neighborhood the
minimizing \(c\)'s are in a common compact set, the minimum is attained
by lower semicontinuity, and \(0<V_*\le U\). The change of variables
\(y=c^{-1}\delta_r x\) gives the second expression and confines its
minimizers to a common compact set as well.

In the first representation, each member with \(r>0\) is a
supersolution with the same coefficient, since left
translations preserve the operator and the multiplier for a change
of amplitude \(l\) and scale \(r\) is \(l^{d_0-p-q}r^{\sigma-q}=1\).
At \(r=0\) the member is constant. A lower test touches an active
member and decreasing the exterior values can only increase the integral.
If \(\rho(x)\le1/2\), either \(\rho(c)\le1/2\), so that
\(\rho(c^{-1}\delta_r x)\le1\), or \(U(c^{-1}\delta_r x)\ge
(1+\rho(c))^{-b}\). Hence \(V_*=1\) there. The isometries used above
preserve the minimum. At \(\delta_R x\) the range of the dilation
parameter becomes \([0,R]\), proving monotonicity along rays.

For a bounded convex neighborhood \(K\), let \(\mathcal K\) be a
compact set of parameters containing the minimizing pairs in the
second formula of~\eqref{eq:regularize} for \(x\in\overline K\). Set
\[
 F_{r,y}(x)=e^{K_0\rho((\delta_r x)y^{-1})^4}U(y).
\]
Since \(\rho^4\) is a polynomial, \(\delta_r\) is linear in coordinates
and \(0<U(y)\le1\), the first and second derivatives in \(x\) are
uniformly bounded on \(K\times\mathcal K\). In particular,
\(D_x^2F_{r,y}(x)\le C_K I\). Hence
\[
 V_*(x)-\frac{C_K}{2}|x|_{\rm Euc}^2
 =\inf_{(r,y)\in\mathcal K}
 \left(F_{r,y}(x)-\frac{C_K}{2}|x|_{\rm Euc}^2\right)
\]
is concave on \(K\) as an infimum of concave functions.
Thus \(V_*\) is locally semiconcave and locally Lipschitz in Euclidean
coordinates. Each minimizing pair gives a smooth upper support
with the same local Hessian bound.
\end{prf}

\subsection{Strict improvement over radial thresholds}\label{sec:gain}
Recall \(R_b\) from~\eqref{eq:radquot}. By the change of variables
in Section~\ref{sec:angular}, \(D_b=C_b/b^{d_0}\) for \(b>0\) and \(D_0=C_0\).
The quotient \(R_b\) is the exact value of the inner infimum in
\eqref{eq:angularformula} for \(\psi=0\), if \(b>0\). The same assertion holds for the limiting operator
when \(b=0\). Indeed \(P_0\) itself is a test off the poles, and
replacing it locally by a lower test increases its integral. On
each closed subinterval of \([0,\gamma)\), \(D_b\) is jointly
continuous and uniformly positive by the proof of
Lemma~\ref{lem:polar}. Thus the infimum stays away from the poles
locally in \(b\), and \(R_b\) is continuous. Moreover \(R_b\to0\) as
\(b\uparrow\gamma\) by evaluation at the equator.

\begin{prop}\label{prop:gain}
For every \(0<b<\gamma\), \(\mathfrak c(b)>R_b\). Consequently
\[
 M_H>\max_{0<b<\gamma} b^{d_0-\sigma} R_b
 \quad(\sigma<d_0),\qquad
 \Lambda_H>R_0\quad(\sigma=d_0).
\]
\end{prop}
\begin{prf}
Fix \(b\in[0,\gamma)\). Write \(\Theta(x)=|z|/\rho(x)\).
The residual of \(P_0\) on \(\Sigma\) at coefficient \(R_b\) is
\[
 D_b(\omega)-R_b\Theta(\omega)^\sigma\ge0.
\]
It has a strictly positive minimum on \(\Theta\le 2\delta\)
for sufficiently small \(\delta>0\), because \(D_b\) is positive
at both poles. Take a smooth function \(\chi:[0,1]\to[0,1]\)
equal to one on \([0,\delta/2]\) and zero on \([\delta,1]\),
and put
\[
 W_\epsilon=P_0-\epsilon\chi(\Theta).
\]
This function is smooth off zero, including the central axis.
As \(\epsilon\downarrow0\), \(\mathcal A_b W_\epsilon\to D_b\)
uniformly on \(\Sigma\). To see this, use~\eqref{eq:alljets} for
the local part, the integrable logarithmic and power majorants
from Lemma~\ref{lem:stability} at zero and infinity, and ordinary
uniform continuity on the remaining compact region. The gradients
also converge uniformly there. Hence the residual stays strictly
positive on \(\Theta\le2\delta\) for all small \(\epsilon>0\).

On \(\Theta\ge2\delta\) the value and gradient at the evaluation point
are unchanged. Everywhere else the profile only decreases, so every
increment in the operator can only increase. On the fixed set
\(E=\{2<\rho(y)<3,\ \Theta(y)<\delta/2\}\), the increment increases
from \(\log\rho(y)\) to \(\log\rho(y)+\epsilon\). Thus the gain in
the operator there is at least
\[
 \frac{\kr |E|}{4^{Q+\sigma}}
 \min_{\log 2\le t\le\log 3}\big(G_b(t+\epsilon)-G_b(t)\big)>0 .
\]
For fixed sufficiently small \(\epsilon>0\), put
\[
 \eta_\epsilon=\min_{\Sigma}
 \big(\mathcal A_bW_\epsilon-R_b|\gh W_\epsilon|^\sigma\big)>0,
 \qquad
 \delta_1=\frac{\eta_\epsilon}
 {2\big(1+\|\gh W_\epsilon\|_{L^\infty(\Sigma)}^\sigma\big)} .
\]
Then
\[
 \mathcal A_b W_\epsilon
 \ge (R_b+\delta_1)|\gh W_\epsilon|^\sigma+\eta_\epsilon/2
 \quad\text{on }\Sigma .
\]
For \(b>0\), normalizing the angular minimum by an additive constant
gives \(\mathfrak c(b)\ge R_b+\delta_1>R_b\).
For the logarithmic case fix \(\delta,\epsilon,\delta_1\) at \(b=0\).
The uniform estimates above give
\(\|\mathcal A_bW_\epsilon-\mathcal A_0W_\epsilon\|_{L^\infty(\Sigma)}
\le\eta_\epsilon/2\) for all sufficiently small \(b>0\).
The same profile is therefore admissible at \(R_0+\delta_1/2\),
whence \(\Lambda_H>R_0\). For \(\sigma<d_0\)
apply the pointwise improvement at an interior maximizer of
\(b^{d_0-\sigma}R_b\), which exists by the endpoint limits.
\end{prf}

\subsection{Exclusion of the logarithmic endpoint}\label{sec:logend}
Let \(Q>\sigma=q=d_0\). By Proposition~\ref{prop:angular},
\(0<\Lambda_H=\sup_{0<b<\gamma}\mathfrak c(b)<\infty\).
Lemma~\ref{lem:fromprofile} gives a bounded continuous supersolution
with \(p=0\) and infimum zero for every \(0<M<\Lambda_H\).
To exclude equality, we first construct a logarithmically homogeneous
\emph{subsolution} at the limiting coefficient. Modifying it near the
identity will make the inequality strict in an exterior domain.

For the variational obstacle problem for nonlocal operators in
Euclidean space see Korvenp\"a\"a, Kuusi and Palatucci~\cite{KKP}.
Here we take the infimum over logarithmically homogeneous
supersolutions. The obstacle fixes the additive constant, and the
upper tests will be obtained away from the coincidence set.
\begin{prop}\label{prop:logsub}
There is a finite upper semicontinuous \(Z\) on \(\Omega\) satisfying
\begin{equation}\label{eq:logsub}
 Z(\delta_R x)=Z(x)-\log R,\quad 0\le Z-P_0\le C,\qquad
 \Lsm Z\le\Lambda_H|\gh Z|^\sigma
 \quad\text{on }\Omega .
\end{equation}
The last inequality holds for all smooth upper tests.
\end{prop}
\begin{prf}
Fix \(0<b<\gamma\), \(\Lambda_H<\lambda\le\Lambda_H+1\),
and \(\epsilon>0\). Consider lower semicontinuous logarithmically
homogeneous functions satisfying
\begin{equation}\label{eq:disc}
 W\ge P_0,\qquad
 \mathcal A_b W+\epsilon\rho^{-\sigma}(W-P_0)
 \ge\lambda|\gh W|^\sigma
\end{equation}
with all lower tests and with \(W-P_0\) bounded.
The class is nonempty because \(P_0+\lambda/\epsilon\) belongs to it.
Indeed \(D_b\ge0\) and \(\rho|\gh P_0|\le1\).
Let \(U\) be the lower semicontinuous regularization of its infimum.
By Lemma~\ref{lem:stability} and dilation, \(U\) belongs to this class,
is its smallest member, and
\[
 0\le U-P_0\le\lambda/\epsilon .
\]
Write \(l=\min_\Sigma U\), \(k=\sup_\Sigma U\), and
\(U^*(x)=\limsup_{y\to x}U(y)\). Both \(U,U^*\) satisfy
\eqref{eq:loghom}. Moreover \(k=\max_\Sigma U^*\). Indeed, if
\(x_j\to e\in\Sigma\), then
\(U(x_j)=U(\delta_{1/\rho(x_j)}x_j)-\log\rho(x_j)\le k-\log\rho(x_j)\).
The reverse bound follows from \(U^*\ge U\) and compactness.

\medskip\noindent\textit{The upper inequality above the obstacle.}
Fix \(x\) with \(U^*(x)>P_0(x)\). Let \(\phi\) touch \(U^*\)
from above at \(x\), so \(\phi(x)=U^*(x)\). Set \(U_x(x)=U^*(x)\)
and \(U_x(y)=U(y)\) for \(y\ne x\). For every sufficiently small
contact ball \(B_r(x)\) we claim that
\begin{equation}\label{eq:perron}
 \op^b_r[\phi,U_x](x)
   +\epsilon\rho(x)^{-\sigma}(U^*(x)-P_0(x))
 \le\lambda|\gh\phi(x)|^\sigma .
\end{equation}
The exterior integrand in~\eqref{eq:perron} has numerator
\(G_b(U^*(x)-U(xh))\). Replacing \(U\) by \(U^*\) outside \(B_r(x)\)
can only decrease the left side and gives the usual subsolution
inequality. The stronger inequality gives both the angular moment
estimate at a minimum and the annular estimate at a maximum
for the same function \(U\).

If~\eqref{eq:perron} fails, shrink \(r\) so that the test is above
\(P_0\) by a fixed positive amount on \(B_{2r}(x)\). The strict
reverse inequality persists when shrinking because \(\phi\ge U\)
on the original contact ball. Add a small positive multiple of
the fourth power of the coordinate distance from \(x\) to the test.
By~\eqref{eq:alljets} the strict failure persists, and the contact
is strict. Fix this \(r\). For all \(y\) sufficiently close to \(x\)
and all sufficiently small \(\delta>0\), the strict reverse inequality
holds with \(\phi-\delta\) on \(B_r(y)\) and \(U\) outside.
Indeed, the local term is continuous by~\eqref{eq:alljets}.
Writing \(z=yh\), the exterior term becomes
\[
 \kr\int_{d(y,z)\ge r}
 \frac{G_b(\phi(y)-\delta-U(z))}{d(y,z)^{Q+\sigma}}\dd z .
\]
The bound on \(U-P_0\) and \(bd_0<Q\) give the integrable majorants
from Lemma~\ref{lem:stability}. Since the moving sphere is null,
dominated convergence gives continuity in \((y,\delta)\) without
any continuity assumption on \(U\).

Choose \(0<\eta<r/4\) so that the strict reverse inequality holds
in \(B_\eta(x)\) for all sufficiently small \(\delta>0\). Put
\[
 V(y)=
 \begin{cases}
  \min\{U(y),\phi(y)-\delta\},&y\in B_\eta(x),\\
  U(y),&y\notin B_\eta(x).
 \end{cases}
\]
By strict contact, we may take \(\delta\) so small that
\(\phi-\delta\ge U\) on \(\overline B_{2r}(x)\setminus B_{\eta/2}(x)\)
and \(\phi-\delta\ge P_0\) on \(B_\eta(x)\).
Then \(V\) is lower semicontinuous and \(P_0\le V\le U\).
For \(y_i\to x\) with \(U(y_i)\to U^*(x)=\phi(x)\), we have
\(V(y_i)=\phi(y_i)-\delta<U(y_i)\) for all large \(i\).
For \(y\in\{V<U\}\), \(V(y)=\phi(y)-\delta\) and
\(V\le\phi-\delta\) in \(B_r(y)\). Any lower test for \(V\) at \(y\)
has horizontal gradient \(\gh\phi(y)\). Replacing \(\phi-\delta\)
locally by this test and \(U\) on the exterior by \(V\) can only
increase the integral. For \(y\in\{V=U\}\), each lower test for \(V\)
also touches \(U\) from below, and \(V\le U\) on the exterior.
Thus \(V\) satisfies the inequality in~\eqref{eq:disc} on \(\Omega\).
To restore logarithmic homogeneity, set
\[
 \widehat V(z)=\liminf_{\zeta\to z}\inf_{R>0}
       \{V(\delta_R\zeta)+\log R\}.
\]
By the scaling of~\eqref{eq:aux} and Lemma~\ref{lem:stability},
\(\widehat V\) belongs to the class in~\eqref{eq:disc}. Taking \(R=1\)
gives \(\widehat V\le V\). Minimality of \(U\) now yields
\[
 U(y_i)\le\widehat V(y_i)\le V(y_i)<U(y_i)
 \qquad\text{for all large }i,
\]
a contradiction. This proves~\eqref{eq:perron}.

\medskip\noindent\textit{A bound independent of \(b,\epsilon\).}
At a minimum on \(\Sigma\) use \(P_0+l\) as a lower test.
In the proof of~\eqref{eq:moment} the upper bound on the loss in
the exterior integral is now \(D_b(e)+\epsilon l\), where \(e\)
is the minimum point. This is uniformly bounded since
\(\epsilon l\le\lambda\le\Lambda_H+1\). Hence
\[
 \int_\Sigma (U-l)^{d_0}\dd\omega\le C
\]
with \(C\) independent of \(b,\epsilon,\lambda\) in the indicated
ranges. If \(k>0\), let \(e\in\Sigma\) maximize \(U^*\), and use
\(P_0+k\) as upper test in~\eqref{eq:perron}.
For all sufficiently small \(0<r<1/2\) it gives
\begin{equation}\label{eq:maxmass}
 D_b(e)+\kr\int_{d(e,y)\ge r}
 \frac{G_b(k-U(y))-G_b(-P_0(y))}
      {d(e,y)^{Q+\sigma}}\dd y+\epsilon k
 \le\lambda .
\end{equation}
The integral is nonnegative since \(U\le P_0+k\).
Suppose \(k-l>2\) and use \(A_\delta(e)\) from the proof of
Lemma~\ref{lem:cap}. If at least half of this annulus satisfies
\(U-P_0\le k-2\), the same comparison as in that lemma gives
\[
 c\delta^{-\sigma}\le\lambda\le\Lambda_H+1
\]
by~\eqref{eq:maxmass} for all sufficiently small \(r<\delta\),
with \(c>0\) independent of \(b,\epsilon,\lambda\).
Fix \(0<\delta<1/8\) so small that \(c\delta^{-\sigma}>\Lambda_H+1\).
The moment bound above and polar integration then give
\[
 \tfrac12 c_Q\delta^Q
 \le\big|A_\delta(e)\cap\{U-P_0>k-2\}\big|
 \le\frac{C}{(k-l-2)^{d_0}} .
\]
Thus in all cases, including \(k-l\le2\),
\[
 k-l\le2+C\delta^{-Q/d_0}=:C_1,
\]
uniformly in \(b,\epsilon,\lambda\).

\medskip\noindent\textit{Removing the obstacle and taking the limit.}
For fixed \(b,\lambda\), \(l\to+\infty\) as \(\epsilon\downarrow0\).
Otherwise \(l\) is bounded along a sequence \(\epsilon\downarrow0\).
Since \(0\le U-P_0\le k\le l+C_1\), \(\epsilon(U-P_0)\to0\) uniformly.
By Lemma~\ref{lem:stability}, the lower relaxed limit \(W\) is a
logarithmically homogeneous supersolution of
\(\mathcal A_b W\ge\lambda|\gh W|^\sigma\) with bounded angular part.
Subtracting \(\min_\Sigma W\) and minimizing over the compact symmetry
group yield
\(\lambda\le\mathfrak c(b)\le\Lambda_H\), a contradiction.
We may therefore choose \(\epsilon\) with \(l>0\).
Homogeneity now gives \(U^*>P_0\) everywhere, so that
\eqref{eq:perron} holds throughout \(\Omega\). Since the zero-order term
is nonnegative, \(Z_b=U^*-l\) satisfies
\[
 0\le Z_b-P_0\le C_1,\qquad
 \mathcal A_b Z_b\le\lambda|\gh Z_b|^\sigma .
\]
Let \(b_j\in(0,\gamma)\) decrease to zero and put
\(\lambda_j=\Lambda_H+1/j\). For each fixed pair \((b_j,\lambda_j)\),
choose \(\epsilon_j>0\) so that the corresponding function \(U_j\)
satisfies \(\min_\Sigma U_j>0\). The upper relaxed limit
\(Z(x)=\limsup_{j\to\infty,\,y\to x}Z_{b_j}(y)\)
retains homogeneity and the bound \(0\le Z-P_0\le C_1\).
Since \(b_j\le b_1<Q/d_0\), upper stability in
Lemma~\ref{lem:stability} gives~\eqref{eq:logsub}.
\end{prf}

\Needspace*{5\baselineskip}
\medskip\noindent\textit{Strict exterior comparison.}
We modify the subsolution of Proposition~\ref{prop:logsub} on
\(\overline B_1\) to obtain a strict inequality outside a large ball.
\begin{prop}\label{prop:strict}
If \(v\ge0\) is a finite lower semicontinuous supersolution in
\(\tail\) of \(\Lsm v\ge\Lambda_H|\gh v|^\sigma\) on \(\HH\),
then \(v\) is constant.
\end{prop}
\begin{prf}
Suppose otherwise. Subtract its infimum, using the invariance under
addition of constants, and apply Lemma~\ref{lem:min}. We then have
\(v>0\), \(\inf v=0\).

Let \(C_1\) be the common oscillation bound in the proof of
Proposition~\ref{prop:logsub}. Replace \(Z\) on \(\overline B_1\)
by \(K=C_1+2\), and denote the resulting upper semicontinuous
function by \(\widetilde Z\). Polar integration gives
\[
 \av{P_0}{B_1}=Q\int_0^1(-\log r)r^{Q-1}\dd r=\frac1Q,\qquad
 \av{Z}{B_1}\le C_1+\frac1Q<K .
\]
Although \(Z\) is unbounded near zero, this strict inequality of
averages determines the sign of the change in the far field.

Put \(R=\rho(x)\) and \(L=-Z(x)\in[\log R-C_1,\log R]\).
For a test ball disjoint from \(\overline B_1\) and \(R\) large,
the change in the tested integral is
\[
 \mathcal R_K(x)=\kr\int_{B_1}
 \frac{(L+Z(y))^{d_0}-(L+K)^{d_0}}{d(x,y)^{Q+\sigma}}\dd y .
\]
For \(A\ge0,\ L\ge1\) the mean value theorem gives
\[
 \left|\frac{(L+A)^{d_0}-L^{d_0}}{d_0 L^{d_0-1}}-A\right|
 =\left|\int_0^A\big((1+t/L)^{d_0-1}-1\big)\dd t\right|
 \le \frac{C}{L} A^2(1+A)^{(d_0-2)_+}.
\]
All positive powers of \(Z\) are integrable on \(B_1\).
Since \(|d(x,y)-R|\le1\) there, we obtain, uniformly in direction,
\[
 \begin{aligned}
 \frac{R^{Q+\sigma}\mathcal R_K(x)}{\kr d_0 L^{d_0-1}}
 &=\int_{B_1}(Z(y)-K)\dd y+O(L^{-1}+R^{-1})\\
 &\le -|B_1|(2-1/Q)+o(1).
 \end{aligned}
\]
Thus for some \(R_{\rm ext}>2\), every upper test outside \(\overline B_{R_{\rm ext}}\)
and of sufficiently small radius satisfies
\[
 \op_r[\phi,\widetilde Z](x)
 \le\Lambda_H|\gh\phi(x)|^\sigma+\mathcal R_K(x),
 \qquad\mathcal R_K(x)<0 .
\]
Here \(r\) is the test radius, chosen so that the test ball misses
\(\overline B_1\).

Choose \(c>0\) with \(2c<\min_{\overline B_{R_{\rm ext}+2}}v\).
For \(T\) sufficiently large set \(S=c(1+\widetilde Z/T)\).
Then \(S\le2c\) everywhere and \(S\to-\infty\) at infinity.
Since \(\sigma=d_0\), the strict inequality for \(S\) has error
\((c/T)^{d_0}\mathcal R_K(x)<0\).
We claim \(S\le v\). In fact if \(S(x_0)-v(x_0)>0\), maximize
\[
 S(x)-v(y)-P(x,y),\qquad
 P(x,y)=\eta^{-1}\rho(xy^{-1})^4
\]
over \(\HH\times\HH\). A positive maximum is attained by
semicontinuity and coercivity. Indeed \(x\) stays in a compact set since
\(v\ge0\), and the penalty then confines \(y\) uniformly for
\(0<\eta\le1\). At a maximizing pair,
\(\rho(xy^{-1})^4\le 2c\eta\). On this compact set continuity of the
group operations implies \(d(x,y)\to0\) as \(\eta\downarrow0\).
Fix \(\eta\) so small that \(d(x,y)<1\). Then
\(x\notin\overline B_{R_{\rm ext}}\), since otherwise \(v(y)>2c\).
At this fixed pair consider
\[
 \phi_1(z)=S(x)+P(z,y)-P(x,y),\qquad
 \phi_2(z)=v(y)-P(x,z)+P(x,y).
\]
They touch \(S\) from above and \(v\) from below. Differentiating
\(P(xh,yh)=P(x,y)\) along \(h=(te,0)\), \(e\in\RR^{2n}\), and
\(h=(0,2t)\) at \(t=0\) gives
\[
 \gh\phi_1(x)=\gh\phi_2(y)=:\xi,\qquad
 \mathsf T\phi_1(x)=\mathsf T\phi_2(y).
\]
The upper contact is two-sided along the dilation ray. By logarithmic
homogeneity of \(Z\) near \(x\) along this ray,
\[
 \left.\frac{\mathrm d}{\mathrm d t}\phi_1(\delta_{e^t}x)\right|_{t=0}
 =\left.\frac{\mathrm d}{\mathrm d t}S(\delta_{e^t}x)\right|_{t=0}
 =-\frac cT\ne0 .
\]
Thus \(D\phi_1(x)\ne0\), and the derivative identities give
\(D\phi_2(y)\ne0\) since the horizontal fields and \(\mathsf T\)
span the tangent space. Lemma~\ref{lem:stability} allows the lower
test even if \(\xi=0\).

For every \(h\), maximality with the same right displacement gives
\[
 S(x)-S(xh)\ge v(y)-v(yh).
\]
The difference of the exterior integrals for \(S\) and \(v\)
is therefore nonnegative. For fixed \(\eta\) the local integrals
tend to zero by~\eqref{eq:alljets}. Subtracting the two viscosity
inequalities and sending the test radius to zero gives
\[
 0\le\liminf_{r\downarrow0}
 \big(\op_r[\phi_1,S](x)-\op_r[\phi_2,v](y)\big)
 \le(c/T)^{d_0}\mathcal R_K(x)<0 .
\]
Here \(T\) and \(\eta\) remain fixed as \(r\downarrow0\), so the
local bounds may depend on \(\eta\) and strict negativity is needed
only at the selected point. Thus \(S\le v\) for every sufficiently
large \(T\), with the same \(c>0\). Letting \(T\to\infty\) at each
fixed point gives \(v\ge c\), contrary to \(\inf v=0\).
\end{prf}

\subsection{Supersolutions with a prescribed infimum}\label{sec:classify}
\begin{prf}[Proof of Theorem~\ref{th:infima}]
Proposition~\ref{prop:decay} settles \(Q\le\sigma\) and
Proposition~\ref{prop:below} covers \(Q>\sigma\), \(0<q<\sigma\).
Let \(Q>\sigma\), \(q\ge\sigma\) and \(a=\inf_{\HH}u\).

\medskip\noindent\textit{Necessary conditions.}
Suppose \(q=\sigma\). When \(a>0\), the truncation in
Lemma~\ref{lem:cut} gives for each \(L>0\)
\begin{equation}\label{eq:musmall}
 \Lsm w_L\ge \mu_L|\gh w_L|^\sigma,\qquad
 \mu_L=\begin{cases}
 M(a+L)^p,&p<0,\\
 Ma^p,&p\ge0 .
 \end{cases}
\end{equation}
The function \(w_L\) is positive and has infimum zero.
If \(\sigma<d_0\), apply Proposition~\ref{prop:extract} with exponent
zero, strictly below \(d_0-\sigma\). This excludes all \(a>0\).
For \(a=0\), that proposition leaves only \(p>d_0-\sigma\) and
\(p=d_0-\sigma,\ M\le M_H\).

Suppose \(q=\sigma=d_0\) and \(a>0\). By Proposition~\ref{prop:strict}
and~\eqref{eq:musmall}, the necessary condition is
\[
 \mu_L<\Lambda_H\quad\text{for all }L>0
 \quad\Longleftrightarrow\quad
 \begin{cases}
  Ma^p\le\Lambda_H,&p<0,\\
  Ma^p<\Lambda_H,&p\ge0 .
 \end{cases}
\]
Indeed, for \(p<0\) we have \(\mu_L<Ma^p\) and
\(\mu_L\uparrow Ma^p\) as \(L\downarrow0\).
If \(a=0\) and \(p<0\), the same argument gives
\(M\,L^p<\Lambda_H\) for every \(L>0\), which is impossible.
If \(a=0\) and \(p=0\), Proposition~\ref{prop:strict} directly implies
\(M<\Lambda_H\).

\medskip\noindent\textit{Construction at zero infimum.}
First let \(q>\sigma\), and fix \(p\in\RR\). Take \(0<b<\gamma\)
small enough that
\[
 b(p+q-d_0)+q-\sigma>0 .
\]
With \(A=1\) in~\eqref{eq:trunccondition}, the second inequality
holds for sufficiently large \(R\). This gives every \(M>0\).

Next suppose \(q=\sigma\) and \(p>d_0-\sigma\). Take \(R=1\)
and any fixed \(0<b<\gamma\). The conditions in
Lemma~\ref{lem:truncpower} reduce to
\[
 b(p+\sigma-d_0)>0,\qquad
 M\le C_{\min}(b)b^{-\sigma} A^{-(p+\sigma-d_0)} .
\]
The coefficient bound holds for all sufficiently small \(A>0\).
At \(p=d_0-\sigma\) the bound in~\eqref{eq:trunccondition} is independent of \(A\).
For \(\sigma<d_0\), take the maximizing
\(b\) in Proposition~\ref{prop:angular} and apply
Lemma~\ref{lem:fromprofile} for \(M\le M_H\).
When \(\sigma=d_0\), the same lemma applies at a small \(b>0\)
as long as \(M<\Lambda_H\). When \(\sigma>d_0\),
\[
 \frac{C_{\min}(b)}{b^\sigma}=b^{d_0-\sigma}
                    \frac{C_{\min}(b)}{b^{d_0}}\longrightarrow+\infty
\]
by Lemma~\ref{lem:truncpower}. Thus every \(M>0\) is possible.
The case \(\sigma>d_0,\ p<d_0-\sigma\) will be handled below.

\medskip\noindent\textit{Shifts and an envelope of supersolutions.}
Let \(a>0\) and \(L>0\), and put
\[
 \mu=M\max_{a\le t\le a+L}t^p .
\]
If \(0<V\le L\), \(\inf V=0\) and \(\Lsm V\ge\mu|\gh V|^q\),
then \(a+V\) has the required coefficient and infimum. Indeed
\(\mu\ge M(a+V)^p\), and a constant shift preserves every tested
increment and the horizontal gradient.
For \(q>\sigma\), apply Lemma~\ref{lem:truncpower} to this auxiliary inequality
with \(A=L\), choosing \(b\) small and then \(R\) large.
If \(q=\sigma>d_0\), the same profile with \(R=1\) satisfies
\eqref{eq:trunccondition} for the coefficient \(\mu\) and exponent zero
since \(L^{d_0-\sigma}C_{\min}(b)b^{-\sigma}\to\infty\) as \(b\downarrow0\).
For \(q=\sigma=d_0\) and \(Ma^p<\Lambda_H\), first choose \(L\)
small enough that \(\mu<\Lambda_H\). Take the profile from
Lemma~\ref{lem:fromprofile} for the auxiliary inequality with coefficient \(\mu\).
Multiplication by \(L\) preserves \(\mu\) since \(\sigma=d_0\).

Two cases with \(p<0\) remain.
\[
 \begin{array}{ll}
 a=0,\quad q=\sigma>d_0, & p<d_0-\sigma,\\
 a>0,\quad q=\sigma=d_0, & p<0,\quad Ma^p=\Lambda_H .
 \end{array}
\]
We adapt the lower envelope construction of~\cite[Section~6]{LS}.
Fix \(L>0\) and put
\[
 h_j=2^{-j}L,\quad A_j=L-h_j,\quad
 \mu_j=M(a+h_j)^p,\qquad j=1,2,\ldots .
\]
We construct continuous \(0<V_j\le A_j\) with
\[
 V_j=A_j\ \text{on }B_j,\qquad
 \lim_{\rho\to\infty}V_j=0,\qquad
 \Lsm V_j\ge\mu_j|\gh V_j|^\sigma .
\]
In the first case apply Lemma~\ref{lem:truncpower} to the auxiliary inequality
for \(V_j\) with \(R=j,\ A=A_j\). A sufficiently small \(b_j>0\) gives
\(A_j^{d_0-\sigma}C_{\min}(b_j)b_j^{-\sigma}\ge\mu_j\).
In the second case \(\mu_j<\Lambda_H\) for every \(j\). Choose
\(b_j\) with \(\mathfrak c(b_j)>\mu_j\) and use
Lemma~\ref{lem:fromprofile}. Multiply by \(A_j\) and dilate to
make the plateau contain \(B_j\). Both operations preserve the coefficient
because \(q=\sigma=d_0\). In either construction we choose \(b_j\)
separately for each \(j\), with no positive lower bound required.

Define
\[
 u_j=a+h_j+V_j,\qquad u(x)=\inf_{j\ge1}u_j(x).
\]
Since \(M u_j^p\le M(a+h_j)^p=\mu_j\), each \(u_j\) is a
supersolution of~\eqref{eq:main}. For every positive integer \(N\),
\(u_j=a+L\) on \(B_N\) for \(j\ge N\), so
\(u=\min_{1\le j\le N}u_j\) there. Lemmas~\ref{lem:truncpower}
and~\ref{lem:fromprofile} thus give local Lipschitz continuity of \(u\).
Moreover, \(a<u\le a+L\) and \(u(0)=a+L\).
At a lower contact choose an active branch \(u_j\).
The test touches \(u_j\) at the same height, and \(u\le u_j\) on
the whole group gives the required inequality for the exterior term.
Since \(u\le u_j\) and \(u_j(x)\to a+h_j\) as \(\rho(x)\to\infty\)
for each fixed \(j\),
\[
 a\le\liminf_{\rho(x)\to\infty}u(x)
 \le\limsup_{\rho(x)\to\infty}u(x)
 \le\inf_{j\ge1}(a+h_j)=a .
\]
The stated symmetries and monotonicity along dilation rays pass
to the infimum.

For \(a>0\), \(q=\sigma=d_0\) and \(p<0\), the endpoint
\(Ma^p=\Lambda_H\) is attained with
\(\mu_j<\Lambda_H\) and \(\mu_j\uparrow\Lambda_H\).
For \(p=0\), Proposition~\ref{prop:strict} excludes \(M=\Lambda_H\).
\end{prf}

\subsection{Radial supersolutions}\label{sec:radclass}
\begin{prf}[Proof of Theorem~\ref{th:radial}]
Propositions~\ref{prop:angular} and~\ref{prop:gain}, together with
the endpoint limits of \(R_b\), give attainment and the two strict
inequalities. It remains to sharpen the necessary coefficient bounds
in the radial class and to construct the corresponding examples.

Let \(q=\sigma<d_0,\ p=d_0-\sigma\) and \(a=0\). Apply the proof of
Proposition~\ref{prop:extract}. For radial \(v\), each \(W_j\) there
depends only on \(\rho\), and so does its lower relaxed limit.
Indeed, a realizing sequence \(y_j\) at \(x\ne0\) may be replaced by
\(\delta_{\rho(y_j)}\omega\) for any \(\omega\in\Sigma\), with no
change of values. Applying this argument in both directions proves
equality on each sphere. The function \(\widehat W\) in that proof is
therefore radial and logarithmically homogeneous, and its angular
minimum is zero. Thus \(\widehat W=P_0\). Testing at every
nonpolar \(\omega=(z,t)\in\Sigma\) yields
\[
 M b^{\sigma-d_0}|z|^\sigma\le D_b(\omega),\qquad
 M\le b^{d_0-\sigma} R_b\le M_{\rm rad}.
\]

For \(q=\sigma=d_0\) first take exponent \(p=0\).
Suppose \(M\ge R_0\). Since \(D_0\) is continuous and strictly
positive on \(\Sigma\), the quotient in~\eqref{eq:radquot} tends to
infinity at the poles. It attains its minimum at some
\(\omega=(z,t)\) with \(|z|>0\).
Subtract the infimum from a hypothetical nonconstant radial
supersolution to obtain \(v>0\), \(\inf v=0\).
Replace \(P_0\) on \(\overline B_1\) by a sufficiently large constant
\(K\) as in Proposition~\ref{prop:strict}, obtaining \(B\).
The estimate for \(\mathcal R_K(x)\) with \(Z=P_0\) gives, for every
sufficiently large \(r\),
\[
 \Lsm B(\delta_r\omega)
   <r^{-\sigma} C_0(\omega)
   =R_0\big|\gh P_0(\delta_r\omega)\big|^\sigma .
\]
Fix a radius beyond which this holds. Choose \(c>0\) so that
\(2c\) is less than the minimum of \(v\) on the closed inner ball.
For all sufficiently large \(T\), \(c(1+B/T)\le2c\) there.
If \(v-c(1+B/T)\) takes a negative value, it attains a negative
minimum outside the ball by lower semicontinuity and decay of \(B\)
to \(-\infty\). The difference is radial, so the same minimum occurs
at \(\delta_r\omega\), without any monotonicity assumption on \(v\).
Adding this minimum to the barrier gives a noncharacteristic lower
test. Comparison with its global values yields
\[
 M(c/T)^{d_0}|\gh P_0(\delta_r\omega)|^\sigma
   \le(c/T)^{d_0}\Lsm B(\delta_r\omega)
   <R_0(c/T)^{d_0}|\gh P_0(\delta_r\omega)|^\sigma ,
\]
a contradiction. Thus \(v\ge c(1+B/T)\) for every sufficiently large
\(T\). Letting \(T\to\infty\) gives \(v\ge c>0\).
The reduction~\eqref{eq:musmall} preserves radiality, hence gives
the same necessary conditions for a positive infimum with
\(\Lambda_{\rm rad}\) in place of \(\Lambda_H\).

For \(q=\sigma\le d_0\), \(p=d_0-\sigma\) and \(0<b<\gamma\), retaining
the factor \(|\gh\rho(\delta_r\omega)|=|z|\) in the proof of
Lemma~\ref{lem:truncpower} shows that
\(\max\{1,\rho\}^{-b}\) is a supersolution whenever
\[
 M\le\inf_{|z|>0,\,\omega\in\Sigma}
       \frac{C_b(\omega)}{b^\sigma |z|^\sigma}
   =b^{d_0-\sigma}R_b .
\]
For \(\sigma<d_0\) the maximum is attained in \((0,\gamma)\).
For \(\sigma=d_0\) use \(R_b\to R_0\). If \(a>0\), the shift
construction applies to these powers. If \(q=\sigma=d_0\), \(p<0\) and \(Ma^p=R_0\),
take \(R_{b_j}>\mu_j\) in the envelope construction. The remaining
constructions in Proposition~\ref{prop:below} and Section~\ref{sec:classify}
use truncated radial powers. Minima and shifts preserve radial monotonicity.
\end{prf}

\begin{prf}[Proof of Corollary~\ref{cor:group}]
Let \(0<q<\sigma\). By Theorem~\ref{th:infima}, all positive viscosity
supersolutions are constant if and only if
\[
 S_Q(p,q)\le Qd_0 \quad\text{and}\quad S_Q(0,q)\le Qd_0.
\]
Since \(Q>\sigma\), \(\max\{S_Q(p,q),S_Q(0,q)\}=S_Q(p_+,q)\).
For \(1\le q<\sigma\), the same equivalence holds for continuous weak
supersolutions by Theorem~\ref{th:weak}.

For the second assertion let \(q=\sigma=d_0\).
If \(M\inf f\ge\Lambda_H\), Proposition~\ref{prop:strict} applies
to every positive supersolution. Otherwise, by continuity choose \(a,L>0\)
with \(\mu=M\max_{[a,a+L]}f<\Lambda_H\). Lemma~\ref{lem:fromprofile}
gives a nonconstant continuous profile \(0<V\le 1\) satisfying
\(\Lsm V\ge\mu|\gh V|^q\). Then \(a+LV\in[a,a+L]\) is the required supersolution.
\end{prf}

\subsection{Examples for supersolutions}\label{sec:examples}
\Needspace*{6\baselineskip}
\medskip\noindent\textit{The role of the angular variable.}
For either interval in~\eqref{eq:intervals},
Theorems~\ref{th:infima} and~\ref{th:radial} give a bounded positive
supersolution depending on \((|z|,|t|)\) with limit zero at infinity.
Every positive supersolution depending only on \(\rho\) is constant,
even without radial monotonicity. At \(M=M_H\) the construction uses
a maximizing profile. At \(M=\Lambda_{\rm rad}\) it suffices to
choose a small \(b>0\) with \(\mathfrak c(b)>\Lambda_{\rm rad}\).

\medskip\noindent\textit{The two sides of the critical line.}
For \(Q>\sigma\), write~\eqref{eq:balance} as \(p=p_*(q)\), where
\[
 q_*=\frac{Qd_0}{Q-\sigma+d_0},\qquad
 p_*(q)=\frac{Qd_0-(Q-\sigma+d_0)q}{Q-\sigma}.
\]
Thus \(S_Q(p,q)-Qd_0=(Q-\sigma)(p-p_*(q))\) and
\(q_*-\sigma=(Q-\sigma)(d_0-\sigma)/(Q-\sigma+d_0)\).
If \(d_0<\sigma\), \(q_*<q<\sigma\) and \(p\le p_*(q)<0\), then
\(S_Q(p,q)\le Qd_0<S_Q(0,q)\). By Theorem~\ref{th:infima}, the set of
infima of nonconstant positive supersolutions is \((0,\infty)\).

If \(\sigma<d_0\), \(\sigma<q<q_*\) and \(p=p_*(q)/2>0\), then
\(S_Q(p,q)<Qd_0\) and
\(p+q<p_*(q)+q=d_0+d_0(\sigma-q)/(Q-\sigma)<d_0\).
For any \(M>0\), set
\[
 b=\tfrac12\min\left\{\gamma,\frac{q-\sigma}{d_0-p-q}\right\},
 \qquad R=\left(\frac{Mb^q}{C_{\min}(b)}\right)^{1/(q-\sigma)} .
\]
Then \(b(p+q-d_0)+q-\sigma\ge(q-\sigma)/2>0\), and equality holds
in the coefficient bound in~\eqref{eq:trunccondition} for \(A=1\).
Thus \(u(x)=\max\{1,\rho(x)/R\}^{-b}\) is a nonconstant positive
supersolution with infimum zero.

For \(0<q<\sigma\), the condition \(S_Q(p,q)>Qd_0\) characterizes
existence at zero infimum. The preceding construction shows that
this condition ceases to be necessary when \(q>\sigma\).

\Needspace*{11\baselineskip}
\medskip\noindent\textit{The conformal case \(m=2,\ s=1/2\).}
Take \(m=2,\ s=1/2,\ q=1\) and \(\kr=\kappa_{n,1/2}\)
from Proposition~\ref{prop:kernel}, so that
\(\mathcal L_{1/2,2}=\mathcal P_{1/2}\) on smooth compactly supported
functions. Let \(I_p(M)\) be the set of infima of nonconstant positive
supersolutions of~\eqref{eq:main} for these parameters.
At \(M=\Lambda_H\), Theorem~\ref{th:infima} gives
\[
 I_p(\Lambda_H)=
 \begin{cases}
 [1,\infty),&p<0,\\
 \varnothing,&p=0,\\
 [0,1),&p>0 .
 \end{cases}
\]
Indeed, for \(a>0\) the condition reduces to \(a^p\le1\) if
\(p<0\) and \(a^p<1\) if \(p\ge0\). The same theorem gives
\(0\in I_p(\Lambda_H)\) if and only if \(p>0\).

\linespread{1.15}\selectfont
\Needspace*{10\baselineskip}
\section{Continuous weak supersolutions}\label{sec:weak}
\subsection{From weak supersolutions to viscosity supersolutions}\label{sec:weaktests}
We first prove a comparison estimate for continuous representatives
with merely locally integrable data.
For \(w\in W^{s,m}_{\mathrm{loc}}(\HH)\) we require \(w\in L^m_{\mathrm{loc}}(\HH)\)
and, on each bounded ball \(B\),
\[
 [w]_{s,m;B}^m:=\iint_{B\times B}\frac{|w(\xi)-w(\eta)|^m}{d(\xi,\eta)^{Q+sm}}
 \dd\xi\dd\eta<\infty .
\]
For \(B=\HH\) we write \([w]_{s,m}\) for the corresponding seminorm.
An unmarked double integral is taken over \(\HH\times\HH\).
\begin{lemma}\label{lem:pair}
Let \(D\) be a bounded ball and \(K\Subset D\). Suppose that
\(v\in\tail\) is bounded on \(D\) and \([v]_{s,m;D}<\infty\). For
\(\vartheta\in W^{s,m}(\HH)\) supported in \(K\), the pairing
\(\form(v,\vartheta)\) is absolutely convergent and
\[
 |\form(v,\vartheta)|
 \le \tfrac{\kr}2[v]_{s,m;D}^{m-1}[\vartheta]_{s,m;D}
      + C_{K,D,v}\|\vartheta\|_{L^1(K)} .
\]
Each such \(\vartheta\) is a limit in \(W^{s,m}(\HH)\) of functions
in \(C_c^\infty(D)\) supported in a common compact subset of \(D\).
If \(\vartheta\) is continuous and nonnegative, the approximants can
be taken nonnegative and the convergence is also uniform.
\end{lemma}
\begin{prf}
For \(D\times D\), H\"older's inequality with exponents
\(m/(m-1)\) and \(m\) gives
\[
 \iint_{D\times D}
 \frac{|v(x)-v(y)|^{m-1}|\vartheta(x)-\vartheta(y)|}{d(x,y)^{Q+sm}}
 \dd x\dd y\le [v]_{s,m;D}^{m-1}[\vartheta]_{s,m;D}.
\]
For the mixed pairs take \(r_0=\operatorname{dist}(K,D^c)>0\).
Since \(\vartheta=0\) off \(K\), Lemma~\ref{lem:tail} gives
\[
 \begin{aligned}
 &\int_D\int_{D^c}
 \frac{|v(x)-v(y)|^{m-1}|\vartheta(x)|}{d(x,y)^{Q+sm}}\dd y\dd x\\
 &\quad\le C\int_K|\vartheta(x)|
 \int_{\rho(h)\ge r_0}
 \frac{|v(x)|^{m-1}+|v(xh)|^{m-1}}{\rho(h)^{Q+sm}}\dd h\dd x
 \le C_{K,D,v}\|\vartheta\|_{L^1(K)} .
 \end{aligned}
\]
The integral on \(D^c\times D\) has the same bound, while the one on
\(D^c\times D^c\) is zero.

Take \(\chi_0\in C_c^\infty(B_1)\) with \(\chi_0\ge0\) and
\(\int\chi_0=1\). Define
\[
 \chi_j(h)=j^Q\chi_0(\delta_j h),\qquad
 \vartheta_j(\xi)=\int_{\HH}\chi_j(h)\vartheta(h^{-1}\xi)\dd h .
\]
Changing variables \(y=h^{-1}\xi\) writes this integral as
\(\int_{\HH}\chi_j(\xi y^{-1})\vartheta(y)\dd y\), so
\(\vartheta_j\) is smooth. Its support lies in
\(\overline B_{1/j}K\), contained in some \(K'\Subset D\) for all
large \(j\) by compactness and continuity of multiplication.

For a function \(f\) set
\[
 R_f(\xi,\eta)=\frac{f(\xi)-f(\eta)}{d(\xi,\eta)^{(Q+sm)/m}}.
\]
By left invariance \(R_{\vartheta(h^{-1}\cdot)}(\xi,\eta)
=R_\vartheta(h^{-1}\xi,h^{-1}\eta)\). Hence Minkowski's inequality gives
\[
 \begin{aligned}
 \|\vartheta_j-\vartheta\|_m
 &\le\sup_{\rho(h)<1/j}\|\vartheta(h^{-1}\cdot)-\vartheta\|_m,\\
 [\vartheta_j-\vartheta]_{s,m}
 &\le\sup_{\rho(h)<1/j}
 \|R_\vartheta(h^{-1}\cdot,h^{-1}\cdot)-R_\vartheta\|_{L^m(\HH\times\HH)}.
 \end{aligned}
\]
Both right sides go to zero. Indeed, for a continuous compactly
supported function the translated functions converge uniformly on a
common compact support. Density in \(L^m\) and invariance of the norm
under translation extend this conclusion in \(L^m\) to the two
functions above. The kernel is nonnegative and the same uniform
translation estimate gives the last assertion.
\end{prf}
\begin{lemma}\label{lem:weakcontact}
Let \(u\in C(\HH)\cap W^{s,m}_{\rm loc}(\HH)\cap\tail\) and
\(g\in L^1_{\rm loc}(\HH)\). Suppose
\(\form(u,\xi)\ge\int g\xi\) for each nonnegative smooth test of
compact support. Let \(\phi\) touch \(u\) strictly from below at \(x_0\)
on \(\overline D\), where \(D=B_r(x_0)\) and \(|\gh\phi|>0\) on
\(\overline D\). For small \(\delta>0\) set
\[
 \chi_\delta=\ind_D(\phi+\delta-u)_+,\qquad
 Z_\delta=\int_D\chi_\delta\dd x,\qquad
 \dd\nu_\delta=Z_\delta^{-1}\chi_\delta\dd x .
\]
Then \(Z_\delta>0\), the supports shrink to \(x_0\), and
\begin{equation}\label{eq:weaklim}
 \limsup_{\delta\downarrow0}\int_D g\dd\nu_\delta
 \le \op_r[\phi,u](x_0).
\end{equation}
\end{lemma}
\begin{prf}
Continuity gives \(\chi_\delta>0\) near \(x_0\), hence \(Z_\delta>0\).
For \(0<\eta<r\), strict contact gives
\[
 m_\eta:=\min_{\overline D\setminus B_\eta(x_0)}(u-\phi)>0,\qquad
 0<\delta<m_\eta\ \Longrightarrow\
 \operatorname{supp}\chi_\delta\subset B_\eta(x_0).
\]
Thus \(\nu_\delta\rightharpoonup\delta_{x_0}\) as \(\delta\downarrow0\),
and the supports lie in a fixed \(K\Subset D\) for all small \(\delta\).
Since the positive part is Lipschitz and \(\operatorname{dist}(K,D^c)>0\),
we have \(\chi_\delta\in W^{s,m}(\HH)\).
Lemma~\ref{lem:pair} allows its use as a test, since the approximants
are nonnegative and converge uniformly on a common compact set.

Put \(w_\delta=\phi+\delta\) in \(D\) and \(w_\delta=u\) on \(D^c\).
Then \(\chi_\delta=(w_\delta-u)_+\) on the whole group.
For every pair \(x,y\), monotonicity of the positive part and of
\(\jm\) gives
\[
 \big(\jm(w_\delta(x)-w_\delta(y))-\jm(u(x)-u(y))\big)(\chi_\delta(x)-\chi_\delta(y))\ge0 .
\]
The two energy pairings are finite by Lemma~\ref{lem:pair}, which
requires no energy bound across \(\partial D\) for \(w_\delta\).
Consequently
\begin{equation}\label{eq:compareweak}
 \int_D g\chi_\delta\dd x
 \le\form(u,\chi_\delta)\le\form(w_\delta,\chi_\delta)
 =\int_D\chi_\delta\,\Lsm w_\delta\dd x .
\end{equation}
For the last equality, truncate symmetrically at \(d(x,y)>\varepsilon\),
interchange \(x,y\) and then use absolute convergence on the energy
side and Lemma~\ref{lem:uniform} on \(K\).

We claim that \(\Lsm w_\delta(x)\to\Lsm w_0(x_0)\) jointly as
\((\delta,x)\to(0,x_0)\) with \(x\in K\).
Lemma~\ref{lem:uniform} gives continuity of \(\Lsm w_0\) there.
The increments inside \(D\) are independent of \(\delta\).
The change on \(D^c\) tends to zero by dominated
convergence in \(y\), with majorant
\(C(1+|u(y)|^{d_0})/(1+\rho(y)^{Q+\sigma})\).
Dividing~\eqref{eq:compareweak} by \(Z_\delta\) and using the shrinking
supports gives~\eqref{eq:weaklim}, since
\[
 \int_D g\dd\nu_\delta
 \le\sup_{x\in\operatorname{supp}\chi_\delta}\Lsm w_\delta(x)
 \xrightarrow{\delta\downarrow0}\Lsm w_0(x_0)=\op_r[\phi,u](x_0).
\]
\end{prf}

\begin{prf}[Necessity in Theorem~\ref{th:weak}]
Take \(g=M u^p|\gh u|^q\) in Lemma~\ref{lem:weakcontact}.
The horizontal fields are divergence free and \(\chi_\delta\)
vanishes near \(\partial D\). Hence
\[
 0=\int_D\gh\!\left(\frac{\chi_\delta^2}{2}\right)\dd x
  =\int_D\chi_\delta(\gh\phi-\gh u)\dd x .
\]
Dividing by \(Z_\delta\) yields
\begin{equation}\label{eq:weightedgradient}
 \int_D\gh u\dd\nu_\delta=\int_D\gh\phi\dd\nu_\delta .
\end{equation}
The chain rule above follows from the one-dimensional Sobolev
chain rule along almost every horizontal flow line and Fubini's
theorem, since \(t\mapsto(t_+)^2/2\) is \(C^1\) with bounded
derivative on the range in question.

On \(\overline D\), continuity and positivity bound \(u^p\)
away from zero, even for \(p<0\). Thus \(|\gh u|^q\in L^1(D)\).
For \(q\ge1\), Jensen's inequality for the probability measure
\(\nu_\delta\) and~\eqref{eq:weightedgradient} give
\[
 \int_D g\dd\nu_\delta
 \ge M\min_{\operatorname{supp}\chi_\delta}u^p
     \left|\int_D\gh\phi\dd\nu_\delta\right|^q .
\]
The right side converges by continuity and concentration at \(x_0\).
Hence
\[
 M u(x_0)^p|\gh\phi(x_0)|^q
 \le\liminf_{\delta\downarrow0}\int_D g\dd\nu_\delta
 \le\limsup_{\delta\downarrow0}\int_D g\dd\nu_\delta
 \le\op_r[\phi,u](x_0),
\]
where the last step uses~\eqref{eq:weaklim}.
An arbitrary noncharacteristic contact becomes strict on a
smaller ball upon replacing \(\phi\) by
\(\phi-\eta d(x_0,\cdot)^4\). Its horizontal differential at contact
is unchanged. First let \(\delta\downarrow0\) for fixed \(\eta\), then
let \(\eta\downarrow0\) by Lemma~\ref{lem:pv} and convergence on
annuli. Lemma~\ref{lem:test} restores the original radius.
Theorems~\ref{th:infima} and~\ref{th:radial} now give necessity.
This argument includes \(q=1\). When \(0<q<1\), equal masses at
\(0\) and a unit vector already violate the required Jensen inequality,
since \(2^{-q}>1/2\).
\end{prf}

\subsection{Construction of weak supersolutions}\label{sec:weakconstruction}
We verify the weak inequality for the radial and angular profiles of
Sections~\ref{sec:below} and~\ref{sec:angular} and for the supersolutions
constructed from them in Sections~\ref{sec:classify} and~\ref{sec:radclass}.
No convexity in the gradient variable is needed in this direction.

\begin{lemma}\label{lem:fatou}
Let \(v>0\) be bounded and locally Lipschitz in Euclidean coordinates.
Suppose that for each compact \(K\) there are \(C_K<\infty\) and
\(\varepsilon_K>0\) such that, for almost every \(x\in K\),
\begin{equation}\label{eq:weaktransfer}
 \begin{aligned}
 \cutop v(x)&\ge -C_K &&(0<\varepsilon<\varepsilon_K),\\
 \liminf_{\varepsilon\downarrow0}\cutop v(x)
     &\ge M v(x)^p|\gh v(x)|^q .
 \end{aligned}
\end{equation}
Then \(v\) satisfies~\eqref{eq:weak}.
\end{lemma}
\begin{prf}
On compact sets \(|x-y|_{\rm Euc}\le C_K d(x,y)\) for \(d(x,y)<1\),
by the group law. Thus \(v\) belongs to the local energy space since
\(\int_0^1 r^{m-\sigma-1}\dd r<\infty\). Its horizontal derivatives
are locally bounded, the tail is finite and the source is locally
integrable. For \(0\le\xi\in C_c^\infty\) with support in \(K\),
symmetrization gives
\[
 \int\xi\,\cutop v\dd x
 =\frac{\kr}{2}\iint_{d(x,y)>\varepsilon}
 \frac{\jm(v(x)-v(y))(\xi(x)-\xi(y))}{d(x,y)^{Q+\sigma}}\dd x\dd y
 \ \longrightarrow\ \form(v,\xi).
\]
Lemma~\ref{lem:pair} gives absolute convergence of the double integral.
The uniform lower bound in~\eqref{eq:weaktransfer} permits application
of Fatou's lemma to \(\xi(\cutop v+C_K)\). The pointwise lower limit
in~\eqref{eq:weaktransfer} then gives
\[
 \form(v,\xi)\ge\int \xi\,\liminf_{\varepsilon\downarrow0}\cutop v\dd x
 \ge M\int v^p|\gh v|^q\xi\dd x .\qedhere
\]
\end{prf}

\medskip\noindent\textit{Radial examples.}
Let \(V=A\min\{1,R^b P_b\}\) with the plateau value at zero.
On the plateau every truncated integral is nonnegative. Elsewhere
\(V\le AR^bP_b\) off zero with equality at the point considered.
After scaling, both the paired part and the unmatched annulus
in~\eqref{eq:pairedcut} are nonnegative, so~\eqref{eq:cutnonneg}
gives \(\cutop V\ge0\) at every cutoff.
For \(x=\delta_r\omega,\ r>R,\ \omega=(z,t)\in\Sigma\),
Lemma~\ref{lem:polar} yields
\[
 \liminf_{\varepsilon\downarrow0}\cutop V(x)
 \ge C_b(\omega)V(x)^{d_0}r^{-\sigma},
 \qquad |\gh V(x)|= b V(x)|z|/r .
\]
This proves~\eqref{eq:weaktransfer} under~\eqref{eq:trunccondition}.
For \(q=\sigma\le d_0,\ p=d_0-\sigma\) it also proves the sharper result
for \(M\le b^{d_0-\sigma}R_b\), by~\eqref{eq:radquot}.
At a pole the right side of the differential inequality vanishes.
The sphere separating the two formulas is null.

\medskip\noindent\textit{Angular examples.}
Suppose \(q=\sigma\le d_0\), \(p=d_0-\sigma\) and
\(0<M\le b^{d_0-\sigma}\mathfrak c(b)\). Let \(v=V_*\) be as in
Lemma~\ref{lem:fromprofile}. For \(x\in K\), fix a minimizing pair
\((r,y)\) in the second expression in~\eqref{eq:regularize}.
The function
\[
 F_x(x')=e^{K_0\rho((\delta_r x')y^{-1})^4}U(y)
\]
satisfies \(F_x\ge v\) and \(F_x(x)=v(x)\). All such pairs lie in
a common compact set. Consequently, on a bounded neighborhood \(D\)
of \(K\), \(\sup_{x\in K}\|F_x\|_{C^2(D)}<\infty\).

Write \(h=(w,t)\), \(\lambda=\rho(h)\), \(X=-\gh F_x(x)\cdot w\)
in real horizontal coordinates. For \(\lambda\) small, Taylor's
formula gives
\[
 v(x)-v(xh^{\pm1})\ge\pm X-C\lambda^2,\qquad |X|\le C\lambda .
\]
Since \(\jm\) is odd and increasing,
\begin{equation}\label{eq:pairlower}
 \begin{aligned}
 &\jm(v(x)-v(xh))+\jm(v(x)-v(xh^{-1}))\\
 &\qquad\ge\jm(X-C\lambda^2)-\jm(X+C\lambda^2)
 \ge-C'\lambda^{\beta_0},\qquad \beta_0=\min\{m,2d_0\}.
 \end{aligned}
\end{equation}
For \(m\ge2\) the mean value bound is \(C\lambda^{m-2}\lambda^2\).
For \(1<m<2\) use the \(d_0\)-H\"older estimate for \(\jm\).
In both cases \(\beta_0>\sigma\). Integrating~\eqref{eq:pairlower}
over \(\varepsilon<\rho(h)<\lambda_0\), using invariance under
\(h\mapsto h^{-1}\) and boundedness of \(v\) on the exterior, gives
\[
 \cutop v(x)\ge
 -C_K\left(1+\int_0^{\lambda_0}\lambda^{\beta_0-\sigma-1}\dd\lambda\right)
 \ge-C'_K
 \qquad(x\in K,\ 0<\varepsilon<\lambda_0).
\]

Next consider a point where \(v(x)<1\). Every smooth lower support
there has nonzero full differential. To see this, choose an active
pair \(r,c\) in the first expression in~\eqref{eq:regularize}.
At \(r=0\) the value is at least one by the plateau estimate
in Lemma~\ref{lem:fromprofile}. Thus \(r>0\), and
\(Y=c^{-1}\delta_r x\) satisfies \(U(Y)<1\). Along
\[
 x_\tau=\delta_{1/r}\big(c\,\delta_{e^\tau}Y\big),\qquad x_0=x ,
\]
the uncapped factor remains below one for small \(|\tau|\), by
homogeneity along this fixed ray. Consequently
\[
 v(x_\tau)\le e^{K_0\rho(c)^4}U(\delta_{e^\tau}Y)
            =v(x)e^{-b\tau}.
\]
A smooth lower support \(\phi\) has equality with the last expression
at zero and lies below it on both sides. Its derivative along the
curve is \(-bv(x)\ne0\). Lemma~\ref{lem:stability}, part 1, therefore
allows this test even when \(\gh\phi(x)=0\).

Local semiconcavity in Euclidean coordinates implies a second-order
Taylor expansion almost everywhere by Alexandrov's theorem
\cite[Section~6.4]{EG}. Indeed, on each bounded convex neighborhood
a suitable quadratic polynomial minus \(v\) is convex, and a countable
cover suffices. At such a point with \(v(x)<1\), let \(P_x\) be the
Taylor polynomial.
For fixed \(\eta>0\), \(\phi(x')=P_x(x')-\eta|x'-x|_{\rm Euc}^2\)
is a lower test on a sufficiently small ball. Its horizontal gradient
is \(\gh v(x)\). Use the patched inequality at radius \(\varepsilon\).
The inner integral is bounded in absolute value by
\(C_{x,\eta}\varepsilon^{\beta_0-\sigma}\) by~\eqref{eq:alljets}
with \(G_0=\jm\). It follows that
\[
 \cutop v(x)\ge M v(x)^p|\gh v(x)|^q
                 -C_{x,\eta}\varepsilon^{\beta_0-\sigma}.
\]
Letting \(\varepsilon\downarrow0\) for fixed \(x,\eta\) gives the
pointwise lower bound in~\eqref{eq:weaktransfer} at almost every
\(x\) with \(v(x)<1\). At differentiability points with \(v(x)=1\),
\(\gh v(x)=0\) and \(\cutop v(x)\ge0\) for every \(\varepsilon>0\).
The uniform lower bound on \(K\) follows from~\eqref{eq:pairlower}.

\medskip\noindent\textit{Shifts, dilations and minima.}
For \(l,R>0\), the change of variables \(k=\delta_R h\) gives
\[
 \cutop\big[lV(\delta_R\cdot)\big](x)
 =l^{d_0}R^\sigma\mathcal L_{s,m}^{R\varepsilon}V(\delta_R x).
\]
Thus both estimates in~\eqref{eq:weaktransfer} scale with the
coefficient transformation in Lemma~\ref{lem:scale} of Section~\ref{sec:visc}.
An additive shift leaves all increments unchanged. Thus the choice
\(\mu=M\max_{[a,a+L]}t^p\) for the unshifted inequality with exponent
zero suffices for \(a+V\) whenever \(0<V\le L\).

Finally consider the envelopes in Sections~\ref{sec:classify} and~\ref{sec:radclass}.
Each branch \(u_j=a+h_j+V_j\) satisfies~\eqref{eq:weaktransfer}
since \(p<0\) and \(M u_j^p\le M(a+h_j)^p=\mu_j\).
Given a compact set \(K\), fix a positive integer \(N\) with
\(K\subset B_N\) and set \(J_K=\{1,\ldots,N\}\).
Since \(u_j=a+L\) on \(B_N\) for \(j\ge N\), we have
\(u=\min_{j\in J_K}u_j\) on \(B_N\).
For almost every \(x\in K\), \(u\) and all \(u_j\), \(j\in J_K\),
are differentiable at \(x\), and each \(u_j\) satisfies
\eqref{eq:weaktransfer} there. For any \(j\in J_K\) with \(u(x)=u_j(x)\),
\[
 \gh u(x)=\gh u_j(x),\qquad
 \cutop u(x)\ge\cutop u_j(x).
\]
Indeed, \(u_j-u\) has a minimum at \(x\), and \(u\le u_j\) on
\(\HH\) gives the integral inequality for every \(\varepsilon>0\).
If \(C_{K,j},\varepsilon_{K,j}\) are the constants
in~\eqref{eq:weaktransfer} for \(u_j\), we may take
\[
 C_K=\max_{j\in J_K} C_{K,j},\qquad
 \varepsilon_K=\min_{j\in J_K}\varepsilon_{K,j}>0
\]
for \(u\). If \(a>0\), \(p<0\) and \(Ma^p=\Lambda_H\), then
\(\max_{j\in J_K}\mu_j<\Lambda_H\) for every compact \(K\).
The same argument applies with \(R_0\) in the radial class.

\subsection{Completion of the proofs of Theorem~\ref{th:weak} and Corollary~\ref{cor:classical}}\label{sec:remaining}
\begin{prf}[Completion of the proof of Theorem~\ref{th:weak}]
By Lemma~\ref{lem:fatou}, the examples in Section~\ref{sec:weakconstruction}
satisfy~\eqref{eq:weak} for every \(q>0\), proving part~\textup{(ii)}.
For \(q\ge1\), this proves sufficiency in part~\textup{(i)} with the
same coefficients and endpoints. Necessity follows from
Section~\ref{sec:weaktests}.
\end{prf}

\begin{prf}[Completion of the proof of Corollary~\ref{cor:classical}]
For a weak solution in \(\CH\), \(g=M u^p|\gh u|^q\) is continuous
for every \(q>0\) under the hypotheses of the corollary. Hence the
average in~\eqref{eq:weaklim} converges to \(g(x_0)\). The same
argument for \(-u,-g\) gives the upper inequality by oddness.
At either contact the horizontal derivatives of the test and \(u\)
agree, by restriction to the integral curves of the horizontal
fields. Indeed the one-dimensional integral identity for \(u\)
holds on almost every parallel flow line by weak differentiability,
then on every such line by continuity of \(u\) and its horizontal
derivatives. Removing strictness as above gives both viscosity tests.
The conclusion follows from Section~\ref{sec:power}.
\end{prf}

\Needspace{16\baselineskip}
\appendix
\section{The conformal fractional sub-Laplacian}\label{sec:operator}
The main results hold for every \(\kr>0\). Here we identify
the value for the conformal operator when \(m=2\). This fixes the
scale of the coefficients in the half-order example in
Section~\ref{sec:examples} and gives the critical equation in the
introduction when the gradient factor is omitted.

In the conventions of Section~\ref{sec:group}, the conformal
fractional sub-Laplacian of Frank, Gonz\'alez, Monticelli and
Tan~\cite[Theorem~1.1]{FGMT} is
\[
 \mathcal P_s=(2|\mathsf T|)^s
 \frac{\Gamma\!\left(\frac{1+s}{2}+\frac{-\Delta_b}{2|\mathsf T|}\right)}
      {\Gamma\!\left(\frac{1-s}{2}+\frac{-\Delta_b}{2|\mathsf T|}\right)},
 \qquad |\mathsf T|=(-\mathsf T^2)^{1/2}.
\]
We use the joint spectral calculus for \(-\Delta_b\) and \(|\mathsf T|\).
For background on the group Fourier transform see~\cite{Th}. In general
\(\mathcal P_s\ne(-\Delta_b)^s\).

Let \((\mu,\tau)\) be the joint spectral variables of
\((-\Delta_b,|\mathsf T|)\). For \(\tau>0\), set
\(x=\mu/(2\tau)+(1-s)/2\). Log-convexity gives
\(\Gamma(x+s)/\Gamma(x)\le x^s\). Applying the same bound at \(x+s\)
with exponent \(1-s\) gives the lower bound \(x/(x+s)^{1-s}\)
for this ratio. Thus the multiplier extends continuously to \(\mu^s\)
at \(\tau=0\) and tends to \(\mu\) as \(s\uparrow1\). It is bounded
by \((\mu+(1-s)\tau)^s\le1+\mu+\tau\), uniformly in \(0<s<1\).
For \(f\in C_c^\infty(\HH)\), the squared difference between the
multiplier and \(\mu\) is bounded by \(C(1+\mu^2+\tau^2)\), integrable
against the joint spectral measure of \(f\) since \(\Delta_b f\) and
\(\mathsf T f\) belong to \(L^2(\HH)\). Dominated convergence gives
\(\mathcal P_s f\to-\Delta_b f\) in \(L^2(\HH)\), as asserted in
Section~\ref{sec:intro}.

For the integral representation, write \(\nu=(n+1+s)/2\).

\begin{prop}\label{prop:kernel}
For \(f\in C_c^\infty(\HH)\), the continuous representative of \(\mathcal P_s f\)
is given by
\[
 \mathcal P_s f(\xi)=\kk\,\pv\!\int_{\HH}
 \frac{f(\xi)-f(\eta)}{d(\xi,\eta)^{Q+2s}}\dd\eta
 =\kk\,\pv\!\int_{\HH}
 \frac{f(\xi)-f(\xi h)}{\rho(h)^{Q+2s}}\dd h ,
\]
with
\[
 \kk=\frac{2^{n+2s-1}\Gamma\big((n+1+s)/2\big)^2}
             {\pi^{n+1}|\Gamma(-s)|}>0 .
\]
For \(f\in C^2_{\mathrm{loc}}(\HH)\cap\tailtwo\) the truncations converge
locally uniformly and define a continuous function \(\mathcal P_s f\).
\end{prop}
\begin{prf}
For \(f\in C^2_{\mathrm{loc}}(\HH)\cap\tailtwo\) write
\(\mathcal P_{s,\varepsilon}f\) for the first integral, including
\(\kk\), restricted to \(d(\xi,\eta)>\varepsilon\).
The proof of Lemma~\ref{lem:tail} gives a locally uniform integrable
majorant. Since spheres have measure zero, dominated convergence
gives continuity. Lemma~\ref{lem:linear} bounds the difference between the truncations
at \(0<\delta<\varepsilon\le1\) on each compact \(K\) by
\(C_{K,f}\varepsilon^{2-2s}\). This proves local uniform convergence.
The change of variables \(\eta=\xi h\) gives the second formula.

Take \(f\in C_c^\infty(\HH)\). The coordinates \((Z,w)\)
in~\cite{RT,RTtrace} have cross term
\(\frac12\operatorname{Im}(Z\cdot\overline{Z'})\) and gauge
\(N(Z,w)=(|Z|^4+16w^2)^{1/4}\). The group isomorphism
\(\Phi(z,t)=(2z,t)\) satisfies \(N\circ\Phi=2\rho\) and
\(|\det D\Phi|=2^{2n}\). For \(\widetilde f=f\circ\Phi^{-1}\) and
\(\mathcal L=-\sum_j(\widetilde X_j^2+\widetilde Y_j^2)\) in these
coordinates, the chain rule gives
\[
 -\Delta_b f=2(\mathcal L\widetilde f)\circ\Phi,\qquad
 \mathsf T f=2(\partial_w\widetilde f)\circ\Phi,\qquad
 \mathcal P_s f=2^s(\widetilde{\mathcal L}_s\widetilde f)\circ\Phi .
\]
Indeed, the common factor cancels in the gamma quotient defining
the conformal power \(\widetilde{\mathcal L}_s\).

Let \(\widetilde V(\cdot,r)\) be the
convolution of \(\widetilde f\) with the kernel of mass one
proportional to \(r^{2s}((r^2+|Z|^2)^2+16w^2)^{-\nu}\).
In~\cite[Theorem~1.2, (1.7)--(1.8)]{RTtrace}, \(m\) denotes the dimension
of the center, which is one on \(\HH\). Here \(m=2\) is the operator exponent.
The theorem gives
\[
 -r^{1-2s}\partial_r\widetilde V
 \longrightarrow \beta_s\widetilde{\mathcal L}_s\widetilde f
 \quad\text{in }L^2,\qquad
 \beta_s=2^{1-2s}\Gamma(1-s)/\Gamma(s).
\]
Here \(\widetilde{\mathcal L}_s\widetilde f\in L^2\). In the spectral variables
\(\lambda,\tau\) of \(\mathcal L,|\partial_w|\), Stirling's formula
bounds the multiplier by \(C_s(\lambda+2\tau)^s\le C_s(1+\lambda+\tau)\),
and \(\widetilde f,\mathcal L\widetilde f,\partial_w\widetilde f\in L^2\).

With \(K_a(z,t)=\big((a^2+|z|^2)^2+t^2\big)^{-\nu}\), the change
of variables gives
\[
 V(\xi,a):=\widetilde V(\Phi(\xi),2a)
 =b_{n,s}a^{2s}\int_{\HH} f(\xi h)K_a(h)\dd h,\qquad
 b_{n,s}^{-1}=\int_{\HH} K_1(h)\dd h .
\]
The kernel is invariant under \(h\mapsto h^{-1}\). The change of
variables contributes \(2^{2s}2^{2n}16^{-\nu}=1/4\), and the unit mass
condition fixes \(b_{n,s}\) since \(K_a(\delta_a h)=a^{-Q-2s}K_1(h)\).

The change \(r=2a\) multiplies the weighted normal derivative by
\(2^{2s}\), so \(-a^{1-2s}\partial_a V\to 2^s\beta_s\mathcal P_s f\)
in \(L^2\). Subtract \(f(\xi)\) in the integral and pair inverse
increments to obtain
\[
 -a^{1-2s}\partial_a V(\xi,a)
 =\frac{b_{n,s}}2\int_{\HH}
 \big(2f(\xi)-f(\xi h)-f(\xi h^{-1})\big)
 \big(2sK_a(h)+a\partial_a K_a(h)\big)\dd h .
\]
Since \(|a\partial_aK_a|\le4\nu K_a\) and \(K_a\le K_{a_0}\in L^1\)
for \(a\ge a_0>0\), differentiation is justified locally in \(a\).
Lemma~\ref{lem:linear} bounds the integrand by
\(C_{\xi,f}\min\{\rho(h)^2,1\}\rho(h)^{-Q-2s}\), integrable for
\(0<s<1\). For \(h\ne0\), \(a\partial_a K_a(h)\to0\) and
\(K_a(h)\to\rho(h)^{-Q-2s}\). Dominated convergence gives the
pointwise limit \(2s b_{n,s}\) times the principal value in the
statement. Comparing with an almost everywhere convergent
subsequence of the \(L^2\) limit gives \(\kk=2s b_{n,s}/(2^s\beta_s)\).
Integrating first in \(t\) by \(t=(1+|z|^2)y\), then in \(|z|^2\),
and using the duplication formula gives
\[
 b_{n,s}^{-1}
 =\frac{\sqrt\pi\,\Gamma(\nu-1/2)}{\Gamma(\nu)}
   \frac{\pi^n\Gamma(s)}{\Gamma(n+s)}
 =\frac{\pi^{n+1}\Gamma(s)}{2^{n+s-1}\Gamma(\nu)^2}.
\]
This yields the asserted constant and the continuous representative.
\end{prf}

\noindent\textit{The quadratic form.}
For \(f,g\in C_c^\infty(\HH)\) real, symmetrization at fixed cutoff
gives \(\int g\mathcal P_s f=\form(f,g)\) after passage to the limit,
with \(m=2,\ \kr=\kk\). Indeed the product of differences is \(O(d^2)\)
near the diagonal and one variable lies in a fixed compact set
wherever the product is nonzero. Let \(E_\rho(f)\) denote the double
integral in this form with \(g=f\), omitting \(\kk/2\), and define
\(E_N\) analogously. For Lebesgue measure in both coordinate systems,
\(E_\rho(f)=2^{Q+2s-4n}E_N(\widetilde f)\), whence
\[
 \langle\widetilde{\mathcal L}_s\widetilde f,\widetilde f\rangle
 =2^{2n-s}\frac{\kk}2 E_\rho(f)
 =\frac{2^{n+3s}\Gamma(\nu)^2}{\pi^{n+1}|\Gamma(-s)|}E_N(\widetilde f).
\]
With Lebesgue measure and the full double integral in~\cite[(5.1)]{RT},
the coefficient obtained from the extension identity is four times
the value printed in~\cite[(5.2)]{RT}.

\medskip\noindent\textit{The equation without the gradient factor.}
Recall \(p_s=(Q+2s)/(Q-2s)\) and the profile \(U_s\) from the introduction.
Since \(0<s<1\le(n+1)/2\), we may apply~\cite[Theorem~3.1]{RT}
with parameter \(\delta=1\). The functions \(u_{-s,1}\) and \(u_{s,1}\)
pull back under \(\Phi\) to \(U_s\) and \(U_s^{p_s}\), respectively.
The Jacobians cancel, and the factor \(4^s\) in the power identity
is multiplied by \(2^s\) from the change of operator. Thus, for
\(f\in C_c^\infty(\HH)\),
\[
 \int_{\HH}U_s\mathcal P_s f\dd x
 =c_{n,s}\int_{\HH}U_s^{p_s} f\dd x,\qquad
 c_{n,s}=8^s\left(\frac{\Gamma(\nu)}{\Gamma(\nu-s)}\right)^2 .
\]
At fixed cutoff, symmetry transfers the operator from \(f\) to \(U_s\).
Since \(U_s\) is smooth and bounded, it belongs to \(\tailtwo\).
Proposition~\ref{prop:kernel} gives locally uniform convergence of both
truncations. Outside a sufficiently large ball,
\(\mathcal P_{s,\varepsilon}f=O(\rho^{-Q-2s})\) uniformly in \(\varepsilon\).
Passing to the limit and using continuity gives
\(\mathcal P_s U_s=c_{n,s}U_s^{p_s}\) everywhere. Since
\(\mathcal L_{s,2}=(\kr/\kk)\mathcal P_s\) in the integral formulation,
for every \(\kr>0\) we obtain
\[
 u=\left(\frac{\kr c_{n,s}}{\kk}\right)^{1/(p_s-1)} U_s,
 \qquad \mathcal L_{s,2}u=u^{p_s}\quad\text{in }\HH .
\]

\begingroup
\linespread{1.05}\fontsize{10.3pt}{12pt}\selectfont
\hyphenpenalty=10000
\section*{Acknowledgements}
This work was supported by the Natural Science Foundation of Heilongjiang
Province (Grant No.~PL2025A006) and the Program for Young Talents of Basic
Research in University of Heilongjiang~Province (Grant No.~YQJH2025116).
AI tools assisted with mathematical exploration and~manuscript~preparation.
The authors carefully revised and verified all AI-assisted content and
take~responsibility for the entire manuscript, including all mathematical
statements and proofs.
\par
\endgroup

\begingroup
\linespread{1.00}\selectfont

\endgroup

\enlargethispage{.6\baselineskip}
\linespread{1.10}\selectfont
\setlength{\parskip}{0pt}
\end{document}